\documentclass[10pt,a4paper]{article}
\usepackage[T1]{fontenc}
\usepackage{lmodern}
\usepackage{microtype}
\usepackage{geometry}
\usepackage{amscd}
\usepackage{amsmath,amssymb,amsthm,mathtools,mathrsfs,math,upgreek,xcolor,MnSymbol}
\usepackage{enumitem}
\usepackage{cancel}
\usepackage[hidelinks]{hyperref}

\usepackage{amssymb,todonotes}

\newcommand{\Opw}[1]{{{{\rm Op}^{{\scriptscriptstyle{\mathrm W}}}}\left(#1\right)}}

\setlist[enumerate]{leftmargin=*,itemsep=3pt,topsep=3pt}
\allowdisplaybreaks

\newtheoremstyle{assumptionstyle}
  {\topsep}             
  {\topsep}             
  {\normalfont}         
  {}                    
  {\bfseries}           
  {}                    
  {.5em}                
  {(\thmnumber{#2})\thmnote{ (#3)}}

\theoremstyle{assumptionstyle}
\newtheorem{assumption}{Assumption}

\theoremstyle{plain}
\newtheorem{theorem}{Theorem}[section]
\newtheorem{proposition}[theorem]{Proposition}
\newtheorem{lemma}[theorem]{Lemma}
\theoremstyle{remark}
\newtheorem{remark}[theorem]{Remark}
\newtheorem{definition}{Definition}
\theoremstyle{plain}

\newtheorem*{theorem*}{Theorem}

\newcommand{\sB}{\mathscr B}

\newcommand{\sN}{\mathscr N}

\newcommand{\sL}{\mathscr L}
\newcommand{\sH}{\mathscr H}

\newcommand{\id}{\mathrm{Id}}

\renewcommand{\be}{\begin{equation}}
\newcommand{\ee}{\end{equation}}

\newcommand{\Op}{{\rm Op}}
\newcommand{\Ops}{{\rm OP}S}
\renewcommand{\ker}{{\rm Ker}\,}
\renewcommand{\ran}{{\rm Ran}\,}

\newcommand{\black}[1]{\textcolor{black}{#1}}

\renewcommand{\div}{{\rm div}}
\renewcommand{\Re}{\textup{Re}}
\newcommand{\eq}{{\tm}}
\renewcommand{\b}[1]{{\bf {#1}}}

\numberwithin{equation}{section}

\title{\bf Unstable manifolds for quasi-linear PDEs   \\ 
with applications to  water waves}

\author{
  Massimiliano Berti\thanks{SISSA, Via Bonomea 265, 34136 Trieste, Italy. 
    Email: \texttt{berti@sissa.it}}
  \and
  Alberto Maspero\thanks{SISSA, Via Bonomea 265, 34136 Trieste, Italy. 
    Email: \texttt{amaspero@sissa.it}}
  \and
  Paolo Ventura\thanks{EPFL, Station 8, CH-1015 Lausanne, Switzerland. 
    Email: \texttt{paolo.ventura@epfl.ch}}
}
 
\date{}

\begin{document}
 
\maketitle

\begin{abstract}
We develop an abstract approach to 
construct finite-dimensional analytic local unstable manifolds of
linearly unstable equilibria for a class of quasilinear PDEs with
analytic nonlinearities,  proving their nonlinear instability.
We extend to quasilinear PDEs the
parameterization method for invariant manifolds of Cabr\'e, Fontich
and de la Llave for ODEs. The construction does not require the existence of a flow, 
nor the identification of the
most unstable eigenvalue.  The main novel idea is to compensate the loss of
derivatives of the nonlinearity by strengthening the non-resonance
condition to a uniform smoothing estimate for the resolvent of the
linearized operator. In  applications, this estimate is obtained by
conjugating the linearized operator to a skew-adjoint one plus  a
compact remainder, 
implementing a symplectic
pseudodifferential reduction to constant coefficients, in the spirit
of KAM theory for quasilinear PDEs.
As a main application we prove that small-amplitude periodic traveling
water waves which are linearly unstable under longitudinal
subharmonic perturbations are nonlinearly unstable. This includes
pure gravity Stokes waves, irrotational or with constant vorticity,
and irrotational gravity-capillary Stokes waves and Wilton ripples.
The solutions on the unstable manifold
are $C^\infty$ in space, 
and converge exponentially fast to the traveling wave as $t\to-\infty$.
We also apply the method to a large-amplitude traveling wave of the
Burgers-Hilbert equation and to linearly unstable constant states of
the Euler--Korteweg system in any space dimension.
\end{abstract}

\tableofcontents

\section{Introduction and main results}

Classical invariant manifold
theory of ODEs, see e.g. \cite{HPS}, 
establishes that equilibria whose linearized operator possesses eigenvalues with nonzero real part admit local stable or unstable manifolds, 
implying, in particular,  the nonlinear instability of the equilibrium.  
While the extension of this theory to semilinear PDEs is relatively simple relying on semigroup properties of the flow, see e.g. \cite{BLZ}, 
the corresponding theory for quasilinear dispersive PDEs is considerably more delicate. The main difficulty lies in the loss of regularity induced by the nonlinearity. Even the existence of the flow may be an open problem. 
For the incompressible Euler equations, unstable manifolds were constructed in \cite{LinZ13}, 
by rewriting the equations in Lagrangian coordinates as an ODE. 
Only recently, Shatah and Zeng \cite{SZ} established results on the existence, uniqueness and smoothness of local stable and unstable manifolds for a class of quasilinear dispersive PDEs, by incorporating quasi-linear energy estimates into the classical Lyapunov--Perron approach.

The goal of this paper is to introduce an alternative, general and effective approach to the construction of unstable invariant manifolds of stationary solutions of quasilinear PDEs,   
thus deducing their nonlinear instability, see 
Theorems \ref{thm:main2} and \ref{thm:equiv-regularity}. 
These results 
do not require determining the most unstable eigenvalue like \cite{Grenier}, 
and allow to construct 
local invariant manifolds of arbitrary dimensions.
Our main applications concern the construction of unstable manifolds of linearly unstable spatially periodic traveling solutions of the water wave equations, both in the pure gravity regime, which is not covered by \cite{SZ}, and in the gravity-capillary regime, see 
Theorems \ref{thm:main.stokes} and \ref{thm:main.stokes.bis.k}.

The present  approach extends to quasilinear PDEs the parametrization method for invariant manifolds developed by Cabré, Fontich and de la Llave for ODEs \cite{CFL03,CFL03b,CDF1} later joined by  Sire \cite{FdlLS09a,FdlLS09b}, extensively 
used also  in the context of 
KAM theory in  \cite{HCFML}, 
and subsequently extended to semilinear PDEs in \cite{FGLdlL,dlLS19}. The abstract Theorems \ref{thm:main2} and \ref{thm:equiv-regularity} establish the existence and regularity of local unstable invariant 
manifolds of an equation 
$ \pa_t u = \cX(u) $ where  $ \cX : \Omega \subset 
Y \to X $ is an analytic   vector field 
defined in a neighborhood of an equilibrium $ u_0 $
and the linearized operator 
$ \sL := \di_u \cX (u_0) $ possesses eigenvalues with positive real part. 
In the PDE applications $ \cX $ is a quasi-linear  vector field 
of order $m \geq 1 $ acting between scales of Banach spaces.  
Differently from \cite{SZ}, our  construction does not rely on the existence of a well-defined  flow  and therefore applies also to ill-posed equations. 
For semilinear  ill-posed PDEs, 
stable manifolds were constructed in \cite{CdlL} by a Perron type approach.

The main novel idea  with respect to the ODE theory \cite{CFL03,CFL03b,CDF1} is inspired by a ``quasi-linear 
Poincar\'e-Dulac normal form approach''
and is roughly the following. 
Let  $E$ be a finite dimensional $\sL$-invariant subspace possessing eigenvalues 
$ \lambda := (\lambda_1,\ldots,\lambda_\tq)$
with positive real parts, 
with a supplementary subspace $ C \subset  X $,  
and denote by $\sL_C : C \cap Y \to C \cap X $ 
the induced part 
of $\sL$ on $C$. 
In order to compensate for the loss of derivatives of the nonlinearity,
we strengthen the  non-resonance condition of 
\cite{CFL03,CFL03b,CDF1} by requiring the uniform smoothing resolvent
estimate, 
cf. assumptions \eqref{Hypfiner}-\eqref{weaknonresonanceC}, 
\be\label{use.intro}
\sup_{\alpha\in\N_0^\tq,\ |\alpha|\geq 2}
\norm{(\alpha\cdot\lambda-\sL_C)^{-1}}_{\mathcal L(C,C\cap Y)}
<\infty .
\ee
This  property  
implies the convergence of the iterative construction of the 
local unstable manifolds.

Since $ {\rm Re} (\alpha\cdot\lambda) \to \infty $ as 
$ |\alpha|
\to + \infty $, properties like \eqref{use.intro} are expected to hold 
in all 
cases where 
the spectrum of $ \sL $ shrinks  to the imaginary axis at high frequencies.
A general way to verify  \eqref{use.intro} is to conjugate 
$\sL$ to an operator of the form $S+K$ where $S$ is skew-adjoint (thus has purely imaginary spectrum) and $K$ is compact. Then 
Proposition \ref{magicspectrum}  
ensures that, for any $\delta>0$, the spectrum of $ S+K $, thus $ \sL $, 
in the half-plane $\Re\lambda\geq\delta$ consists of finitely many isolated eigenvalues of finite algebraic multiplicity and implies resolvent estimates as \eqref{use.intro}.

For Hamiltonian PDEs, like the water waves equations, 
such a conjugation is often 
achieved by means of a symplectic 
{\em pseudodifferential normal form} procedure, which reduces $\sL$ to a constant-coefficient Hamiltonian pseudo-differential 
operator up to a regularizing  remainder, see e.g. 
Propositions \ref{prop:reduction} and \ref{prop:reduction.k}. 
Finer information on the distribution of the spectrum can be obtained by pushing the reduction to constant coefficients 
up to an arbitrarily smoothing remainder.

Pseudodifferential normal forms 
are one of the key ideas in the  
development of KAM theory for quasi-linear dispersive PDEs 
\cite{BM20,BBHM18,BFM1, BFM,BKM,BHM}. Similarly  
the paradifferential 
reduction to constant coefficient symbols, up to 
smoothing remainders, is a key step in 
Birkhoff normal form theory  for quasi-linear PDEs 
\cite{BD,BFP,BMM}, see \cite{B-ICM} for a survey,  
and in proving also   growth of Sobolev norms \cite{MM, LMMT}. 

A major motivation for developing this systematic 
theory  has been the application to the celebrated Benjamin-Feir 
instability phenomenon \cite{BF} for traveling water wave solutions.
The   results of Section \ref{sec:WW}    
upgrade the numerous 
linear instability results  for  both pure gravity and  gravity-capillary waves  proved in 
\cite{BM,NS,BMV1,BMV4,HY,BMV3,BMV_ed,BCMV,CN1, HHY1,CN2, HHY2,HYk,SW,HM,HW,HMPS} to nonlinear instability results.  
Prior to this work \cite{ChenSu} established nonlinear instability 
for pure gravity waves in deep water by an NLS approximation argument.
For gravity-capillary water waves, 
the nonlinear instability of line solitary waves under 
transverse perturbations was proved in \cite{RT}.
In the gravity-capillary case, the existence of local unstable manifolds is also established by  Shatah and Zeng \cite{SZ}.

We provide a unified approach to unstable manifolds 
showing that for both pure gravity and the gravity-capillary regimes,
their  construction ultimately relies on  the reduction of the linearized operator to a skew-adjoint constant-coefficient operator up to a smoothing remainder. This is a main message of the present work that we expect to
 bring further comprehension to the instability problem. 
As usual 
the pure gravity case of Section \ref{sec:pg}
is more difficult than the gravity-capillary one in Section \ref{sec:grav.ww} and requires the elliptic regularity 
Lemma \ref{lem:res} for the Alinhac good unknown.

When this paper was almost complete, the manuscript \cite{HeCao} appeared 
for pure gravity waves in deep water, and, using 
the Grenier method, Rodrigues-Sun \cite{RS} proved nonlinear instability for localized perturbations  of Stokes waves of arbitrary amplitude in finite depth.

Finally, in Sections \ref{sec:BH} and \ref{sec:EK} we construct  unstable manifolds of a large amplitude, linearly unstable  traveling wave solution of the Burgers-Hilbert equation  
constructed in \cite{CGSC}, and of 
unstable constant states of the Euler-Korteweg system.

We now present in detail our abstract theorems.
We state our result for unstable manifolds, but analogous results hold for stable manifolds. Note that for real  Hamiltonian systems, 
the eigenvalues occur in symmetric quadruples $\{\lambda_*,\bar\lambda_*,-\lambda_*,-\bar\lambda_*\}$. 

\subsection{The abstract instability result}

Let $Y\hookrightarrow X$ be complex Banach spaces with continuous 
injection $\| y \|_X \leq  \|y\|_Y $ for any $y \in Y$. 
We assume that $Y$ and $X$ are equipped with compatible isometric complex
conjugations, namely there is  
a map $ u \mapsto \bar u $, which is
anti-linear, involutive, isometric on $ X $, mapping also $ Y \to Y $
and which is an isometry on $ Y $.

Given an open set $\Omega \subset Y$  
let  $ \cX  :  \Omega \to X $, $ u \mapsto \cX(u) $,  
be a holomorphic (equivalently complex analytic)  vector field, and consider
the associated PDE 
\begin{equation}\label{eq:evolution}
\pa_t u = \cX(u) \, , \quad u \in \Omega \, ,  
\end{equation}
interpreted as an equality in $X$ for curves $ u \in  C^0 (I,Y) \cap C^1 (I,X) $.
We do {\it not} assume that the nonlinear vector field maps $Y$ into itself
or generates a nonlinear flow on $Y$.

We shall also consider applications 
where  the vector field $ \cX  $ is real-to-real, that is 
\be \label{realX}
\Omega = \overline \Omega \, , \quad 
\cX(\bar u)=\overline{\cX (u)} \, , \quad \forall u \in \Omega \, . 
\ee
Its real solutions are the solutions of \eqref{eq:evolution}
with values in $ Y_\R := \{ y \in Y : y = \bar y \} $. 

We suppose there is  an equilibrium point $ u_0 \in \Omega \subset  Y $, that is 
\be\label{equilibrium}
\cX(u_0) = 0 \, .
\ee 
On the open neighborhood 
$ \Omega_0 := \{ u \in Y \, : \, u_0 + u \in \Omega \}  $ 
of $ 0 $ in $ Y $ 
we decompose the vector field 
\be\label{decoNL}
\cX (u_0 + u) = \sL u + \sN (u) \quad
\ee
where:
\begin{assumption}
\label{assL}
$ \sL = \di \cX(u_0) : Y \subset X \to X $ is a {\it closed} operator with domain $ Y $;
\end{assumption}
\begin{assumption}\label{assN} $ \sN : \Omega_0 \subset Y \to X $, $ u \mapsto \sN (u)$, 
is an analytic nonlinearity vanishing with order at 
least $ 2 $ at $ u = 0 $, that is
$ \sN (0) = 0 $, $  \di \sN (0) = 0 $.
\end{assumption}
We assume that the spectrum of $\sL$,
\be\label{spe-res}
\sigma(\sL):=\C\setminus\rho(\sL) \, ,\qquad
\rho(\sL):=\big\{z\in\C\ |\ z-\sL :  Y\to X\ \text{is bijective}\big\} \, ,
\ee
splits as the disjoint union  
$$
\sigma(\sL)=\sigma_A\cup\sigma'(\sL) \, ,\qquad \sigma_A\cap\sigma'(\sL)=\emptyset \, ,
$$
where $\sigma_A:=\{\lambda_j\}_{j\in A}$ is a finite set of isolated eigenvalues, each
with finite algebraic multiplicity $m_a(\lambda_j) $, and $\sigma'(\sL)$ is
closed. No other assumption is made on $\sigma'(\sL)$, which may be unbounded and
contain pure-point, continuous or residual spectrum. 

\begin{remark}\label{rem:closed}
Since 
the resolvent set $ \rho(\sL)  $ in \eqref{spe-res} is not empty, 
the linear 
operator $ \sL $ is automatically closed, i.e.  assumption \eqref{assL}  is
always verified (we added it for clarity). 
\end{remark}

Let $\gamma\subset\rho(\sL)$ be a finite union of 
loops winding once counterclockwise around each $\lambda_j$, $j\in A$, and zero times
around each point of $\sigma'(\sL)$ (e.g.\ the union of small circles centred at the
$\lambda_j$). We define the Riesz projector 
\be\label{PRiesz}
P := \frac{1}{2 \pi \im }\oint_{\gamma} (z- \sL)^{-1} \di z : X \to Y 
\ee
and  by \cite[Theorem 6.17, Chapter III]{TKato} 
we may decompose $ X $ 
as the direct sum of invariant closed subspaces 
\be\label{Xdecokato}
X = 
\ker P \oplus \ran P \, , \quad \sL :  \ran P \to \ran P \, , \quad
\sL : Y \cap  \ker P  \to \ker P   \  \text{is closed} \, , 
\ee
where $ \ran P $ is the direct sum of the
finite dimensional generalized eigenspaces $ \ker (\lambda_j - \sL)^{m_a(\lambda_j)}$
associated to the 
finitely many eigenvalues $ \{ \lambda_j \}_{j \in A} $ 
and 
$$
\sigma ( \sL_{|\ran P}) =  \sigma_A = \{ \lambda_j \}_{j \in A}   \, , \quad 
 \sigma' (\sL) = \sigma ( \sL_{|\ker P})  \,  . 
$$
\begin{remark}
If the vector field $ \cX $ is real-to-real, 
i.e.\ \eqref{realX} holds and the equilibrium $ u_0 $ satisfies 
$ \bar u_0 = u_0 $, then 
$ \sL = \overline \sL $ is a real operator, 
where we recall that $ \bar  A h := \overline{A \bar h} $.  Furthermore 
the spectrum  $ \sigma (\sL)$ is symmetric with respect to the real axis.  
We may assume that  $ \sigma_ A  = \overline{\sigma_ A }$ and consequently that 
the projector $ P $ in \eqref{PRiesz} is real, i.e.\ 
$ \bar P = P $, so that $ \ker P = \overline{\ker P} $ and $ \ran P = 
\overline{ \ran P} $. 
\end{remark}

We are going to prove 
the existence of 
unstable solutions emanating from linear solutions corresponding to some 
unstable  eigenvalue  $ \lambda_j $ of $ \sL $. 
We consider a further splitting of the phase space. 
\begin{assumption}\label{Hypfiner}
    Let $ E \subset \ran P $ be a 
$ \sL$-invariant subspace with $ \dim_\C E = \tq $ and suppose that  
\begin{equation}\label{unstabs}
\sigma(\sL_{|E}) = \{\lambda_1,\dots,\lambda_\tq\}   \, , 
\quad 
\lambda_i =\Gamma_i +\im \omega_i \, ,
\quad \text{with} \quad 
\Gamma_i>0 \, , \quad \forall  i =1, \ldots, \tq \, , 
\end{equation}
where 
the eigenvalues are repeated with algebraic multiplicity. 
\end{assumption}
We denote 
$ \lambda := (\lambda_1,\dots,\lambda_\tq) \in \C^\tq $,
we set $ \Gamma_{\text{min}} := \min_{i=1, \ldots, \tq} \Gamma_i > 0 $
and $ \Gamma_{\text{max}} := \max_{i=1, \ldots, \tq} \Gamma_i > 0 $.  

In view of the above hyperbolicity assumption $ \Gamma_{\text{min}}  > 0 $ we have 
\be\label{poincare-domain}
\Re (\alpha \cdot \lambda - \lambda_i) 
\geq |\alpha| \Gamma_{\rm min} - \Gamma_{\rm max} \to + \infty 
\quad \text{as} \quad |\alpha| \to + \infty \, ,
\ee
where any multi-index $ \alpha = (\alpha_1, \ldots, \alpha_\tq) \in 
   \N_0^\tq $ has \emph{length} $ |\alpha|:=\alpha_1+\dots+\alpha_\tq $. 


We choose a complement $ E' $ of $ E $ in $ \ran P $ 
decomposing  $ \ran P = E \oplus E' $ and so,
in view of \eqref{Xdecokato}, 
and setting $ C := \ker P \oplus E' $
we have the direct sum decomposition 
\begin{equation}\label{decofin}
    X = E \oplus C \, , \quad  Y = E \oplus (C \cap Y) \, ,  
\end{equation}
with associated continuous projections 
$ \Pi_E : X \to E $ and $ \Pi_C : X \to C $, which are also continuous on $ Y $.
According to the decomposition \eqref{decofin}
the operator 
    $\sL : Y \to X $ is represented by the block matrix of operators
\begin{equation}\label{Sldeco}
    \sL = \begin{bmatrix}
        \sL_E & \sL^C_E  \\ 0 & \sL_C
    \end{bmatrix} 
\end{equation}
where $ \sL_E := \Pi_E \sL_{|E}: E \to E $ acts between finite  dimensional vector spaces,
the operator $ \sL^C_E := \Pi_E \sL_{|C \cap Y} : C \cap Y \to E $ has finite rank 
    and  $ \sL_C := \Pi_C \sL_{|C \cap Y}: C \cap Y \subset C \to  C $ is
    a closed operator with domain $C \cap Y $. Note that $ \sigma (\sL_C)$
may contain some of the eigenvalues $ \lambda_i $, $ i = 1, \ldots, \tq $. 

\begin{remark}\label{rem:realE}
If  $ \sL $ is  a real operator, 
$ \sigma_ A  = \overline{\sigma_ A }$ 
and $ \overline{E} = E $ 
then $ E' $ can be chosen such that $ \overline{E'} = E' $ and so 
$ \overline{C} = C $ and $ \Pi_E $ and $ \Pi_C $ are real. 
All the operators $ \sL_E, \sL^C_E, \sL_C $ in \eqref{Sldeco} are real. 
\end{remark}

We  assume the following 
{\em non-resonance condition} between the eigenvalues of 
$ \sL_E $ and the spectrum of $ \sL_C $:  
\begin{assumption}\label{weaknonresonanceC}  $
\alpha \cdot \lambda
\notin \sigma(\sL_C ) $ for any 
$ \alpha
\in \N_0^\tq$, $ |\alpha| \geq 2 $, 
and  the following  \emph{uniform smoothing resolvent estimate} holds 
\begin{equation}\label{eq:inverseC}
M:=\sup_{\alpha
\in \N_0^\tq, |\alpha| \geq 2}
\norm{(\alpha \cdot \lambda
-\sL_C )^{-1}}_{\mathcal L(C,C \cap Y)}<\infty \, . 
\end{equation}
\end{assumption}
 We now formulate the main abstract result. 
 We denote $ \D_\rho^E :=\{ x \in E  :\| x \|_Y <\rho\} $.

\begin{theorem}{\bf (Abstract unstable manifold)}
\label{thm:main2}
Assume \eqref{equilibrium}, \eqref{assL}, \eqref{assN},
\eqref{Hypfiner} and \eqref{weaknonresonanceC}. 
Then there exist $\rho>0$ 
and 
 a holomorphic immersion $ \Phi: \D_\rho^E \to \Omega \subset Y $ of the form 
\begin{equation}\label{immersione}
\Phi(x) = u_0 + 
x + \phi (x) \, , 
\quad \phi : 
\D_\rho^E \to C \cap Y \, ,  
\quad \phi (0) = 0 \, ,  
\quad \di \phi (0) = 0 \, , 
\end{equation}
such that the  graph 
$ \mathcal W^u_\C := \Phi (\D_\rho^E) 
$ 
is an embedded complex analytic submanifold of $ Y $ 
tangent at $ u_0 $ to 
$ u_0 + E $,  invariant under the dynamics of \eqref{eq:evolution}. 
Specifically 
the invariance equation 
\begin{equation}\label{eq:inv}
\cX(\Phi(x))
= \di \Phi(x) \big[ \sL_E x + \cR(x) \big]  \, ,   \quad \forall 
x \in \D_\rho^E\, , \quad \text{where}
\quad  \sL_E x + \cR(x) = \Pi_E \cX (\Phi(x) ) \, , 
\end{equation}
holds in $X$ and  
the reduced analytic vector field 
 $ \cR  :  \D_\rho^E \to E $  
satisfies  $\cR(0) = 0 $ and  $\di \cR(0) = 0 $. In addition
\begin{enumerate}
\item 
 {\bf (Unstable solutions)}
There exists $ 0 < \rho' < \rho $ such that 
for any $x_0\in \D^E_{\rho'} $  the solution 
$x(t)$  of the ordinary differential equation 
\be\label{reduode}
\dot x =\sL_E x + \cR(x)  \, , \quad x \in E \,  , 
\ee
and
with initial datum $x(0)=x_0$ exists for any $ t \leq 0 $ and 
satisfies $ x(t) \in \D^E_\rho $.  The curve
\begin{equation}\label{eq:curve0}
u(t) := \Phi\big( x(t) \big),\qquad t\le0 \, ,
\end{equation}
belongs to $C^1(( -\infty,0];Y )$, takes values in $ \cW^u_\C $,   
solves \eqref{eq:evolution}
in $X$ and, for every $ 0 < \gamma < \Gamma_{\text{min}}$ there exists
$ C_\gamma > 0$ such that 
\begin{equation}\label{eq:backward}
\norm{u(t)-u_0}_Y \leq C_\gamma e^{\gamma t}\| x_0 \|_Y 
\, ,  \qquad \forall t \leq 0  \, . 
\end{equation}
\item {\bf (Real-to-real PDEs)} Assuming in addition 
the real-to-real condition \eqref{realX}, $ \bar u_0 = u_0 $, 
taking $ \sigma_A = \overline{\sigma_A} $, 
$ E = \overline E $, and choosing $E'$ satisfying  
$\overline{E'}=E'$,  
then $ \Phi $ and $ \cR $ can be chosen to satisfy 
\begin{equation}\label{eq:reality}
\overline{\Phi(x)}=\Phi(\bar x) \ , 
\quad 
\overline{\cR(x)}=\cR (\bar x) \, , \quad 
\forall x \in \D^E_\rho \ . 
\end{equation}
In this case $\cW^u := \Phi (E_\R \cap \D^E_\rho) $ is an embedded 
real analytic submanifold of $ Y_\R := \{ y \in Y \, : \, y = \bar y \} $ 
tangent at $ u_0 $ to $ u_0 + E_\R $ and 
 the curve $ u(t) $ in  \eqref{eq:curve0} is real 
 for  any initial datum $x_0 \in E_\R \cap \D^E_{\rho'} $. 
\end{enumerate}

\end{theorem}

Let us make some comments
\begin{enumerate}
\item   The subspace 
   $ E $ in \eqref{Hypfiner} 
   need not be a spectral subspace for $ \sL $, nor have an 
   $ \sL $-invariant complement; accordingly 
    the operator $ \sL^C_E $ in \eqref{Sldeco} may  be non-zero and $ \sigma (\sL_C)$ may contain some eigenvalue $ \lambda_i $ of $ \sL_{|E}$
    in \eqref{unstabs}
    (note that  $ \sigma (\sL_C) \subset  \sigma (\sL) $). 
\item The reduced system \eqref{reduode} can be transformed into 
Poincar\'e-Dulac normal form, see e.g. \cite{Arnold}, by an analytic diffeomorphism $ \eta : U \to \eta (U) $
defined in a neighborhood $ U $ of $ 0 \in E $ with $ \eta (0 ) = 0 $ and $ \di \eta (0) = {\rm Id} $. 
This could be also achieved by constructing 
a suitable 
$ (\Phi, \cR)$ solving \eqref{eq:inv}.
\end{enumerate}


\subsection{Regularity of the unstable manifold}\label{sec:regularityabs}

In all the PDE applications we consider 
the quasi-linear vector field has order $m \geq 1 $ 
and naturally acts along a  
scale of Banach spaces, for example a  scale of Sobolev spaces. 
In this case the local invariant  manifold 
constructed in Theorem \ref{thm:main2} is actually $ C^\infty $ and analytic in any norm of the scale. 
The result follows by a direct bootstrap argument relying on two  natural properties:  
the vector field of the PDE is translation invariant, and 
the scale of Banach spaces is  generated by the translations, in the sense  of assumption 
\eqref{assG} below.

\smallskip 

We consider a scale $\{Z^s\}_{s \geq s_0}$ of  complex Banach spaces with continuous inclusions
\begin{equation} \label{inclc}
Z^{s'}\hookrightarrow Z^s \, , \quad 
\|w\|_s\le\|w\|_{s'} \, , \quad \forall s_0 \leq s\le s' \, , 
\end{equation}
and set
$Z^\infty:=\bigcap_{s \geq s_0}Z^s$.  We suppose that the 
norms along the Banach scale are obtained by the generators of the translations in the following sense. 
Let $ {\mathtt e_1}, \ldots, {\mathtt e_d} $ denote
the canonical basis of $ \R^d $. 

\begin{assumption}
\label{assG}
{\bf (Banach scales generated by translations)}
There is a family $\{\tau_\theta\}_{\theta\in\R^d}$ of linear maps satisfying the group properties 
$\tau_0=\id$ and $\tau_{\theta+\theta'}=\tau_\theta\tau_{\theta'}$ for any $ 
\theta, \theta' \in \R^d $,  such that,
for any $s \geq s_0$, 
\begin{enumerate}
\item 
each $\tau_\theta$ is a bounded isomorphism of $Z^s$, and
$\theta\mapsto\tau_\theta w$ is continuous from $\R^d$ into $Z^s$ for any
$w\in Z^s$. 
\item denoting $\pa_j$, for any $ j = 1, \ldots, d $, 
 the generator in $Z^s$ of the one-parameter group
$\vartheta\mapsto\tau^j_\vartheta:=\tau_{\vartheta\mathtt e_j}$, 
namely
\begin{equation}\label{eq:domain-generator}
D\big(\pa_j|_{Z^s}\big):=\Big\{w\in Z^s\ :\ \lim_{\vartheta\to0}
\frac{\tau^j_\vartheta w-w}{\vartheta}=:\pa_jw\ \text{ exists in }Z^s\Big\} \, ,
\end{equation}
 we assume that  
\begin{equation}\label{eq:scale-generator}
Z^{s+1}=\bigcap_{j=1}^dD\big(\pa_j|_{Z^s}\big) \, .
\end{equation}
\end{enumerate}
\end{assumption}
Note that, 
since $Z^{s'}\hookrightarrow Z^s$ continuously, a difference quotient which
converges in $Z^{s'}$ converges in $Z^s$ to the same limit. Thus the
generator of the translations in $Z^{s'}$ is the restriction of the generator
in $Z^s$, and we simply write $\pa_j$ on every level.

Assumption \eqref{assG} implies that, for any $j=1,\dots,d$,
\begin{equation}\label{eq:norm-equivalence}
\pa_j\in\cL(Z^{s+1},Z^s) \quad \text{and} \quad 
\|w\|_{s+1}\simeq_s \|w\|_s+\sum_{j=1}^d\|\pa_jw\|_s \, ,
\qquad\forall\, w\in Z^{s+1} \, .
\end{equation}

The scale of   Sobolev spaces $ H^s (\T^d)$, $ s \in \R $ satisfies
\eqref{assG} with the group of translation operators 
$\tau_\theta w:=w(\cdot+\theta)$, $\theta\in\R^d$. In this case  
$\pa_j=\pa_{x_j}$. In the PDE applications to the paper we shall 
consider scales $H^{s+\sigma} (\T^d_N) \times H^s (\T^d_N) $, $\sigma\in\R$, 
or with the zero average functions $H^s_0 (\T^d_N)$, for which \eqref{assG}
holds. 



\begin{theorem}{\bf (Regularity of the unstable manifold)}
\label{thm:equiv-regularity}
Let $\{Z^s\}_{s \geq s_0}$ be a scale of  complex Banach spaces satisfying \eqref{inclc}
and \eqref{assG}. Suppose there are $m\ge1$ and $s_*\ge s_0+m$ such that the hypotheses 
of Theorem
\ref{thm:main2} hold for the Banach spaces 
\begin{equation} \label{anvf}
Y=Z^{s_*} \, , \quad  X=Z^{s_*-m} \, , \quad 
\cX:\Omega \subset Z^{s_*} 
\to Z^{s_*-m} \, .
\end{equation}
In addition we assume that 
the vector field $\cX $ is equivariant:
\begin{equation}\label{equivatheta}
\cX(\tau_\theta u)=\tau_\theta\cX(u) \, ,\qquad
\forall\,\theta\in\R^d \, ,\ \forall\, u\in\Omega \ \text{such that}\
\tau_\theta u\in\Omega \, .
\end{equation}
Let $ \Phi: \D_\rho^E \to \Omega \subset Y $ be the 
immersion of the unstable manifold 
provided by Theorem
\ref{thm:main2}.    
Then:
\begin{enumerate}
\item {\bf (Regularity)} there is $ \rho_* \in (0,\rho) $ such that  
$$
\Phi:\D^E_{\rho_*}\to Z^s \quad \text{is holomorphic} \, \forall 
s \geq s_0 \, ,  \quad \text{in particular} \ 
\Phi(\D^E_{\rho_*})\subset Z^\infty \, , 
$$
$ u_0\in Z^\infty $, $
E\subset Z^\infty $, 
and $\Phi(\D^E_{\rho_*})$ is an embedded complex analytic submanifold of $Z^s$
for any $ s\geq s_*-m $. In the real-to-real case of item 2 of Theorem
\ref{thm:main2}, $\Phi(E_\R\cap\D^E_{\rho_*})$ is an embedded real analytic
submanifold of $Z^s_\R$ for any $s\geq s_*-m$.
\item {\bf (Unstable solutions)} There is $\rho_{*\!*} \in (0,\rho_* ) $ such that, for any
$x_0\in\D^E_{\rho_{*\!*}}$, the solution $u(t)=\Phi(x(t))$ in \eqref{eq:curve0}
belongs to $C^1((-\infty,0];Z^s)$ for any $s \geq s_0$, and, for any
$0<\gamma<\Gamma_{\min}$ and $s \geq s_0$, there is $C_{s,\gamma}>0$ such that
$ \|u(t)-u_0\|_s\le C_{s,\gamma}\,e^{\gamma t}\|x_0\|_Y $ for any 
$ t\le0 $. 
\end{enumerate}
\end{theorem}

Theorem \ref{thm:equiv-regularity} is proved in Section \ref{sec:regu} 
by a {\it bootstrap regularity} argument, see  Lemma \ref{lem:dPhi}.
We point out that \eqref{anvf} and  \eqref{equivatheta} imply 
that the vector field $\cX$ acts along the whole scale 
as an  ``order $ m $'' operator, namely $\cX \big( \Omega \cap Z^{s} \big) \subseteq Z^{s-m} $, for every $s\geq s_*$, cf.\ Lemma \ref{cor:X-scale}.

 \subsection{Unstable manifolds of water waves equations}\label{sec:WW}
 
 We consider the Euler equations for a 2-dimensional  
incompressible 
 fluid with constant vorticity $\gamma \in \R$, under the action of  gravity,  which fills the time dependent region 
\be\label{dom2piN}
{ \mathcal D}_\eta := \big\{ (x,y)\in \T_N\times \R\;:\; -\tth < y< \eta(t,x) \big\} \, , 
\quad  \T_N :=\R/(2\pi N\Z)  \, , \quad N \in \N \, , 
\ee 
with  depth $\tth  \in (0, + \infty]$ 
and  space periodic boundary conditions. 
The unknowns of the problem are the free surface  $ y = \eta (t, x)$
of the time dependent domain $\cD_{\eta} $ and the 
divergence free  velocity field $\vect{u(t,x,y)}{v(t,x,y)}$.
If the  fluid has constant vorticity 
$$ 
v_x - u_y = \gamma \, , 
 $$
the velocity field   is the sum of the Couette flow $\vect{-\gamma y}{0}$   which carries
all the  vorticity $ \gamma $ of the fluid,  and an irrotational field, 
expressed as the gradient of a harmonic function $\varphi $, called the generalized velocity potential,  
determined  as the unique harmonic solution of 
\begin{equation*}
    \Delta \varphi = 0 \  \text{ in }\, {\mathcal D}_\eta \, , \quad
     \varphi(t,x,\eta(t,x)) = \psi(t,x) \, ,  \quad
  \lim_{y \to - \tth} \varphi_y(t,x,y) = 0  \, . 
\end{equation*}
The time evolution of the fluid is determined by a kinematic boundary condition stating that the fluid particles at the free surface remain on it, along the evolution, 
 and a dynamic boundary condition stating that the pressure jump
at the free surface is balanced by the surface tension. 
Then, as shown by Zakharov \cite{Zak1} and Craig-Sulem \cite{CS}, and  in presence of constant vorticity in \cite{CIP,Wh}, 
the time evolution of the fluid is determined by the 
following equations for the real unknowns $ (\eta (t,x), \psi (t,x)) $,  
\begin{equation}
\label{WWeq}
\begin{cases}
\pa_t \eta = G(\eta)\psi + \gamma \eta \eta_x \\
\displaystyle{\pa_t \psi = - g\eta  - \frac{\psi_x^2}{2} + 
	\frac{(  \eta_x \psi_x + G(\eta)\psi)^2}{2(1+\eta_x^2)}  
     + \kappa \pa_x \Big( \frac{\eta_x}{\sqrt{1+\eta_x^2}}\Big) 
    + \gamma \eta \psi_x  + \gamma \partial_x^{-1} G(\eta) \psi} 
    \, ,
\end{cases}
\end{equation}
where $g > 0 $ is the gravity constant, $\kappa \geq 0 $ is the surface tension coefficient, $\gamma \in \R$ is the vorticity  and $G(\eta):=G(\eta,\tth)$ denotes 
the Dirichlet-Neumann operator 
\be\label{DNOP}
 [G(\eta)\psi](x) := (\pa_y \varphi)(x,\eta(x)) -  (\pa_x \varphi)(x,\eta(x)) \eta _x(x) \, . 
\ee
The  Dirichlet-Neumann operator is
 pseudo-differential of order $ 1 $, self-adjoint and satisfies $G(\eta)[1]=0$;   therefore 
the vector field in \eqref{WWeq} depends on $\psi$ only through 
$ \psi_x $.  Thus the variable $ \psi $ in \eqref{WWeq} is naturally defined modulo constants.
Moreover 
$ \int_{\T_N}G(\eta)\psi\,\di x=0$ and therefore 
the mass $\int_{\T_N}\eta\,\di x$ is a first  integral of \eqref{WWeq}.
At  $ \eta = 0$
it is the Fourier multiplier operator
\begin{equation}\label{G(0)}
G(0) := G(0,\tth) = 
\begin{cases}
D \, \tanh( \tth D) & {\rm if } \ \tth < \infty \\
|D| & {\rm if } \ \tth = + \infty \, , 
\end{cases} \qquad {\rm where} \qquad D := \frac{1}{\im} \partial_x  \, . 
\end{equation}
 With no loss of generality we set the gravity constant $g=1$.
The equations \eqref{WWeq} are the real Hamiltonian system
\be\label{WW.ham}
 \pa_t \begin{pmatrix}
 \eta \\  \psi
 \end{pmatrix}= \cJ(\gamma) 
 \begin{pmatrix}
\nabla_\eta \mathscr{H} \\  
\nabla_\psi \mathscr{H} 
 \end{pmatrix} \, , 
\qquad \cJ(\gamma):=\begin{bmatrix} 0 & \uno \\ -\uno & \gamma \pa_x^{-1} \end{bmatrix} \,, 
\ee
when $\psi$ belongs to some  homogeneous space, 
and 
 $ \nabla_\eta, \nabla_\psi  $ denote the $ L^2$-gradients, with  Hamiltonian
\be\label{Hamiltonian}
\mathscr{H}(\eta,\psi) :=  \frac12 \int_{\mathbb{T}_N} \left( \psi \,G(\eta)\psi +\eta^2 \right) \di x+ \kappa \int_{\T_N} \sqrt{1+\eta_x^2} \, \di x  +  
\frac{\gamma}{2} 
	\int_{\T_N} 
	\Big( -   \psi_x \eta^2 + \frac{\gamma}{3} \eta^3 \Big) \wrt x\, ,
\ee
and  $ \pa_x^{-1} $ is the Fourier 
multiplier defined in \eqref{pax-1}. 
The associated symplectic form is
$$
{\cal W} (u_1, u_2 )
:= ( \cJ^{-1} (\gamma) u_1, u_2 )_{L^2} 
\, , 
\quad \forall u_1 =
\begin{pmatrix}
 \eta_1 \\  \psi_1 
 \end{pmatrix} \, , \ 
u_2 =
\begin{pmatrix}
 \eta_2 \\  \psi_2  
 \end{pmatrix}\, . 
$$
In addition to being Hamiltonian, the water waves 
system \eqref{WWeq}  is time reversible with respect to the involution 
$ (\eta(x),   
 \psi(x)) \mapsto 
 (\eta(-x),-\psi(-x))$. 
Furthermore, 
since the bottom of the fluid in \eqref{dom2piN} is flat, 
the water waves equations \eqref{WWeq} are  space invariant, namely
\begin{equation}\label{T2 symmetry}
    \mathscr{H} \circ \tau_\theta = \mathscr{H} 
    \qquad \text{where} \qquad 
            (\tau_\theta
            u) (x) :=
          u(x-\theta)  \, , \quad  \forall \theta\in \R  \, .  
\end{equation} 
{\bf Stokes waves.} The nonlinear water waves equations \eqref{WWeq} 
admit 
periodic traveling  solutions --called Stokes waves-- 
$$
\eta(t,x)= \und \eta(x- \und ct) \, , 
\quad \psi(t,x)= \und \psi(x-\und c t) \,  , 
$$ 
 for some speed  $ \und c$ (which depends on the amplitude of the wave)
 and  $2\pi$-periodic profiles  $\und \eta (x), \und \psi (x) $. 
Clearly such solutions define a $ 2 \pi N $-periodic fluid domain 
according to  \eqref{dom2piN}.
In a reference frame
in translational motion with constant speed $ c $, 
the water waves equations \eqref{WWeq}  become
\be\label{WWeq.c}
 \partial_t\begin{pmatrix}
     \eta \\
     \psi
 \end{pmatrix} = F_{c, \kappa, \gamma}(\eta, \psi) := \begin{pmatrix}
     c \eta_x + G(\eta)\psi + \gamma \eta \eta_x \\
      c \psi_x 
-  \eta - \dfrac{\psi_x^2}{2} + \dfrac{\big( G(\eta) \psi + \eta_x \psi_x \big)^2}{2(1+\eta_x^2)} + \kappa \pa_x \Big( \frac{\eta_x}{\sqrt{1+\eta_x^2}}\Big)   + \gamma \eta \psi_x +\gamma \partial_x^{-1} G(\eta) \psi
 \end{pmatrix} 
\ee
and Stokes waves  are equilibrium solutions of \eqref{WWeq.c}. 
\\[1mm]
{\bf Gravity water waves.}
We first consider pure gravity water waves, i.e. $\kappa = 0 $.
Bifurcation of pure gravity  Stokes waves 
  has been rigorously proved  in the seminal papers of 
  Levi-Civita, Nekrasov and Struik 
  \cite{LeviCivita1925,Nekrasov1921,Struik1926}. Constant vorticity has been more recently addressed in \cite{CV,BBMM}.
Specifically 
for any $\gamma\in\mathbb R$, for any depth $\tth\in(0,+\infty]$ there exist 
$\e_0 :=\e_0(\tth,\gamma)>0$ and small amplitude analytic 
$2\pi$-periodic solutions $(\eta_\e(x),\psi_\e(x)) $  of 
$ F_{c_\epsilon, 0,\gamma}(\eta_\epsilon, \psi_\epsilon) = 0 $ 
for any $ |\e|<\e_0 $.

A question of key physical importance regards their stability/instability. 
We first rigorously 
address the 
{\it linear}   stability/instability problem   of 
a  $ 2 \pi $-periodic
Stokes wave 
$ (\und \eta, \und \psi)$ 
traveling   
with speed $ \und c $.   
Linearizing the water waves  equations \eqref{WWeq.c} at the Stokes wave 
$ (\und \eta, \und \psi)$  
in a reference frame moving with speed $ \und c $,  we get  the    autonomous linear system 
\be\label{defLh}
\pa_t h =   L_N h \, , \qquad 
L_N : = \di_{(\eta,\psi)} F_{\und c, 0, \gamma}(\und \eta,\und \psi) \, , 
\ee
with $ 2 \pi $-periodic coefficients.
We regard 
\eqref{defLh} as a linear system  on $ 2 \pi N $-periodic functions $ h (x) =
\sum_{j \in \Z} \hat h_j e^{\im \frac{j}{N} x} $
belonging  to some Sobolev space 
\begin{equation}\label{SobolevScale}
H^s_N :=H^s(\T_N,\C^2) 
\quad {\rm with \, norm} 
\ \ \|h\|_{H^s_N}^2 := \sum_{j \in \Z} \big(1+\big(\tfrac{j}{N}\big)^2\big)^{s} |\hat h_j|^2  \, .  
\end{equation}
For $ N \gg 1 $ a  function $ h (x) $ in $ H^s_N $ can be regarded as a long-wave perturbation of the 2$\pi$-periodic Stokes wave profile $ (\und \eta, \und \psi )$.  In view of 
\eqref{WW.ham} the linear operator $L_N$ is \emph{Hamiltonian}, namely 
$
L_N = \cJ(\gamma) \bB_N$ where $ \bB_N = \bB_N^*$
is self-adjoint with respect to the $L^2$ inner product.

Since $ L_N $ has $ 2 \pi $-periodic coefficients,  
sub-harmonic Bloch-Floquet theory, cf. e.g. \cite{BMV1},  implies that the spectrum is 
\be\label{floquet}
\sigma_{L^2(\T_N)}(L_{N})= \bigcup_{j=0}^{N-1}\sigma(L_{N, \frac{j}{N}}),\quad L_{N,  \frac{j}{N}} := e^{-\im  \frac{j}{N} x} L_N e^{\im  \frac{j}{N} x} ,
\ee
where each $ L_{N, \frac{j}{N}}  $is a pseudo-differential operator  acting on $ H^1 (\T) $  with   pure-point spectrum. 
Specifically 
the spectrum of $L_{N} $ is formed by 
isolated eigenvalues of finite algebraic multiplicity and associated $ C^\infty $ generalized eigenfunctions. 

After the seminal work of Bridge-Mielke \cite{BM} in finite depth 
in recent years several rigorous instability results
of instability have been achieved  in the {\em irrotational case}, in  
\cite{NS,BMV1,BMV4} in deep water and \cite{BM,HY,BMV3, BCMV} in finite depth. 
These  instability results 
 have been recently  extended also in case of constant 
vorticity $\gamma \neq 0$
in \cite{CN1, HHY1} in deep water and \cite{CN2, HHY2} in finite depth. 
These results establish that for suitable values of $(\gamma,\tth)$ the waves $ u_\e $ are spectrally unstable
with respect to long-wave perturbations: there are
$\e_0=\e_0(\gamma,\tth)>0$ and $N_0:(0,\e_0)\to\N$ such that
\eqref{eq:unstable-hypothesis} holds for any $\e\in(0,\e_0)$ and $N\ge N_0(\e)$
\begin{equation}\label{eq:unstable-hypothesis}
 \sigma_{L^2(\T_N)}
 (L_{N})\cap\{\lambda:\Re\,\lambda>0\}
 \text{ is not empty} .
\end{equation}

We refer to these works for a much more detailed description of the unstable spectrum.

We  upgrade the above linear  instability results 
to a nonlinear result.

\begin{theorem}{\bf (Unstable manifolds to  gravity Stokes waves)} \label{thm:main.stokes}
Let 
$ u_\epsilon:=(\eta_\epsilon,\psi_\epsilon)$  be  an unstable $2\pi$-periodic Stokes wave satisfying 
 \eqref{eq:unstable-hypothesis}. Then 
\\[1mm] 
 {\sc Linear instability:}  
    $\Gamma_{\max}:=\max\{\mathrm{Re}\,\lambda:\lambda\in\sigma(L_N)\} > 0 $ is attained, where  $L_N$ is the linearized operator \eqref{defLh} at $u_\epsilon$. For any $\delta\in(0,\Gamma_{\max}]$, the set $\sigma(L_N)\cap\{\mathrm{Re}\,\lambda\ge\delta\}$ consists of finitely many eigenvalues $\lambda_1,\dots,\lambda_{\mathtt q}$, counted with algebraic multiplicity. The associated generalized eigenspace $E$ has dimension $\mathtt q$, satisfies $E=\overline E$, and is formed by $C^\infty$ functions.
\\[1mm] 
{\sc Nonlinear instability:}
there is a real analytic embedded submanifold $\mathcal W^u$ of $H^s(\mathbb T_N,\mathbb R^2)$, for any $s\ge4$, of dimension $\mathtt q$, containing $u_\epsilon$ and tangent at $u_\epsilon$ to $u_\epsilon+E_{\mathbb R}$, such that for any $u_0\in\mathcal W^u$ there is a 
solution $ u(t) $ of the pure gravity water waves equations \eqref{WWeq.c}  
with $c=c_\epsilon$, $\kappa=0$, 
defined globally backward in time,  
with $ u(0) = u_0 $ and  
$u\in C^1((-\infty,0];H^s_N)$, for any $ s \ge 4 $. For any $0<\Gamma<\min_i\mathrm{Re}\,\lambda_i$ and $s\ge4$ there is $C_{s,\Gamma}>0$ such that
\be\label{escape}
\|u(t)-u_\epsilon\|_{H^s_N}\le C_{s,\Gamma}\,e^{\Gamma t}\,\|u_0-u_\epsilon\|_{H^5_N},\qquad\forall t\le0 \, . 
\ee
\end{theorem}
Theorem \ref{thm:main.stokes}
is proved in Section 
\ref{sec:pg}, applying 
Theorem \ref{thm:main2}  with $Y:= H^{5}_N$ and $X:= H^4_N$, jointly with   
Theorem \ref{thm:equiv-regularity} on  the Sobolev 
scale $\{H^s_N\}_{s\geq 4}$ in \eqref{SobolevScale}.
The key assumptions 
\eqref{Hypfiner}-\eqref{weaknonresonanceC}
on the spectrum are a consequence of the pseudodifferential normal form reduction of  
Proposition \ref{prop:reduction}, which actually holds for any Stokes wave $ (\und \eta, \und \psi) $ of arbitrary amplitude 
satisfying the Taylor sign condition \eqref{TaylorU}. 
In particular, it allows to  construct unstable manifolds for the Stokes waves in  \cite{RSY, RS}, which  satisfy both \eqref{eq:unstable-hypothesis} and the Taylor conditions \eqref{TaylorU}, cf.\ \cite[Theorem 1.3 and Proposition 1.2 (i)]{RSY}.

\begin{remark} {\bf (Nonlinear orbital stability)}
Theorem \ref{thm:main.stokes}  readily 
implies  the  nonlinear orbital instability of the Stokes waves, namely,    
denoting by 
$\cO_\epsilon :=
\{\tau_\theta u_\epsilon:\theta\in\T\}$ 
the orbit of the Stokes wave, there exists $ \rho_*>0 $
such that for any $\delta >0$ there is a time $T>0$ and  a solution  $v_\delta = (\eta_\delta, \psi_\delta) \in C^0([0, T], H^s_N)$ of the water waves equations \eqref{WWeq.c} satisfying 
\be\label{initial}
\|v_\delta(0)-u_\epsilon\|_{H^s_N} \leq \delta   \quad 
\mbox{ and } \quad 
\inf_{\theta\in\T}
\|v_\delta(T)-\tau_\theta u_\epsilon\|_{H^s_N}
\geq \rho_*.
\ee
This follows from the fact that locally $\cW^u\cap\cO_\e=\{u_\e\}$, since their tangent spaces at $u_\e$ satisfy
$$
T_{u_\e}\cO_\e=\operatorname{span}_{\R}\{\pa_x u_\e\}\subseteq\ker L_N \, ,
\qquad
T_{u_\e}\cW^u=E_{\R} \, , \quad \mbox{ and } E_{\R}\cap\ker L_N={0} \, . 
$$
Now take 
$v_* \in \cW^u \setminus\{u_\e\}$, so that $v_*\notin \cO_\e$. 
Since $\cO_\epsilon$ is compact in every Sobolev space $H^s_N$, we have
$ \rho_*:=
\min_{\theta\in\T}
\|v_*-\tau_\theta u_\epsilon\|_{H^s_N}
>0 $. 
By Theorem \ref{thm:main.stokes}, there is a smooth solution $u(t)$ 
of \eqref{WWeq.c} with
initial datum 
$u(0)=v_*$ satisfying  \eqref{escape}. 
Then, for any  $ \delta >0 $, the water waves solution 
$v_\delta(t):=u(t-T)$
with   $T := \frac{1}{\Gamma} \log(\frac{C_{s, \Gamma} \|v_*- u_\e\|_{H^5_N}}{\delta})$ satisfies  \eqref{initial}.
\end{remark}

\noindent 
{\bf Gravity-capillary water waves.} 
The bifurcation of small amplitude, $2\pi$-periodic 
gravity-capillary traveling  waves 
$ u_\e = (\eta_\e, \psi_\e)$
for {\em any} value of the gravity, capillarity, vorticity and depth is proved in \cite{BBMM} by  variational methods, 
extending the previous results in \cite{W,M}. 
The form and the stability properties of $ u_\epsilon $ depend on 
the values of the parameters. 
We concentrate on {\em irrotational} water waves, 
i.e. with $\gamma = 0$, since 
linear modulational instability has been proved only in this case so far.

Linearizing  \eqref{WWeq.c} at  
$ u_\e $ in a reference frame moving with the wave speed $  c_\e$, we get the real  Hamiltonian system 
\be\label{lin.k}
\pa_t h =   L_N h 
\quad {\rm with} \quad
L_{N} : = \di_{(\eta,\psi)} F_{c_\e, \kappa,0}(\eta_\e,\psi_\e) \ , 
\quad F_{c_\e, \kappa,0} \mbox{ in } \eqref{WWeq.c} \, , 
\ee
with $2\pi$-periodic coefficients,  
that we regard  acting on $2\pi N$-periodic functions belonging 
to 
\be\label{stokes.space.k}
\sH^s_N:= H^{s+\frac12} (\T_N; \C) \times H^s(\T_N; \C) \, . 
\ee
Bloch-Floquet theory yields \eqref{floquet}.

In recent years several works have 
established long wave instability results for small amplitude traveling waves. 
For suitable values of $(\kappa,\tth)$ the waves $ u_\e $ are spectrally unstable
with respect to long-wave perturbations: there are
$\e_0=\e_0(\kappa,\tth)>0$ and $N_0:(0,\e_0)\to\N$ such that
\eqref{eq:unstable-hypothesis} holds for any $\e\in(0,\e_0)$ and $N\ge N_0(\e)$.
This is proved in \cite{HYk,SW,HM} for Stokes waves in finite depth,
in \cite{HW} for Stokes waves in deep water, and in \cite{HMPS} for
a branch of Wilton ripples  in deep water,
i.e.\ $ \kappa = \frac12 $.
Instability criteria for Wilton ripples in finite depth are given in \cite{HYk}.

\begin{theorem}{\bf (Unstable manifolds to irrotational gravity-capillary periodic traveling wave)} \label{thm:main.stokes.bis.k} 
Let 
$ u_\epsilon:=(\eta_\epsilon,\psi_\epsilon)$  be  an unstable $2\pi$-periodic traveling wave  satisfying 
 \eqref{eq:unstable-hypothesis}. Then
the linear and nonlinear instability statements of Theorem \ref{thm:main.stokes} hold 
for  the gravity-capillary water waves equations \eqref{WWeq.c} with $c=c_\epsilon$, replacing the spaces $H^s_N \rightsquigarrow \mathscr H^s_N$ for any $s\ge4$, and $H^5_N
\rightsquigarrow  \mathscr H^{11/2}_N$.
\end{theorem}

Theorem \ref{thm:main.stokes.bis.k} is proved in Section \ref{sec:grav.ww}, applying Theorem \ref{thm:main2} with $Y:=\mathscr H^{\frac{11}2}_N$ and $X:=\mathscr H^4_N$, jointly with Theorem \ref{thm:equiv-regularity} on the Sobolev scale $\{\mathscr H^s_N\}_{s\ge4}$.
Linear instability was already proved in \cite{SW} in case of Stokes waves in finite depth and the construction of unstable manifold in \cite{SZ}.
The novelty of our approach is to show that both  are a consequence of the reduction of $L_N$ to constant coefficients up to a smoothing remainder in Proposition \ref{prop:reduction.k}.

\section{The invariance equation}\label{sec:invariance}

In order to prove  Theorem \ref{thm:main2} 
we first reformulate the 
invariance equation \eqref{eq:inv}, 
writing 
$ \Phi(x) = u_0 + x + \phi(x)  $, $  x \in E $, as in \eqref{immersione},   
where $\phi (x) $ is an analytic function vanishing with order at least $ 2 $
at $ x = 0 $ taking values in $ C \cap Y $. 
In view of \eqref{decoNL} the invariance 
equation \eqref{eq:inv} is equivalent to 
$$
\sL ( x + \phi(x) ) + \sN ( x + \phi(x) ) = \big({\rm Id} + \di \phi(x) \big) \big( \sL_E x + \cR(x) \big)  \, , 
$$
and, since $\sL x = \sL_E x$ for any $ x \in E $ (the subspace $ E $  is 
$ \sL $-invariant), we 
obtain 
\begin{equation}\label{actualeq}
\sL \phi(x) - \di \phi(x) \sL_E x  =  - \sN ( x + \phi(x) ) + \cR(x) + \di \phi(x) \cR(x)  \, .
\end{equation}
Projecting \eqref{actualeq} along the subspaces 
$ E$ and $C $ in \eqref{decofin}, and recalling that 
 $ \phi (x) \in C $ so that $ \Pi_E \phi (x) = 0 $,
we obtain  
\begin{equation}
    \label{LyapunovSchmidt}
\begin{cases}
0 = - \sL^C_E  \phi (x)  - \Pi_E \sN ( x + \phi(x) ) + \cR(x) , \\
    \sL_C \phi  (x) - \di \phi (x) \sL_E x  =  -\Pi_C \sN ( x + \phi(x) )+ \di \phi  (x) \cR(x)  \, . 
\end{cases}
\end{equation}
The first equation provides the analytic vector field 
\be\label{Rdato}
\cR (x) := \sL^C_E  \phi (x)  + \Pi_E \sN ( x + \phi(x) ) 
\ee
which vanishes quadratically at $ x = 0  $ and  describes the 
reduced dynamics on $ E $. 

In order to solve the second equation in \eqref{LyapunovSchmidt} 
we shall first prove in Section \ref{sec:homo} that, under the non-resonance condition 
\eqref{weaknonresonanceC}, the Sylvester operator 
\be\label{silve}
\cS_{\sL_C}^{\sL_E} \phi (x)  := 
\sL_C \phi  (x) - \di \phi (x) \sL_E x 
\ee
is  invertible and therefore 
\eqref{LyapunovSchmidt}-\eqref{Rdato} amount to solving the 
nonlinear equation  
\be\label{ciochevoglio}
\phi  (x) = \big( \cS^{\sL_E}_{\sL_C} \big)^{-1}
\Big[ -\Pi_C \sN ( x + \phi (x) )+ \di \phi  (x) \big[ 
\sL^C_E \phi (x)  + \Pi_E \sN ( x + \phi (x) ) \big] \Big] \, . 
\ee
We shall find a solution of \eqref{ciochevoglio} by a contraction argument. 
Note that the last term $ \di \phi (x) [ g(x)]$ is unbounded, 
due to the presence of the differential (the function 
 $ \di \phi (x)[g(x)] $ is analytic is a smaller domain).
This will be compensated by the regularizing property of the inverse 
$ \big( \cS^{\sL_E}_{\sL_C} \big)^{-1}$ in Proposition \ref{lem:gainkappa}.

We first note that the uniform 
estimate \eqref{eq:inverseC} and 
the Poincar\'e domain condition $ \Gamma_{\min} > 0 $, 
imply the following  
decay properties of the resolvent  as $ |\alpha|\to + \infty $. 

\begin{lemma}{\bf (Resolvent decay)} \label{lem:decay}
Assume \eqref{weaknonresonanceC} and \eqref{Hypfiner}. 
Then,  for any $ \alpha \in \N_0^\tq $ with
$|\alpha|\ge2$, it results 
\begin{equation}\label{upgraded}
 \norm{(\alpha\cdot\lambda-\sL_C)^{-1}}_{\cL(C\cap Y)}\le\frac{M_1}{|\alpha|\,\Gamma_{\min}} \, ,   \quad 
\norm{(\alpha\cdot\lambda-\sL_C)^{-1}}_{\cL(C)}\le\frac{M_1}{|\alpha|\,\Gamma_{\min}} \,  
\end{equation}
where $ M_1 :=1+M \norm{\sL_C}_{\cL(C\cap Y,C)} $. 
\end{lemma}

\begin{proof}
Set for brevity  $\mu :=\alpha\cdot\lambda$ and
$R_\mu:=(\mu-\sL_C)^{-1} : C \to C \cap Y $.
By the  resolvent identities
\be\label{tworesolvent}
\mu R_\mu h=h+R_\mu\sL_Ch \, , \quad \forall h\in C\cap Y \, , \qquad
\mu R_\mu h=h+ \sL_C R_\mu h \, , \quad \forall h\in C \, .
\ee
By the first identity in \eqref{tworesolvent} and  \eqref{eq:inverseC},
for any $ h \in C \cap Y $,
$$
|\mu|\norm{R_\mu h}_Y\le \norm{h}_Y + M \norm{\sL_C h}_X \leq
(1+M \norm{\sL_C}_{\cL(C\cap Y,C)})\norm h_Y 
$$
and  the first inequality in \eqref{upgraded} follows since 
$|\mu|\ge\Re\mu \ge|\alpha|\Gamma_{\min} > 0 $ by  \eqref{unstabs}. 

Similarly, using the second identity in \eqref{tworesolvent} and  \eqref{eq:inverseC},
for any $ h \in C $,
$$
|\mu|\norm{R_\mu h}_X\le \norm{h}_X + \norm{\sL_C}_{\cL(C\cap Y,C)} \norm{R_\mu h}_Y \leq
(1+M \norm{\sL_C}_{\cL(C\cap Y,C)})\norm h_X \, 
$$
and  the second 
inequality in \eqref{upgraded} follows as well. 
\end{proof}

\subsection{Homological equation}\label{sec:homo}

In this section we establish the invertibility of the Sylvester operator
on polynomials and analytic maps 
with suitable estimates for the inverse. 
The main difficulty arises when  $ \sL_E $ is not diagonalizable. 

The operator $ \sL_E : E \to E $ has the Jordan decomposition
\be\label{SLjordan}
\sL_E = S + N \, , \quad SN = N S \, , 
\ee
where $ S $ 
is diagonalizable 
and $ N $ is a  nilpotent operator with order of nilpotency $ r :=
\min\{ j \geq 1 \ | \ N^j = 0  \} $. The operator $ \sL_E $ is diagonalizable 
iff $ N = 0 $ and $ r = 1 $. 
\\[1mm]
{\bf Jordan basis and norm on $ E $.}
We  choose a Jordan basis $ (e_j)_{j=1}^{\tq} $ of $E$ such that, 
for any $ j=1,\ldots, \tq $, 
\begin{equation}
  \label{basis}
    \sL_E e_j = \begin{cases} \lambda_j e_j & \text{if }e_j \text{ is an eigenvector of }\sL_E, \\[1mm] 
    \lambda_j e_j  + \delta e_{j-1} \, , \quad 
    \delta := \dfrac{\Gamma_{\min}}{2M_1} \, , & \text{otherwise} \, , 
    \end{cases} 
\end{equation}
where  $M_1$ and $\Gamma_{\min} $ are the constants in \eqref{upgraded}.
A basis satisfying  \eqref{basis} may be always constructed by properly 
scaling a Jordan basis.   In the basis \eqref{basis} the operators $S = \sum S_j $ and $  N = \sum N_j $ are
represented by the sum of finitely many 
Jordan matrices respectively of the form 
\be\label{Snco}
S_j =
\begin{pmatrix}
\lambda_j & 0 & 0 & \cdots & 0 \\
0 & \lambda_j & 0 & \ddots & \vdots \\
\vdots & \ddots & \ddots & \ddots & 0 \\
\vdots & & \ddots & \lambda_j & 0  \\
0 & \cdots & \cdots & 0 & \lambda_j
\end{pmatrix} \, , 
\qquad 
N_j =
\begin{pmatrix}
0 & \delta & 0 & \cdots & 0 \\
0 & 0 & \delta & \ddots & \vdots \\
\vdots & \ddots & \ddots & \ddots & 0 \\
\vdots & & \ddots & 0 & \delta \\
0 & \cdots & \cdots & 0 & 0
\end{pmatrix}.
\ee

 We then  identify $E$ with $\C^\tq$ through the basis \eqref{basis}
and we equip $E$ with the norm
\begin{equation}\label{defnormaE}
\|x\|_E:=\max_{1\leq j\leq \tq}|x_j| \, , \quad 
\forall x = \sum_{j =1}^{\tq} x_j e_j \in E  \, . 
\end{equation}
Since $E$ is finite-dimensional, the norm $\|\cdot\|_E$ is equivalent to the norm inherited from $Y$, and there exists 
$0<\alpha \leq 1 \leq \beta$ such that
\begin{equation}\label{equivalenceofnorms}
   \D_{\alpha\rho}^{E}  \subset {\bf D}_\rho^E := \big\{ x\in E: \|x\|_E <
   \rho \big\} \subset \D_{\beta \rho}^{E}
   \, , \quad \forall \rho > 0 \, . 
\end{equation}
{\bf Polynomials.}
A {\em homogeneous polynomial} of degree
$\kappa$  from  the finite dimensional space $E$ 
to a Banach space $Z$  is a function $ p : E \to Z $  of the form 
$ p(x) = \check p (x, \ldots, x )$ where 
$ \check p : \underbrace{E \times \ldots \times E}_{\kappa-{\rm times}} \to Z  $ is a 
$\kappa$-multilinear symmetric map. The  multilinear symmetric map 
$ \check p $ is uniquely determined by $ p $. We denote by $\cP^{[\kappa]}_{E,Z}$ 
the space   of 
homogeneous polynomials of order $\kappa$ from $ E $ to $ Z $.

Identifying $E$ with $\C^{\tq}$ through the basis \eqref{basis} and 
using the multi-index notation $x^\alpha := 
x_1^{\alpha_1}\ldots x_{\tq}^{\alpha_\tq}$, $\alpha\in \N_0^\tq$, 
 any homogeneous polynomial $P $ in $ \cP_{E,Z}^{[\kappa]}$ can be written as
\be\label{polinomial}
P(x) = \sum_{|\alpha|=\kappa} p_\alpha x^\alpha \quad \text{with coefficients} \quad  
p_\alpha \in Z 
\ee 
uniquely determined by $ P $. We endow 
the space  $\cP^{[\kappa]}_{E,Z}$  of 
homogeneous polynomials of order $\kappa$ from $ E $ to $ Z $ with the norm 
\begin{equation}\label{Ppi}
\| P \|_{\cP_{E,Z}^{[\kappa]}} := \sum_{|\alpha|=\kappa} \| p_\alpha \|_Z \, .  
\end{equation}
Note that for any polynomial $ P \in \cP_{E,Z}^{[\kappa]} $ it results 
\be
\| P(x) \|_Z \leq \sum_{|\alpha|=\kappa} \| p_\alpha \|_Z |x^\alpha| 
\leq \| P \|_{\cP_{E,Z}^{[\kappa]}} \| x\|_E^{\kappa} \, , \quad \forall x \in E \, . 
\ee

\begin{remark} 
Such norm depends only on the norm $ \| \ \|_E $ of $ E $ and not on 
the basis.
\end{remark}

\noindent 
{\bf The  Sylvester operator at fixed degree.}  
The Sylvester operator $ \cS^{\sL_E}_{\sL_C} $ introduced in \eqref{silve} 
maps the space of homogeneous polynomials 
$\cP_{E,C\cap Y}^{[\kappa]}$ into $\cP_{E,C}^{[\kappa]}$, for any degree
$\kappa \in \N_0 $.

\begin{proposition}\label{lem:gainkappa}
{\bf (Invertibility of the Sylvester operator on homogeneous polynomials)}
Assume \eqref{Hypfiner} and \eqref{weaknonresonanceC}. 
Then, 
for any $\kappa\geq2$, the restriction $ \cS^{\sL_E}_{\sL_C}\big|_{\cP_{E,C\cap Y }^{[\kappa]}}  : 
\cP_{E,C\cap Y }^{[\kappa]}
\to \cP_{E,C}^{[\kappa]} $ of the Sylvester operator in \eqref{silve}
acting on polynomials of degree $ \kappa $ 
is invertible and its inverse satisfies 
\begin{equation}\label{stimaccia}
\left\|
\big(\cS^{\sL_E}_{\sL_C} \big)^{-1}
\right\|_{\mathcal L(
\cP_{E,C}^{[\kappa]},
\cP_{E,C\cap Y }^{[\kappa]})} 
\leq 2 M 
\end{equation}
where $M$ is the constant defined in \eqref{eq:inverseC}. Moreover,  
acting on polynomials with values
in $C\cap Y$, one has
\begin{equation}\label{stimacru}
\left\|
\big(\cS^{\sL_E}_{\sL_C} \big)^{-1}
\right\|_{\mathcal L(
\cP_{E,C\cap Y}^{[\kappa]},
\cP_{E,C\cap Y }^{[\kappa]})} 
\leq  \frac{2 M_1}
{\kappa\Gamma_{\min}} \, , 
\end{equation}
where $ M_1$ is the constant defined  
below \eqref{upgraded} and 
$\Gamma_{\min} $  is defined below \eqref{unstabs}. 
\end{proposition}

\begin{proof} 
In view of the Jordan decomposition 
 $\sL_E=S+N$ in \eqref{SLjordan}, we decompose 
 the Sylvester operator 
in \eqref{silve}  as 
\be\label{defCS}
\cT:=\cS_{\sL_C}^{\sL_E} =  \cS  - \cD_N
\quad \text{where} \quad 
\cS  := \sL_C  - \mathcal D_{S}   
\ee
and $ \mathcal D_S, \mathcal D_N $ are 
the Lie operators
$$
   (\mathcal D_S P)(x):=\di P(x)[Sx] \, , \quad 
   (\mathcal D_N P)(x):=\di P(x)[Nx] \, , \quad \forall 
   P (x) \in  \cP_{E,Z}^{[\kappa]} \, .
$$
The Lie operators map $\cP_{E,Z}^{[\kappa]}$ into itself 
and satisfy the following properties:
\begin{enumerate}
    \renewcommand{\labelenumi}{(\roman{enumi})}
    \item \label{it1} {\it $\mathcal D_{{S}}$ and $\mathcal D_{{N}}$ commute}. Indeed,
    \begin{equation*}
    \begin{aligned}
       \mathcal D_{{S}}\big(\mathcal D_{{N}} P \big)(x) &= \mathcal D_{{S}} \big(
       \di P(x)[Nx] \big)(x) = \di^2 P(x)[Nx,Sx] + \di P(x)[N S x] \\
       &= \di^2 P(x)[Sx,Nx] + \di P(x)[S N x] =\mathcal D_{{N}}\big(\mathcal D_{{S}} P \big)(x)   ,
    \end{aligned}
    \end{equation*}
    where we used that $SN=NS$ in \eqref{SLjordan} and the symmetry of $\di^2 P$ to pass to the second line.
    \item \label{it2} {\it $\mathcal D_S$ is diagonalizable:}  Indeed, in view of \eqref{basis}-\eqref{Snco}, one has 
    \begin{equation}\label{Dsacts}
\mathcal D_{{S}}(p_\alpha x^\alpha)
=(\alpha\cdot\lambda)p_\alpha x^\alpha,\quad \text{ where }\lambda:=(\lambda_1,\dots,\lambda_\tq).
    \end{equation}
    \item \label{it3} {\it $\mathcal D_{{N}}$ is nilpotent}, in particular
$\mathcal D_{{N}}^{\kappa(r-1)+1}=0$.
Indeed  $
    (\mathcal D_{{N}}^{\,j}P)(x)
       =\frac{\mathrm d^j}{\mathrm dz^j}|_{z=0}P(e^{z{N}}x)$, where $
    e^{z{N}}=\sum_{h=0}^{r-1}\frac{z^h}{h!}{N}^h$, and
 $z\mapsto P(e^{z{N}}x)$ is a  polynomial of  degree at most
$\kappa(r-1)$.
\item \label{it4} Let $ A : Z \to W $ be a linear operator. 
Then $\cD_N$ commutes with the operator $ P \mapsto AP$, $P \in \cP_{E,Z}^{[\kappa]}$.
\end{enumerate}
{\sc Step 1. $ \cS $ is invertible.} 
In view of \eqref{Dsacts} and Assumptions \eqref{Hypfiner} and \eqref{weaknonresonanceC}, the operator  $\cS$ in \eqref{defCS} 
is invertible, with inverse
\begin{equation}\label{diagonalpart}
\cS^{-1} Q = \sum_{|\alpha|=\kappa} \big(\sL_C  - (\alpha\cdot \lambda) \big)^{-1} q_\alpha x^\alpha, \quad \forall  Q=\sum_{|\alpha|=\kappa} q_\alpha x^\alpha \in \cP_{E,C}^{[\kappa]} \, , 
\end{equation}
 and  
 \be\label{inverS}
\begin{aligned}
 &  \| \cS^{-1}Q\|_{\cP_{E,C\cap Y }^{[\kappa]}} 
= \sum_{|\alpha|=\kappa} \|\big(\sL_C-(\alpha\cdot \lambda)\big)^{-1} q_\alpha\|_Y \stackrel{\eqref{eq:inverseC}} \leq M \| Q \|_{\cP_{E,C}^{[\kappa]}} \, \\
&    \| \cS^{-1}Q\|_{\cP_{E,C\cap Y }^{[\kappa]}}  =  \sum_{|\alpha|=\kappa} \|\big(\sL_C-(\alpha\cdot \lambda)\big)^{-1} q_\alpha\|_Y 
\stackrel{\eqref{upgraded}} \leq  \frac{M_1}{\kappa \Gamma_{\min}} \| Q \|_{\cP_{E,C\cap Y }^{[\kappa]}} \, . 
\end{aligned}
\ee
Iterating \eqref{inverS} 
we obtain, for any $ j \in \N_0 $, 
\begin{equation}\label{diagonalestimate}
 \begin{aligned} &   \| \cS ^{-j-1}Q\|_{\cP_{E,C\cap Y }^{[\kappa]}} \leq \Big( \frac{M_1}{\kappa \Gamma_{\min}}\Big)^{j+1} \| Q \|_{\cP_{E,C\cap Y }^{[\kappa]}}, \\
 & \| \cS ^{-j-1}Q\|_{\cP_{E,C\cap Y }^{[\kappa]}} \leq M \Big( \frac{M_1}{\kappa \Gamma_{\min}}\Big)^{j} \| Q \|_{\cP_{E,C}^{[\kappa]}} \, .
 \end{aligned}
\end{equation}
{\sc Step 2. $\cT = \cS -  \cD_N $ is invertible.} 
By items \ref{it1} and \ref{it4} the operator 
$\cD_{N} $ commutes with the operator $\cS$, thus $ \cS^{-1} $, in \eqref{defCS}. Furthermore 
since $\cD_{{N}}$ is nilpotent with $\mathcal D_{{N}}^{\kappa(r-1)+1}=0$,
the operator $\cT = \cS -  \cD_N $ in \eqref{defCS} is invertible as well, and by a Neumann series argument 
\begin{equation}\label{Neumann}
     \cT^{-1} Q = ({\rm I} - \cS^{-1} \cD_N)^{-1}\cS^{-1} Q 
     = \sum_{j=0}^{\kappa(r-1)} \cS^{-j-1} \cD_{{N}}^{j} Q, \quad
     \forall Q \in \cP_{E,C}^{[\kappa]} \, .
\end{equation}
{\sc Step 3.
Bound on $  \|\mathcal D_{{N}} \| $.
} 
In view of \eqref{basis}, we have
$$
 \mathcal D_{{N}}Q(x) 
      =\sum_{|\alpha|=\kappa}\sum_{j=2}^{\tq}
\alpha_{j-1} {\nu}_{j}q_\alpha
 x^{\alpha-\te_{j-1}+\te_{j}},\quad \forall Q=\sum_{|\alpha|=\kappa} q_\alpha x^\alpha \in \cP_{E,C}^{[\kappa]}.
$$
where
$\te_j$ is the $j$-th vector of the canonical basis of $\C^\tq$ and $\nu_j \in \big\{0, \frac{\Gamma_{\min}}{2M_1}\big\}$.
Thus
\begin{equation*}
\begin{aligned}
    \|\mathcal D_{{N}}Q\|_{\cP_{E,C}^{[\kappa]}}
       &\leq \sum_{|\alpha|=\kappa}
            \|q_\alpha\|_X
            \sum_{j=2}^{\tq}\alpha_{j-1}
                 \nu_j \leq\frac{\kappa\Gamma_{\min}}{2M_1}\|Q\|_{\cP_{E,C}^{[\kappa]}} , \\
      \|\mathcal D_{{N}}Q\|_{\cP_{E,C\cap Y}^{[\kappa]}}
       &\leq \sum_{|\alpha|=\kappa}
            \|q_\alpha\|_Y
            \sum_{j=2}^{\tq}\alpha_{j-1}
                 \nu_j \leq\frac{\kappa\Gamma_{\min}}{2M_1}\|Q\|_{\cP_{E,C\cap Y}^{[\kappa]}} ,            
\end{aligned}
\end{equation*}
and, by iterating the latter estimate,
\begin{equation}\label{nilpotent_derivative_bound}
    \|\mathcal D_{{N}}^{j}Q\|_{\cP_{E,C}^{[\kappa]}}
           \leq \Big(\frac{\kappa\Gamma_{\min}}{2M_1}\Big)^j\|Q\|_{\cP_{E,C}^{[\kappa]}},\quad \|\mathcal D_{{N}}^{j}Q\|_{\cP_{E,C\cap Y }^{[\kappa]}}
           \leq \Big(\frac{\kappa\Gamma_{\min}}{2M_1}\Big)^j\|Q\|_{\cP_{E,C\cap Y }^{[\kappa]}},\quad \forall j \in \N_0.
\end{equation}
By \eqref{Neumann}, \eqref{nilpotent_derivative_bound} and
\eqref{diagonalestimate}, we get 
$$
\begin{aligned}
& \left\|\cT^{-1} Q
\right\|_{
\cP_{E,C\cap Y }^{[\kappa]}} \leq  \sum_{j=0}^{\infty} M \Big( \frac{M_1}{\kappa \Gamma_{\min}}\Big)^{j}  \Big(\frac{\kappa\Gamma_{\min}}{2M_1}\Big)^j\|Q\|_{\cP_{E,C }^{[\kappa]}} \leq 2M \|Q\|_{\cP_{E,C }^{[\kappa]}} \, , \\
& \left\|\cT^{-1} Q
\right\|_{
\cP_{E,C\cap Y }^{[\kappa]}} \leq  \sum_{j=0}^{\infty} \Big( \frac{M_1}{\kappa \Gamma_{\min}}\Big)^{j+1}  \Big(\frac{\kappa\Gamma_{\min}}{2M_1}\Big)^j\|Q\|_{\cP_{E,C\cap Y }^{[\kappa]}} \leq  \frac{2 M_1}{\kappa \Gamma_{\min}} \|Q\|_{\cP_{E,C\cap Y }^{[\kappa]}},
\end{aligned}
$$
namely
\eqref{stimaccia} and \eqref{stimacru}. 
\end{proof}

The following ``Cauchy'' type estimate 
for homogeneous polynomials holds. 
\begin{lemma}
    Let  $P$ be a  $\kappa$-homogeneous polynomial in $\cP^{[\kappa]}_{E, Z}$. Then, for any $v\in E$,
    \begin{equation}\label{cauchy.pol}
\|\di P(\cdot )[v]\|_{\cP^{[\kappa-1]}_{E, Z}}
\leq  \kappa
\| P\|_{\cP^{[\kappa]}_{E, Z}}  \|v \|_E \, .
\end{equation}
\end{lemma}

\begin{proof}
Differentiating a polynomial 
$P(x) = \sum_{|\alpha|=\kappa} p_\alpha x^\alpha$ along 
a direction $v \in E $ 
we have 
$$
\di P(x)[v] = \sum_{j=1}^\tq\sum_{|\alpha|=\kappa}  \alpha_j  p_\alpha 
x^{\alpha-\te_j} v_j = \sum_{|\beta|=\kappa-1 }\Big( \sum_{j=1}^\tq (\beta_j + 1) v_j  p_{\beta+\te_j}\Big) x^\beta,
$$
where $\te_j$, $j=1,\dots,\tq$, is the $j$-th vector of the canonical basis of $\C^\tq$. Consequently,
\begin{align*}
    \|\di P(\cdot )[v]\|_{\cP^{[\kappa-1]}_{E, Z}}
&= \sum_{|\beta|=\kappa-1 }\Big\| \sum_{j=1}^\tq (\beta_j + 1)v_j  p_{\beta+\te_j} \Big\|_Z \leq \sum_{|\beta|=\kappa-1 } \sum_{j=1}^\tq |v_j| (\beta_j+1) \| p_{\beta+\te_j}\|_Z\\
&\leq \|v\|_E \sum_{j=1}^\tq \sum_{|\alpha|=\kappa \atop \alpha_j \geq 1 }   \alpha_j \| p_{\alpha}\|_Z \leq \|v\|_E \sum_{|\alpha|=\kappa  }   \sum_{j=1}^\tq  \alpha_j \| p_{\alpha}\|_Z = 
\|v\|_E \, \kappa \sum_{|\alpha|=\kappa  } \| p_{\alpha}\|_Z 
\end{align*}
proving  \eqref{cauchy.pol}.
\end{proof}

As a corollary we get: 
\begin{lemma}
    Let  $P, Q$ be  homogeneous polynomials respectively in $\cP^{[\kappa_1]}_{E, Z}$ and $\cP^{[\kappa_2]}_{E, X}$. Then
\begin{equation}\label{compo.pol}
\|\di P(\cdot )[\Pi_E Q(\cdot)]\|_{\cP^{[\kappa_1+\kappa_2-1]}_{E, Z}}
\leq  C_E \kappa_1  
\| P\|_{\cP^{[\kappa_1]}_{E, Z}}  \|Q \|_{\cP^{[\kappa_2]}_{E, X}}  \, ,
\end{equation}
where 
$ C_E := \|\Pi_E\|_{\cL(X,E)}$ is the norm of the projection  
$\Pi_E:X\to E$ onto $E$ defined below \eqref{decofin}.
\end{lemma}

\begin{proof}
Writing  $Q= \sum_{|\alpha|=\kappa_2} q_\alpha x^\alpha$ we have
\be\label{pas0}
\di P(x)[\Pi_E Q(x)] = \sum_{|\alpha|=\kappa_2} \di P(x) [\Pi_E q_\alpha] x^\alpha
= \sum_{|\alpha|=\kappa_2} R_\alpha(x)
\ee
where $ R_\alpha(x) = \di P(x) [\Pi_E q_\alpha] x^\alpha $ is a polynomial of degree
$ \kappa_1 - 1 + \kappa_2 $.
In  view of \eqref{Ppi}
multiplying a polynomial by a monomial  $ x^\alpha $ 
does not change the norm and therefore
\be\label{pasin}
\|R_\alpha \|_{\cP^{[\kappa_1+\kappa_2-1]}_{E, Z}} 
=  \| \di P(\cdot ) [\Pi_E q_\alpha]  \|_{\cP^{[\kappa_1-1]}_{E, Z}} 
\stackrel{\eqref{cauchy.pol}}{\leq} \kappa_1 \| \Pi_E \|_{\cL(X,E)} \|P\|_{\cP^{[\kappa_1]}_{E, Z}}   \|q_\alpha\|_X \, .  
\ee
By \eqref{pas0} and \eqref{pasin}
we deduce  \eqref{compo.pol}.
\end{proof}

\subsection{Contraction}

We look for a solution of \eqref{ciochevoglio} by means of a contraction argument in a space of {\it majorant analytic} functions that we now introduce. 
Given $\rho >0$ and a Banach space $ Z $,  we denote by $\cA_{E,\rho,Z}$ the Banach space of power series  
\begin{equation}\label{normA}
\cA_{E,\rho,Z} := \Big\{  
\Phi = \sum_{\kappa \geq 0} \Phi^{[\kappa]}(x) \, , \quad 
\Phi^{[\kappa]}(x) \in \cP^{[\kappa]}_{E,Z} \, , \quad \|\Phi\|_{\rho,Z}:=
\sum_{\kappa \geq 0} \norm{\Phi^{[\kappa]}}_{\cP_{E,Z}^{[\kappa]}}
\rho^\kappa  < + \infty 
\Big\} \, .
\end{equation}
Any function $ \Phi $ in $  \cA_{E,\rho,Z} $ is 
holomorphic  in  
$ {\bf D}^E_\rho:=\{x\in E:\|x\|_E<\rho\} $
and 
$$ 
\sup_{x \in {\bf D}^E_\rho} \| \Phi(x) \|_Z \leq \|\Phi \|_{\rho,Z} \, .
$$
Given $n \in \N$, we denote by $\cA^{[\geq n]}_{E,\rho,Z}$ the closed 
subspace of $\cA_{E,\rho,Z}$ of maps 
whose Taylor series starts at order $|\kappa|=n$. 
We shall refer to a  function $ \Phi $ in $  \cA_{E,\rho,Z} $ 
as a {\it majorant analytic} function.  

\begin{proposition}{\bf (Contraction in analytic spaces)} \label{prop:contraction}
    There exist $\rho_0 \in (0,1) $, $ \tB >0$ such that for every $\rho \in (0, \rho_0)$, the map 
\begin{equation}\label{cG}
   \cG(\phi):=  \big( \cS^{\sL_E}_{\sL_C} \big)^{-1}
\Big[ -\Pi_C \sN ( x + \phi (x) )+ \di \phi  (x) \big[ 
\sL^C_E \phi (x)  + \Pi_E \sN ( x + \phi (x) ) \big] \Big] 
\end{equation}
    is a contraction in the ball
    \be\label{ball.contr}
B_\rho:= \left\lbrace
\phi \in\cA_{E,\rho,C\cap Y}^{[\geq2]} \ | \
\quad
\|\phi \|_{\rho,Y}\leq \tB \rho^2 \right\rbrace \, . 
\ee
Consequently, the fixed point equation \eqref{ciochevoglio} has a unique 
analytic solution in the ball $B_\rho$.
\end{proposition}

The rest of the section is devoted to the proof of Proposition
\ref{prop:contraction}.

First, as a corollary of Proposition \ref{lem:gainkappa} we deduce 
the invertibility of the Sylvester operator $ \cS^{\sL_E}_{\sL_C} $ on analytic functions, {\em without loss of analyticity radius}. 

\begin{lemma}\label{lemmanoloss}
{\bf (Invertibility of the Sylvester operator on analytic functions)}
Assume \eqref{Hypfiner} and \eqref{weaknonresonanceC}.
  Then, for any $\Psi \in \cA_{E,\rho,C}^{[\geq2]}$, there is a unique solution 
   $\Phi \in \cA_{E,\rho,C\cap Y}^{[\geq2]}$ of the equation 
   $\cS^{\sL_E}_{\sL_C}\Phi = \Psi$. The inverse operator satisfies 
   \begin{equation}\label{primchevo}
\norm{ \big( \cS^{\sL_E}_{\sL_C} \big)^{-1} \Psi}_{\rho, Y} \leq 2  M \norm{\Psi}_{\rho, X}
   \end{equation}
   where  $M$ is the constant in \eqref{eq:inverseC}.
\end{lemma}

\begin{proof}
Given  $\Psi = \sum_{\kappa \geq 2} \Psi^{[\kappa]}$, the unique solution 
of the equation  $\cS^{\sL_E}_{\sL_C}\Phi = \Psi$ 
is  $\Phi = \sum_{\kappa \geq 2} \Phi^{[\kappa]}$ with 
$\Phi^{[\kappa]} := \Big( \cS^{\sL_E}_{\sL_C} \Big)^{-1} \Psi^{[\kappa]}$ for any $\kappa \geq 2$.  By \eqref{stimaccia}, we have
    \begin{equation}
        \| \Phi^{[\kappa]} \|_{\cP_{E,C\cap Y }^{[\kappa]}} \leq 2 M \| \Psi^{[\kappa]} \|_{\cP_{E,C}^{[\kappa]}} .
    \end{equation}
 In view of the definition of the norm \eqref{normA}, we have
 $$
 \| \Phi \|_{\rho,Y} = \sum_{\kappa\geq 2} \| \Phi^{[\kappa]} \|_{\cP_{E,C\cap Y }^{[\kappa]}} \rho^\kappa \leq 2 M \sum_{\kappa\geq 2} \| \Psi^{[\kappa]} \|_{\cP_{E,C}^{[\kappa]}} \rho^\kappa = 2M \| \Psi \|_{\rho,X} ,
 $$
 which gives \eqref{primchevo}.
\end{proof}
 
\begin{lemma} \label{lem:derivterm}
Assume \eqref{Hypfiner} and \eqref{weaknonresonanceC}. Then 
the bilinear form
\begin{equation}
    \label{cB}
\sB : \cA^{[\ge2]}_{E,\rho,C\cap Y} \times \cA^{[\ge1]}_{E,\rho,X}
\to   \cA^{[\ge2]}_{E,\rho,C\cap Y} \, , 
\ (\phi,g) \mapsto 
\sB(\phi,g) := \big(\cS^{\sL_E}_{\sL_C}\big)^{-1}\big[\di\phi\,[\Pi_Eg]\big] 
\end{equation}
is well-defined and bounded by
\begin{equation}\label{derivest}
\|\sB(\phi,g)\|_{\rho,Y}\leq \frac{K_\sB}\rho\,\|\phi\|_{\rho,Y}\,\|g\|_{\rho,X},\qquad K_\sB:=\dfrac{2 M_1 \|\Pi_E\|_{\cL(X,E)} }{\Gamma_{\rm min}}\,.
\end{equation}
\end{lemma}

\begin{proof}
    Expanding $\phi = \sum_{p \geq 2} \phi^{[p]}$
    and $g = \sum_{q \geq 1} g^{[q]}$, we have 
    \be\label{espr1}
    \sB(\phi, g) = \sum_{\kappa \geq 2} \sB^{[\kappa]} \ , \qquad 
    \sB^{[\kappa]}:= 
    \big(\cS^{\sL_E}_{\sL_C}\big)^{-1}
    \Big[\sum_{p \geq 2, q \geq 1 \atop p+q-1 = \kappa} \di \phi^{[p]} [\Pi_E g^{[q]}] \Big] \, . 
    \ee
Therefore
   \begin{align*}
       \|\sB(\phi,g)\|_{\rho,Y}&=\ \; \sum_{\kappa \geq 2} \|\sB^{[\kappa]}\|_{\cP_{E,C\cap Y}^{[\kappa]}} \rho^\kappa 
       \stackrel{\eqref{espr1},\eqref{stimacru}}{\leq}
       \sum_{\kappa \geq 2} \frac{2M_1}{\kappa \Gamma_{\min}} \Big\| \sum_{p \geq 2, q \geq 1 \atop p+q-1 = \kappa} \di \phi^{[p]} [\Pi_E g^{[q]}] \Big\|_{\cP_{E,C\cap Y}^{[\kappa]}} \rho^\kappa
       \\
       &\leq\ \;  \frac{2M_1}{\Gamma_{\min}}  \sum_{p \geq 2, q \geq 1} 
       \frac{1}{p+q-1}\Big\|  \di \phi^{[p]} [\Pi_E g^{[q]}] \Big\|_{\cP_{E,C\cap Y}^{[p+q-1]}} \rho^{p+q-1}
       \\
       &\!\!\!\!\stackrel{\eqref{compo.pol}}{\leq}
     \frac{2M_1 }{\Gamma_{\min}} \|\Pi_E\|_{\cL(X,E)}
      \sum_{p \geq 2, \, q \geq 1} 
       \frac{p}{p+q-1} 
        \norm{\phi^{[p]}}_{\cP^{[p]}_{E, Y}} \norm{g^{[q]}}_{\cP^{[q]}_{E, X}} \, \rho^{p+q-1}\\
        & \leq\ \;   \frac{2M_1 }{\Gamma_{\min} } \|\Pi_E\|_{\cL(X,E)}
        \frac{1}{\rho}  
        \Big( \sum_{p \geq 2} \norm{\phi^{[p]}}_{\cP^{[p]}_{E, Y}} \rho^p \Big) \, 
         \Big( \sum_{q \geq 1} \norm{g^{[q]}}_{\cP^{[q]}_{E, X}} \rho^q \Big) 
   \end{align*}
   which proves  \eqref{derivest}.
\end{proof}

The last  ingredient to prove the contraction is  a composition result
of analytic functions.

\begin{lemma} {\bf (Analytic composition)}
\label{lem:substitution}
Assume \eqref{assN}. Then there exist $r>0$ and
$K_\sN\geq 0$
such that, for every $\rho>0$, 
the composition map 
\begin{equation}
\label{Nstar}
\sN_\star:
\big\{\Phi\in\cA_{E,\rho,Y}:
\|\Phi\|_{\rho,Y}<r\big\}
\longrightarrow \cA_{E,\rho,X},
\qquad
\sN_\star(\Phi):=\sN\circ\Phi \  
\end{equation}
is well defined and analytic.
Moreover,
$
\sN_\star(0)=0$, $
\di\sN_\star(0)=0
$, and 
for any $\Phi,\Psi\in\cA_{E,\rho,Y}$ with 
$\|\Phi\|_{\rho,Y},\|\Psi\|_{\rho,Y}<r$, one has
\begin{equation}
\label{eq:lip}
\|\sN_\star(\Phi)-\sN_\star(\Psi)\|_{\rho,X}
\leq
K_\sN
\bigl(\|\Phi\|_{\rho,Y}+\|\Psi\|_{\rho,Y}\bigr)
\|\Phi-\Psi\|_{\rho,Y}.
\end{equation}
\end{lemma}

\begin{proof}
By \eqref{assN} there is $ r_1 > 0 $ so that
 $ \sN $ is bounded on the closed ball
 $ B_{r_1}^Y = \{ y \in Y : \| y \|_Y \leq r_1 \} \subset \Omega_0 $.
For any $ y \in B_{r_1}^Y $ we have expansion in power series expansion 
\be\label{Nytaylor}
\sN(y)=\sum_{m\geq 2} \check N_m(y,\ldots,y)  \ , \quad 
  N_m(y) := \frac{1}{m!} \di^m \sN(0)[y]^m \, , 
\ee
where  $\check N_m(y_1,\ldots,y_m)$ is 
the $m$-multilinear symmetric continuous form associated to the polynomial  $N_m(y)$.
By applying first the polarization formula (see \cite[Theorem 1.10]{Mujica1986})  and then Cauchy's estimate on $ N_m $, one obtains
\be\label{boundN}
    \norm{ \check N_m}_{\mathcal L^m(Y,X)}  := \sup_{\norm{y_j}_Y \leq 1} \norm{\check N_m(y_1,\ldots,y_m)}_X \leq e^m \sup_{\norm{y}_Y \leq 1}\norm{N_m(y)}_X 
     \leq \frac{e^m}{r_1^m}    C_1 ,  
\ee
where $ C_1 := \sup_{\norm{y}_Y \leq r_1} \norm{\sN(y)}_{X}  < + \infty $. 

For any $ \|\Phi \|_{\rho,Y} < r_1 $ the composition of  
analytic  functions $ \sN (\Phi (x) ) $ is well defined and expands as
\be\label{sNphi}
\sN (\Phi (x) )
= 
\sum_{m\geq 2}\check N_m\big(\Phi(x),\ldots,\Phi(x)\big) \, . 
\ee
$\bullet\quad${\sc Claim.} 
{\it Let $\rho>0$. Each $\check N_m$ induces a continuous $m$-linear symmetric map
$ \check N_m:
(\cA_{E,\rho,Y})^m
\to 
\cA_{E,\rho,X}  $  satisfying}
\begin{equation}
\label{eq:pi-multilinear-bound}
\|\check N_m(\Phi_1,\ldots,\Phi_m)\|_{\rho,X}
\leq
\| \check N_m \|_{{\cal L}^m (Y,X)}
\prod_{j=1}^m\|\Phi_j\|_{\rho,Y}.
\end{equation}
Indeed, expanding each $\Phi_j \in \cA_{E,\rho,Y}$, $j = 1, \ldots, m$ in power series
\[
\Phi_j(x) = \sum_{\kappa \geq 0}
\Phi_j^{[\kappa]}(x)  \ , \quad \Phi_j^{[\kappa]}(x) \in \cP^{[\kappa]}_{E,Y} \, , \quad \|\Phi_j\|_{\rho,Y}:=
\sum_{\kappa \geq 0} \norm{\Phi_j^{[\kappa]}}_{\cP_{E,Y}^{[\kappa]}}
\rho^\kappa \, , 
\]
and substituting in $\check N_m(\Phi_1,\ldots,\Phi_m) $, we get 
\be\label{pass0}
\begin{aligned}
& \check N_m(\Phi_1,\ldots,\Phi_m) 
= \sum_{\kappa \geq 0} 
\big(\check N_m(\Phi_1,\ldots,\Phi_m) \big)^{[\kappa]} \quad \text{where}  \\
& 
\big(\check N_m(\Phi_1,\ldots,\Phi_m) \big)^{[\kappa]} := \sum_{\kappa_1 + \cdots +\kappa_m = \kappa}
\check N_m(\Phi_1^{[\kappa_1]},\ldots,\Phi_m^{[\kappa_m]})
\end{aligned}
\ee
is a polynomial of degree $ \kappa $. We observe that 
\be\label{pass1}
\norm{ \big(\check N_m(\Phi_1,\ldots,\Phi_m) \big)^{[\kappa]}}_{\cP_{E, X}^{[\kappa]}} \leq 
\sum_{\kappa_1 + \cdots +\kappa_m = \kappa} 
 \norm{ \check N_m}_{\mathcal L^m(Y,X)}\prod_{j=1}^m\|\Phi_j^{[\kappa_j]}\|_{\cP_{E, Y}^{[\kappa_j]}}.
\ee
Indeed expanding each $ \Phi_j^{[\kappa_j]} = \sum_{|\alpha^j|= \kappa_j} 
p_{j,\alpha^j} x^{\alpha^j} $,  
the coefficient of $x^\beta$ in
$ { \check N_m} \big(\Phi_1^{[\kappa_1]},\ldots,\Phi_m^{[\kappa_m]}\big) $ 
is $\sum_{\alpha^1+\cdots+\alpha^m=\beta}
 { \check N_m}\big(p_{1,\alpha^1},\ldots,p_{m,\alpha^m}\big) $,
and the sum over $|\beta | = \kappa_1 + \ldots + \kappa_m $ of the norms of these coefficients is bounded by
$  \norm{ \check N_m}_{\mathcal L^m(Y,X)} \prod_{j=1}^m \sum_{|\alpha^j|= \kappa_j}\|p_{j,\alpha^j}\|_{Y}$.

In conclusion, 
recalling the definition of the 
norm \eqref{normA}, by \eqref{pass0}, \eqref{pass1} we deduce 
\begin{align*}
\|\check N_m(\Phi_1,\ldots,\Phi_m)\|_{\rho,X}
& \leq 
\sum_{\kappa\geq  0}\rho^{\kappa}
\norm{ \big(\check N_m(\Phi_1,\ldots,\Phi_m) \big)^{[\kappa]}}_{\cP_{E, X}^{[\kappa]}}\\
&
\stackrel{\eqref{pass1}} \leq  \norm{ \check N_m}_{\mathcal L^m(Y,X)}
\sum_{\kappa_1,\ldots,\kappa_m \geq 0}
\rho^{\kappa_1+\cdots+\kappa_m}
\prod_{j=1}^m\|\Phi_j^{[\kappa_j]}\|_{\cP_{E, Y}^{[\kappa_j]}}
\\
&=
 \norm{ \check N_m}_{\mathcal L^m(Y,X)}
\prod_{j=1}^m
\Big(
\sum_{\kappa_j\geq 0}
\rho^{\kappa_j}\|\Phi_j^{[\kappa_j]}\|_{\cP_{E, Y}^{[\kappa_j]}}
\Big) 
\leq
 \norm{ \check N_m}_{\mathcal L^m(Y,X)}\prod_{j=1}^m\|\Phi_j\|_{\rho,Y} 
\end{align*}
proving \eqref{eq:pi-multilinear-bound}. 
Let us conclude 
the proof of Lemma \ref{lem:substitution}. 
In view of \eqref{Nytaylor} and  \eqref{boundN}, 
for any $\|\Phi\|_{\rho,Y}\leq r$ with $r<e^{-1}r_1$, 
the function 
$ F(\Phi)
:=
\sum_{m\geq 2}\check N_m(\Phi,\ldots,\Phi) $ 
converges in $\cA_{E,\rho,X}$, uniformly on every ball
$\|\Phi\|_{\rho,Y}\leq r$ with $r<e^{-1}r_1$. 
Thus $F$ is a locally uniformly convergent series
of continuous homogeneous polynomials, and hence
is holomorphic on $\{\|\Phi\|_{\rho,Y}<r\}$.
In view of \eqref{sNphi} and analyticity 
we have  that $F=\sN_\star$. 
Its expansion starts at degree $2$,
so
$\sN_\star(0)=0$, $
\di\sN_\star(0)=0$. 
For every $\|\Psi\|_{\rho,Y}<r$ and $\wh \Psi \in \cA_{E,\rho, Y}$, the derivative
$ \di\sN_\star(\Psi)[\hat \Psi]
= \sum_{m\geq 2}
m\check N_m(\Psi,\ldots,\Psi, \hat \Psi) $   
 can be estimated similarly.
Using \eqref{eq:pi-multilinear-bound} and \eqref{boundN}, we obtain, 
provided $ r < e^{-1} r_1$, 
\be\label{meanval}
\|\di\sN_\star(\Psi)[\hat \Psi]\|_{\rho,X} \leq
C_1 
\sum_{m\geq 2}
m \left(\frac{e}{r_1} \right)^m  \|\Psi\|_{\rho,Y}^{m-1}\|\hat \Psi\|_{\rho,Y}
\leq
L_r\|\Psi\|_{\rho,Y}\|\hat\Psi\|_{\rho,Y} \ . 
\ee
Finally for any $\Phi,\Psi\in\cA_{E,\rho,Y}$ with 
$\|\Phi\|_{\rho,Y},\|\Psi\|_{\rho,Y}<r$, the whole segment
$\Theta_t:=(1-t)\Psi+t\Phi$, $0\leq t\leq 1$,
lies in the domain of $\sN_\star$ and, by the mean value theorem
we deduce  \eqref{eq:lip} with $ K_\sN := L_r/2 $.
\end{proof}

\begin{proof}[Proof of Proposition \ref{prop:contraction}]
Let $ \rho \in (0,\rho_0) $. 
In view of the definition of the polynomial norm
\eqref{Ppi} and \eqref{normA}
for any $ \phi  $ in the ball 
$ B_\rho   $ in \eqref{ball.contr},   
the analytic function 
$\Phi(x) :=  x +  \phi(x) $ has norm
\be\label{quadra}
\|\Phi\|_{\rho,Y} = \rho C_{\rm id}  + \|\phi\|_{\rho,Y}   
\leq \rho C_{\rm id} + \tB \rho^2  \leq 2   C_{\rm id} \rho \quad
\text{provided} \quad \tB \rho  \leq   C_{\rm id} \, , 
\ee
where $ C_{\rm id} := \sum_{j=1}^\tq \| e_j \|_Y  $.
 Therefore if
\be\label{primac}
 \tB \rho  \leq   C_{\rm id} \, , \quad 4 C_{\rm id} \rho \leq r   
\ee
where  $ r > 0 $ is defined in Lemma \ref{lem:substitution}, 
$ \|\Phi\|_{\rho,Y} \leq r/ 2 < r $ and 
the composed function 
$ \sN (x + \phi(x) )$ is well defined, analytic, and  belongs to 
$ \cA_{E,\rho,X}^{[\geq2]} $.    
Assuming \eqref{primac}, 
in view of Lemmata \ref{lemmanoloss}, \ref{lem:derivterm} and 
\ref{lem:substitution}, the nonlinear operator $\cG$ in \eqref{cG} maps the ball 
 $B_\rho  $ 
 in \eqref{ball.contr} into  $ \cA_{E,\rho,C\cap Y}^{[\geq2]}$ and,
 for any $\phi \in B_\rho $,
$$
\begin{aligned}
\left\|
\cG(\phi)
\right\|_{\rho,Y}
& \leq 2M \|\Pi_C\|_{\cL(X)} \| \sN_\star(\Phi) \|_{\rho,X} + \frac{K_\sB}{\rho} {\norm{\phi}_{\rho, Y}} \| \sL^{C}_{E}
\phi(x) +  \sN_\star(\Phi) \|_{\rho,X} \\
& \leq 2 M \|\Pi_C\|_{\cL(X)} K_{\sN} \|\Phi \|_{\rho,Y}^2 + \frac{K_\sB \| \sL^C_E \|_{\cL(Y,E)}}{\rho} \|\phi\|^2_{\rho,Y} + \frac{K_\sB K_\sN }{\rho} \| \phi\|_{\rho,Y} \|\Phi\|_{\rho,Y}^2 \\
& \stackrel{\eqref{quadra}} \leq
K_1   
\Big( \rho^2   + \frac{1}{\rho} \|\phi\|^2_{\rho,Y} \Big) 
\leq  K_1 \rho^2   + K_1  \tB^2 \rho^3 
\end{aligned}
$$
where $ K_1 := K_1 (M,K_{\sN},K_\sB, \| \sL^C_E \|_{\cL(Y,E)},\|\Pi_C\|_{\cL(X)}) \geq 1   $ is a constant. 
Consequently, taking 
\be\label{primatB}
\tB := 2 K_1  \, , \quad 0 < \rho < \rho_0 := 
\min \Big\{  \frac{1}{4 K_1^2}, \frac{r}{4C_{\rm id}}, \frac{C_{\rm id}}{2 K_1} \Big\} \, , 
\ee
we deduce that, for any $\phi \in B_\rho$,
$ \left\| \cG(\phi) \right\|_{\rho,Y}   \leq \tB \rho^2  $, namely 
$\cG$ maps the ball $B_\rho$ into itself. 
The proof that $\cG$ is a contraction is similar 
and we conclude that 
$\cG$ is a contraction on the ball $B_\rho$ for any $ \rho \in (0,\rho_0) $. 
\end{proof}

Theorem \ref{thm:main2} follows by Proposition \ref{prop:contraction}, defining the vector field $ \cR $ by \eqref{Rdato}.

\subsection{Regularity}\label{sec:regu}

This section is devoted to the proof of Theorem \ref{thm:equiv-regularity}. 

The following simple 
characterization of holomorphic functions along the scale $ \{ Z^s \}_{s \geq s_0}$ holds.  

\begin{lemma}\label{lem:closed-emb}
Let $s\geq s_0$ and $O$ be an open subset of a complex Banach space and $f:O\to Z^{s+1}$.
Then $f$ is holomorphic into $Z^{s+1}$ if and only if $f$ and $\pa_jf$,
$j=1,\dots,d$, are holomorphic into $Z^s$.
\end{lemma}

Equivariance implies that the 
vector field in \eqref{anvf} is actually 
analytic at any level of the scale 
generated by translations.  

\begin{lemma}{\bf (Analyticity of the vector field along the scale)} \label{cor:X-scale}
For any integer $n\ge0$, the map 
$ \cX:\Omega\cap Z^{s_*+n}\to Z^{s_*-m+n} $ is holomorphic, 
and, for any $u\in\Omega\cap Z^{s_*+n+1}$,
\begin{equation}\label{dereqX}
\pa_j\cX(u)=\di\cX(u)[\pa_ju] \, ,\qquad j=1,\ldots,d \, .
\end{equation}
In particular, for $u\in\Omega\cap Z^{s_*+n}$, the operator $\di\cX(u)$ maps
$Z^{s_*+n}$ into $Z^{s_*-m+n}$ continuously.
\end{lemma}

Lemma \ref{cor:X-scale} 
is actually a corollary of the following 
general result. 

\begin{lemma}{\bf (Equivariant lifting)} \label{lem:lifting}
Let $\{Z^s\}_{s \geq s_0}$ and $\{\tilde Z^s\}_{s \geq\tilde s_0}$ be two scales
satisfying \eqref{assG} with respect to groups $\{\tau_\theta\}$ and
$\{\tilde\tau_\theta\}$, $\theta\in\R^d$, with generators $\pa_j$ and
$\tilde\pa_j$. Let $a\ge s_0$, $b\ge\tilde s_0$, let $V\subset Z^a$ be open
and let $G:V\to\tilde Z^b$ be holomorphic and equivariant, in the sense that
\begin{equation}\label{eq:lift-equiv}
G(\tau_\theta v)=\tilde\tau_\theta G(v) \, ,\qquad
\forall\,\theta\in\R^d \, ,\ \forall\, v\in V \ \text{such that}\
\tau_\theta v\in V \, .
\end{equation}
Then, for every integer $n\ge0$,
\begin{enumerate}
\item $G$ maps $V\cap Z^{a+n}$ into $\tilde Z^{b+n}$ and
$G:V\cap Z^{a+n}\to\tilde Z^{b+n}$ is holomorphic;
\item for any $v\in V\cap Z^{a+n+1}$ and $j=1,\dots,d$,
\begin{equation}\label{eq:lift-derivative}
\tilde\pa_j G(v)=\di G(v)[\pa_jv] \, .
\end{equation}
\end{enumerate}
\end{lemma}

Note that  the differential of
$G:V\cap Z^{a+n}\to\tilde Z^{b+n}$ at a point $v$ is the restriction to
$Z^{a+n}$ of the differential of $G:V\to\tilde Z^b$. Hence we write
$\di G(v)$ at every level.

\begin{proof}
We argue by induction on $n$. At $n=0$ there is nothing to prove. Assume that
item 1  holds for $n$, fix $v\in V\cap Z^{a+n+1}$ and $j=1,\dots,d$. We now show the result for $n+1$.

{\sc Step 1: differentiability along the translations.} By
\eqref{eq:scale-generator}, one has $v\in D(\pa_j|_{Z^{a+n}})$, namely, at $\vartheta=0$, the curve
$\vartheta\mapsto\tau^j_\vartheta v$ is differentiable  as a
map into $Z^{a+n}$, and its derivative is $\pa_jv$. In particular it is continuous
at $\vartheta=0$, and one has $\tau^j_\vartheta v\in V\cap Z^{a+n}$ for
$|\vartheta|$ small. The mapping
$\vartheta\mapsto G(\tau^j_\vartheta v)$ is differentiable at $\vartheta=0$
in $\tilde Z^{b+n}$, with derivative $\di G(v)[\pa_jv]$.

{\sc Step 2: use of the equivariance.} In view of \eqref{eq:lift-equiv}, one has 
$G(\tau^j_\vartheta v)=\tilde\tau^j_\vartheta G(v)$ for $|\vartheta|$ small. By Step 1 the difference quotients $\vartheta^{-1}(\tilde\tau^j_\vartheta G(v)-G(v))$ converge in $\tilde Z^{b+n}$ to $\di G(v)[\pa_jv]$. Thus, by \eqref{eq:domain-generator},
$G(v)\in D(\tilde\pa_j|_{\tilde Z^{b+n}})$ and \eqref{eq:lift-derivative} holds, namely, by \eqref{eq:scale-generator}, one has $G(v)\in\tilde Z^{b+n+1}$.

{\sc Step 3: holomorphy at level $n+1$.} The set $V\cap Z^{a+n+1}$ is open in
$Z^{a+n+1}$. The map $v\mapsto G(v)$ is holomorphic from $V\cap Z^{a+n+1}$
into $\tilde Z^{b+n}$, by the inductive assumption and the continuity of
$Z^{a+n+1}\hookrightarrow Z^{a+n}$. By \eqref{eq:lift-derivative}, also
$v\mapsto\tilde\pa_jG(v)=\di G(v)[\pa_jv]$ is holomorphic from
$V\cap Z^{a+n+1}$ into $\tilde Z^{b+n}$, being the composition of the
holomorphic map $(v,w)\mapsto\di G(v)[w]$, defined on
$(V\cap Z^{a+n})\times Z^{a+n}$, with the continuous affine map
$v\mapsto(v,\pa_jv)$ from $Z^{a+n+1}$ into $Z^{a+n}\times Z^{a+n}$ (recall
 \eqref{eq:norm-equivalence}). By Lemma
\ref{lem:closed-emb}, $G:V\cap Z^{a+n+1}\to\tilde Z^{b+n+1}$ is holomorphic.
\end{proof}

The hypotheses \eqref{Hypfiner} and \eqref{weaknonresonanceC} 
of Theorem \ref{thm:main2} provide a point $ \mu $ 
of the resolvent set of $\sL=\di\cX(u_0)$ in the right half plane, specifically of the form 
$\mu:=\alpha\cdot\lambda$ with 
$|\alpha | $ sufficiently large. 
Indeed  if   $|\alpha| \gg 1 $,
then  $\mu\notin\sigma(\sL_E) $
and $\mu\in\rho(\sL_C)$ by
\eqref{weaknonresonanceC}. Overall  
 $\mu-\sL:Y\to X$ is bijective, and its inverse is,
 with 
respect to the decomposition \eqref{decofin}, 
\begin{equation}\label{eq:block-inverse}
(\mu-\sL)^{-1}=
\begin{bmatrix}
(\mu-\sL_E)^{-1} & (\mu-\sL_E)^{-1}\sL^C_E(\mu-\sL_C)^{-1}\\
0 & (\mu-\sL_C)^{-1}
\end{bmatrix}
\in\cL(X,Y) \, .
\end{equation}
This proves that $ \mu $ belongs to  the resolvent 
set $ \rho(\sL)$. 
 Since
$u\mapsto\di\cX(u)\in\cL(Z^{s_*},Z^{s_*-m})$ is holomorphic on $\Omega$, the set
\begin{equation}\label{defU}
U:=\Big\{u\in\Omega\ :\
\big\|(\mu-\sL)^{-1}\big\|_{\cL(Z^{s_*-m},Z^{s_*})}\,
\big\|\di\cX(u)-\di\cX(u_0)\big\|_{\cL(Z^{s_*},Z^{s_*-m})}<\tfrac12\Big\}
\end{equation}
is an open neighbourhood of $u_0$ in $Z^{s_*}$, and, by a Neumann series,
for any $u\in U$ the operator $\mu-\di\cX(u):Z^{s_*}\to Z^{s_*-m}$ is
invertible, with inverse
\begin{equation}\label{firstneu}
M(u):=(\mu-\di\cX(u))^{-1}
\in\cL(Z^{s_*-m},Z^{s_*}) \, .
\end{equation}
The resolvent operator  
$u\mapsto M(u)$ is holomorphic on $U$.

Relying on Lemma \ref{lem:lifting} we can prove
analyticity of the map $ (u,f) \mapsto M(u) f  $ 
at any level of the scale
generated by the translations. 

\begin{lemma}{\bf (Regularity of the resolvent along the scale)} \label{lem:frozen}
Under assumptions \eqref{Hypfiner}, \eqref{weaknonresonanceC}, \eqref{inclc} and \eqref{assG} the following holds. For every integer $n\ge0$:
\begin{enumerate}
\item for every $u\in U\cap Z^{s_*+n}$, the operator $M(u)$ in \eqref{firstneu} maps $Z^{s_*-m+n}$ into
$Z^{s_*+n}$, and the map
\begin{equation}\label{eq:M-hol}
\mathsf{M}_n:\big(U\cap Z^{s_*+n}\big)\times Z^{s_*-m+n}\longrightarrow Z^{s_*+n}\, ,\qquad \mathsf{M}_n:(u,f)\longmapsto M(u)f\,,
\end{equation}
is holomorphic;
\item for every $u\in U\cap Z^{s_*+n}$, the operator
$\mu-\di\cX(u):Z^{s_*+n}\to Z^{s_*-m+n}$ is an isomorphism with inverse
$M(u)|_{Z^{s_*-m+n}}$.
\end{enumerate}
\end{lemma}

\begin{proof}
{\sc Equivariance of $M$.} Let $u\in U$ and $\theta\in\R^d$ with
$\tau_\theta u\in U$. The set $\Omega\cap\tau_\theta^{-1}(\Omega)$ is an open neighborhood of $u$ in $Z^{s_*}$ and, by \eqref{equivatheta}, $\cX(\tau_\theta v)=\tau_\theta\cX(v)$ for every $v\in \Omega\cap\tau_\theta^{-1}(\Omega)$. By differentiating at
$v=u$, one obtains $\di\cX(\tau_\theta u)\tau_\theta=\tau_\theta\di\cX(u)$ on
$Z^{s_*}$, which gives $\mu-\di\cX(\tau_\theta u)=\tau_\theta(\mu-\di\cX(u))\tau_\theta^{-1}$.
The inversion of the latter formula gives
\begin{equation}\label{eq:M-equiv}
M(\tau_\theta u)\,\tau_\theta f=\tau_\theta\, M(u)f \, ,
\qquad\forall f\in Z^{s_*-m}\, .
\end{equation}

{\sc Item 1.} Consider the scale
$\hat Z^s:=Z^s\times Z^{s-m}$, $s \geq s_0+m$, with norm
$\|(u,f)\|_s:=\|u\|_s+\|f\|_{s-m}$, and the diagonal action
$\hat\tau_\theta(u,f):=(\tau_\theta u,\tau_\theta f)$. It satisfies
\eqref{assG}: the difference quotients of $(u,f)$ converge in $\hat Z^s$ if and
only if those of $u$ and $f$ converge in $Z^s$ and $Z^{s-m}$ respectively, so
that the generators are $\hat\pa_j(u,f)=(\pa_ju,\pa_jf)$ and
$\hat Z^{s+1}=\bigcap_jD(\hat\pa_j|_{\hat Z^s})$. The map $\mathsf{M}_0 : U\times Z^{s_*-m}\subset\hat Z^{s_*}\to Z^{s_*}$ 
is holomorphic, and by \eqref{eq:M-equiv} it satisfies
$\mathsf{M}_0(\hat\tau_\theta(u,f))=\tau_\theta \mathsf{M}_0(u,f)$ whenever
$(u,f),\hat\tau_\theta(u,f)\in U\times Z^{s_*-m}$. Lemma \ref{lem:lifting} with $a=b=s_*$
gives item 1, since $(U\times Z^{s_*-m}) \cap\hat Z^{s_*+n}=(U\cap Z^{s_*+n})\times
Z^{s_*-m+n}$.

{\sc Item 2.} By Lemma \ref{cor:X-scale},
$\mu-\di\cX(u)$ maps $Z^{s_*+n}$ into $Z^{s_*-m+n}$, and by item 1 $M(u)$ maps
$Z^{s_*-m+n}$ into $Z^{s_*+n}$. The identities
$(\mu-\di\cX(u))M(u)=\id$ on $Z^{s_*-m}$ and $M(u)(\mu-\di\cX(u))=\id$ on
$Z^{s_*}$ restrict to the smaller spaces. Both maps are bounded, by item 1
and Lemma \ref{cor:X-scale}.
\end{proof}

Let $\Phi:\D^E_\rho\to\Omega\subset Y=Z^{s_*}$ be the holomorphic immersion
\eqref{immersione} given by Theorem \ref{thm:main2}, and let $U$ be the
neighbourhood of $u_0$ defined in \eqref{defU}. Since $\Phi$ is
continuous and $\Phi(0)=u_0$, there is $\rho_*\in(0,\rho]$ such that
$\Phi(\D^E_{\rho_*})\subset U$. We set
\begin{equation}\label{eq:Psi}
\Psi(x):=\mu\Phi(x)-\di\Phi(x)[\sL_Ex+\cR(x)]\stackrel{\eqref{eq:inv}}{=}
\mu\Phi(x)-\cX(\Phi(x)) \, ,\qquad x\in\D^E_{\rho_*} \, .
\end{equation}
Note that $\Psi:\D^E_{\rho_*}\to Y=Z^{s_*}$ is holomorphic, since
$x\mapsto\di\Phi(x)\in\cL(E,Y)$ and $x \mapsto \sL_Ex+\cR(x)$ are holomorphic. 

 The whole
bootstrap regularity argument for $ \Phi $ 
rests on the identity \eqref{eq:dPhi} below. 

\begin{lemma}{\bf (Differentiated invariance equation)} \label{lem:dPhi}
For any
$x\in\D^E_{\rho_*}$, we have $\Phi(x)\in Z^{s_*+1}$ and
\begin{equation}\label{eq:dPhi}
\pa_j\Phi(x)=M\big(\Phi(x)\big)\,\pa_j\Psi(x) \, , 
\qquad \forall j=1,\dots,d \, .
\end{equation}
\end{lemma}

\begin{proof}
Fix $x\in\D^E_{\rho_*}$ and $j\in\{1,\dots,d\}$, set $u:=\Phi(x)\in U$ and
$u_\vartheta:=\tau^j_\vartheta u$. By item 1 of \eqref{assG},
$u_\vartheta\to u$ in $Z^{s_*}$ as $\vartheta\to0$, so that $u_\vartheta\in U$
for $|\vartheta|$ small.

{\sc Step 1: an equation for $u_\vartheta-u$.} Since $\cX:\Omega\to Z^{s_*-m}$ is
Frechet differentiable at $u$,
$$
\cX(u_\vartheta)-\cX(u)=\di\cX(u)[u_\vartheta-u]+o(\|u_\vartheta-u\|_{s_*} ) \, .
$$
By the equivariance
\eqref{equivatheta}, $\cX(u_\vartheta)=\tau^j_\vartheta\cX(u)$, and by
\eqref{eq:Psi}, $\mu u-\cX(u)=\Psi(x)$. Therefore
\begin{equation}\label{eq:quotient-eq}
\big(\mu-\di\cX(u)\big)(u_\vartheta-u)
=(\tau^j_\vartheta-\id)\big(\mu u-\cX(u)\big)+o(\|u_\vartheta-u\|_{s_*} ) 
=(\tau^j_\vartheta-\id)\Psi(x)+o(\|u_\vartheta-u\|_{s_*} )  \, .
\end{equation}
Since $m\ge1$ we have
$\Psi(x)\in Z^{s_*}\hookrightarrow Z^{s_*-m+1}=\bigcap_iD(\pa_i|_{Z^{s_*-m}})$.
Hence $\vartheta^{-1}(\tau^j_\vartheta-\id)\Psi(x)\to\pa_j\Psi(x)$ in
$Z^{s_*-m}$, and in particular
$\|(\tau^j_\vartheta-\id)\Psi(x)\|_{s_*-m}\le C|\vartheta|$ for $|\vartheta|$ small.

{\sc Step 2: convergence of the difference quotients.} Applying $M(u)$ to
\eqref{eq:quotient-eq} we get
$$
\|u_\vartheta-u\|_{s_*}\le\|M(u)\|_{\cL(Z^{s_*-m},Z^{s_*})}
\big(C|\vartheta|+o(\|u_\vartheta-u\|_{s_*} )\big) \, ,
$$
so that, for $|\vartheta|$ small, $\|u_\vartheta-u\|_{s_*}\le C'|\vartheta|$.
Dividing \eqref{eq:quotient-eq} by $\vartheta$ and applying $M(u)$, we conclude
$$
\frac{u_\vartheta-u}{\vartheta}
=M(u)\,\frac{(\tau^j_\vartheta-\id)\Psi(x)}{\vartheta}
+o(1)
\stackrel{\vartheta \to 0}{\longrightarrow} M(u)\,\pa_j\Psi(x)\quad\text{in }Z^{s_*} \, .
$$
Thus $u\in D(\pa_j|_{Z^{s_*}})$ and \eqref{eq:dPhi} holds. Since $j$ is
arbitrary, $u\in Z^{s_*+1}$ by \eqref{eq:scale-generator}.
\end{proof}

The equation \eqref{eq:dPhi} allows us to perform the bootstrap 
to prove Theorem \ref{thm:equiv-regularity}.

\begin{proof}[Proof of Theorem \ref{thm:equiv-regularity}] 
{\sc Bootstrap.} We prove by induction on $n\ge0$ that
$\Phi:\D^E_{\rho_*}\to Z^{s_*+n}$ is holomorphic. For $n=0$ this is Theorem
\ref{thm:main2}. Assume it at level $n$. Then $\Psi$ in \eqref{eq:Psi} is
holomorphic into $Z^{s_*+n}$, and $\pa_j\Psi$ is
holomorphic into $Z^{s_*+n-1}$. Since $m\ge1$,
$Z^{s_*+n-1}\hookrightarrow Z^{s_*-m+n}$. Moreover
$\Phi(x)\in U\cap Z^{s_*+n}$. By item 1 of Lemma \ref{lem:frozen} at level $n$,
the right hand side of \eqref{eq:dPhi},
$x\mapsto M(\Phi(x))\pa_j\Psi(x)$, is holomorphic from $\D^E_{\rho_*}$ into
$Z^{s_*+n}$, being the composition of \eqref{eq:M-hol} with the holomorphic
map $x\mapsto(\Phi(x),\pa_j\Psi(x))$. By Lemma \ref{lem:dPhi}, for any $x$,
$\Phi(x)\in Z^{s_*+n}\cap Z^{s_*+1}$ and $\pa_j\Phi(x)\in Z^{s_*+n}$, so that
$\Phi(x)\in Z^{s_*+n+1}$. Finally $\Phi$ and
$\pa_j\Phi$ are holomorphic into $Z^{s_*+n}$, and Lemma \ref{lem:closed-emb}
shows that $\Phi:\D^E_{\rho_*}\to Z^{s_*+n+1}$ is holomorphic.

{\sc Items 1 and 2.} Holomorphy into every $Z^s$ follows since
$Z^{s_*+n}\hookrightarrow Z^s$ for $s\le s_*+n$. Then $u_0=\Phi(0)\in
Z^\infty$, and, since $\di\Phi(0)$ is the inclusion $E\hookrightarrow Y$ by
\eqref{immersione} and $\di\Phi(0)\in\cL(E,Z^s)$ for every $s$, also
$E\subset Z^\infty$. Since $E\subset Z^s\subset X$, the projector $\Pi_E$ in
\eqref{decofin} restricts to a bounded projector of $Z^s$, and
$Z^s=E\oplus(C\cap Z^s)$. Thus $\Phi(\D^E_{\rho_*})$ is the graph over
$u_0+\D^E_{\rho_*}$ of the holomorphic map
$\phi=\Phi-u_0-\id:\D^E_{\rho_*}\to C\cap Z^s$, hence an embedded complex
analytic submanifold of $Z^s$. The real case follows from \eqref{eq:reality}.

Finally, fix $ 0 < r < \rho_* $. By the proof of Theorem \ref{thm:main2}
there is $ 0 < \rho_{*\!*} < r $ such that, for any $ x_0 \in \D^E_{\rho_{*\!*}} $,
$ \|x(t)\|_Y \leq r $ for any $ t \leq 0 $. Since $ \Phi $ is holomorphic with values in 
$ Z^s $, for any $ s \geq s_0 $ the curve $ u(t) $ in \eqref{eq:curve0} belongs to
$ C^1((-\infty,0];Z^s) $ and, for any $ 0 < \gamma < \Gamma_{\min} $,
$$
 \|u(t)-u_0\|_s \leq 
 \sup_{z \in E \atop \|z\|_Y \leq r} \| \di\Phi(z) \|_{\cL(E,Z^s)} \, \|x(t)\|_Y
 \leq C_{s,\gamma} \, e^{\gamma t} \|x_0\|_Y \,, \quad \forall t \leq 0 \, ,
$$
where $ E $ is endowed with the norm of $ Y $. Note that $ \rho_{*\!*} $ is independent of $ s $ and $ \gamma $.
\end{proof}

\section{Applications}

In this section we prove
Theorems \ref{thm:main.stokes} and 
\ref{thm:main.stokes.bis.k}
verifying the assumptions \eqref{assL}--\eqref{assG} of   the abstract 
Theorems  \ref{thm:main2} and \ref{thm:equiv-regularity}   
for the pure gravity and gravity-capillary water waves systems respectively. The key properties 
to verify assumptions \eqref{Hypfiner}-\eqref{weaknonresonanceC}  are the pseudo-differential normal form Propositions \ref{prop:reduction}
and \ref{prop:reduction.k}. It is crucial 
to preserve 
the Hamiltonian structure
of the operators  along the proof. 

{\bf Linear Hamiltonian operators.}
A linear real operator  
is  {\em Hamiltonian}  if it  has the form
\begin{equation}\label{cA}
\cJ \bB = \cJ  \begin{pmatrix}
A & B \\
B^* & D
\end{pmatrix} , \qquad \bB = \bB^* \, ,    \qquad 
\cJ
=\begin{pmatrix} 0 & \uno \\ -\uno & 0 \end{pmatrix}  \, , 
\end{equation}
where $A = A^* $, $ D = D^* $  are self-adjoint 
operators with respect to the complex $ L^2 $
inner product. Since $ \bB  $ is a  real operator, this amounts to 
$ A = A^\top $, $ D = D^\top $ symmetric
with respect to the real inner product. For a matrix  $ \bB $ of pseudo-differential operators, it is convenient to use the Weyl calculus since
$ \bB = \Opw{ {\bf A}(x, \xi)}$ is self-adjoint if the matrix of symbols 
$ {\bf A}(x, \xi) $ is Hermitian, by \eqref{A1b}. 

Conjugating a  real Hamiltonian operator  
as in \eqref{cA}  via the  
transformation 
\begin{equation}\label{C_transform}
\begin{pmatrix}
\eta \\
\psi 
\end{pmatrix} = \cC 
\begin{pmatrix}
z \\
\bar z
\end{pmatrix} \, , \qquad 
\cC := \frac{1}{\sqrt 2} \left(\begin{matrix}
{\rm Id} & {\rm Id} \\ -\im & \im
\end{matrix}\right) \ ,\quad \cC^{-1}:= \frac{1}{\sqrt 2}\left(\begin{matrix}
{\rm Id} & \im \\ {\rm Id} & -\im
\end{matrix}\right) \, , 
\quad \cC^{-1}= \cC^* \, , 
\end{equation} 
we obtain the operator
$ \cC^{-1} \cJ \bB \cC  = 
J_c\,\cC^*\mathbf B\,\cC  $ 
where
$J_c$ is the complex Poisson tensor 
\be\label{Jc}
J_c :=
\cC^{-1} \cJ (\cC^{-1})^* =
\begin{pmatrix}
-\mathrm i&0\\
0&\mathrm i
\end{pmatrix} \ , \quad 
J_c^* = - J_c =  J_c^{-1} \, . 
\ee
In complex coordinates, we call \emph{real-to-real Hamiltonian} an operator of the form
\begin{equation}\label{Jccom}
      J_c
  \begin{pmatrix}
A_c & B_c \\
B_c^* & D_c
\end{pmatrix} \, , \quad D_c = \overline{A_c} \, , \quad 
B_c^* = \overline{B_c}   \, , 
 \quad A_c = A_c^* \, ,
 \quad D_c = D_c^* \, ,  
\end{equation}
like $ J_c\,\cC^*\mathbf B\,\cC $.

\subsection{Nonlinear instability of pure gravity 2d Stokes waves}\label{sec:pg}

We  apply 
Theorems  \ref{thm:main2}  
and \ref{thm:equiv-regularity} to the real-to-real water waves vector field $ \cX (u) \equiv F_{c_\epsilon,0,\gamma} (u) $ defined in \eqref{WWeq.c}, 
with variable 
$ u = (\eta, \psi)$
according to  notation \eqref{eq:evolution}, acting between a small neighborhood $ \Omega $ of $ u = 0  $ 
in the  
Sobolev space 
$$
 Y:= H^{s_*}_N  \quad 
 {\rm and } \quad  
X:= H^{s_*-m}_N \, , \quad s_* = 5 \, , \quad  m=1 \, , 
$$
with $H^s_N$ defined in  \eqref{SobolevScale}. 
In view of \eqref{T2 symmetry} the water waves vector field $ F_{c_\epsilon,0,\gamma} (u) $
is equivariant, that is \eqref{equivatheta} holds, and  the Sobolev scale 
$ (H^{s}_N)_{s \in \R} $ satisfies \eqref{assG}. 
A  Stokes wave 
$ u_0  \equiv 
(\eta_\e(x),\psi_\e(x)) $ 
is an equilibrium solution of $ F_{c_\e,0,\gamma} (u_0) = 0 $.

The 
linearized operator $\sL \equiv L_N =  \di_u F_{c_\e,0,\gamma} (u_0) $ 
readily verifies  assumption \eqref{assL}. 

\noindent\underline{Verification of \eqref{assL}.} 
The operator $L_{N}  :  Y \to X $ has nonempty resolvent set, hence it is closed.

The nonlinearity 
$ \sN(u) := F_{c_\e,0, \gamma}(u+u_0) - F_{c_\e,0, \gamma}(u_0)-L_{N} u 
$ satisfies the analyticity assumption  \eqref{assN}.

\noindent\underline{Verification of \eqref{assN}.} 
For any   $ s \geq 4 $,  
the Dirichlet-Neumann operator $\eta \mapsto G(\eta)$ is analytic as a map 
$\{ \norm{\eta}_{s+1} \leq \delta \} \to \cL(H^{s+1}(\T_N), H^{s}(\T_N))$ for $ \delta > 0 $ small, cf.\ \cite{BMV2}. The Stokes wave $ u_0 $ belongs to 
$ \{ \norm{\eta}_{s+1} \leq \delta \}$ for $ \epsilon $ small. 
Therefore, using also that the spaces $ H^s_N $ are Banach algebras,  
the  vector field $(\eta, \psi) \mapsto F_{c_\epsilon,0, \gamma}(\eta, \psi)$ is analytic as a map $\{\norm{(\eta, \psi)}_{H_N^{s+1}}\leq \delta \} \to H_N^{s}$. Clearly  $\sN(0) = 0$ and $\di \sN(0) = 0$.

The key property to  verify assumptions \eqref{Hypfiner} and \eqref{weaknonresonanceC} is to  conjugate $L_{N}$ to a
Hamiltonian operator which has constant coefficients
up to a smoothing remainder, cf. Proposition \ref{prop:reduction}. 
\\[1mm]
{\bf Wahl\'en coordinates.} 
We first introduce the Wahl\'en   \cite{Wh}  coordinates   $(\eta, \zeta)$ via the map  
\begin{equation}\label{eq:gauge_Wahlén}
\left( \begin{matrix}
\eta \\ \psi
\end{matrix} \right) =  W \left(\begin{matrix}
\eta \\ \zeta
\end{matrix}\right) \, , \quad
W :=  \left(\begin{matrix}
{\rm Id} & 0 \\  \frac{\gamma}{2}\partial_x^{-1}  & {\rm Id}
\end{matrix}\right)  \, , \quad
W^{-1}  := 
\left(\begin{matrix}
{\rm Id} & 0 \\ - \frac{\gamma}{2}\partial_x^{-1}  & {\rm Id}
\end{matrix}\right)  \, , 
\end{equation}
where  
$ \pa_x^{-1} $ is defined in \eqref{pax-1}. Note that   
$ \pa_x^{-1} = \pa_x^{-1} \pi_0^\bot  $
where $ \pi_0^\bot := \textup{Id} - \pi_0 $
and  $ \pi_0 f:= \frac{1}{2\pi N}\int_{\T_N} f(x)\di x $ is the projector on the zero mode.
The Hamiltonian equations \eqref{WW.ham} 
are thus recast into
\begin{equation}\label{eq:Ham_eq_zeta}
\partial_t\left(\begin{matrix}
\eta \\ \zeta 
\end{matrix}\right) = \cJ
\begin{pmatrix} \nabla_\eta {\cal H} \\ \nabla_\zeta {\cal H} \end{pmatrix}  ( \eta, \zeta ) \, , \quad  \cH := \sH \circ W \, .
\end{equation}
Conjugating the linearized operator $L_N $ in \eqref{defLh} 
at a 
$ 2 \pi $-periodic Stokes wave  
$(\und \eta, \und \psi)$   traveling with speed $ \und c $, 
with the Wahlén transformation $ W $, 
we get the real autonomous Hamiltonian operator, cf. 
\cite{BFM, NS,BMV1,BMV3}
\begin{align}
 &\wt L_{N}  := W^{-1} L_N W   = 
 \frac{\gamma}{2}\begin{pmatrix}
G(\und\eta)\pa_x^{-1}  & 0 \\   -\pa_x^{-1}  G(\und\eta)B+ BG(\und\eta)\pa_x^{-1}  +\frac{\gamma}{2}\pa_x^{-1}  G(\und\eta)\pa_x^{-1}  &\pa_x^{-1}  G(\und\eta) 
\end{pmatrix} \label{linearizedoperatorSW}  \\  
 &\qquad + \begin{pmatrix}-G(\und \eta)B-\pa_x\circ(V_\gamma- {\und c})& G(\und \eta)\\[1mm] -1 - B(V_\gamma)_x -BG(\und \eta)\circ B& -(V_\gamma- {\und c})\pa_x+BG(\und \eta)\end{pmatrix} 
  + \gamma \bK^{(0)}  \,, \notag 
\end{align}
where $ G(\und \eta) $ is the Dirichlet-Neumann operator in \eqref{DNOP} and 
\be\label{defVB} 
V_\gamma:= V_\gamma(x) := \und \psi_x-B \und \eta_x  - \gamma \und \eta \, , \qquad B:= B(x) := \frac{G(\und \eta)
\und \psi+ \und \psi_x \und \eta_x}{1+ \und \eta_x^2} \, , 
\ee 
and $\bK^{(0)}:= \frac{1}{2} \begin{psmallmatrix} 0 & 0 \\ \pi_0 \circ V_\gamma + V_\gamma \, \pi_0 & 0 \end{psmallmatrix}$ is a finite rank operator. 
For $ \gamma = 0 $ it reduces to 
the linearized operator in \cite{NS,BMV1,BMV3}.
\\[1mm]
{\bf Alinhac good unknown. } 
 We   conjugate the 
Hamiltonian operator $\wt L_{N}$ in \eqref{linearizedoperatorSW} 
with the linear ``good-unknown of Alinhac'' transformation 
\be\label{goodu}
Z:H^s_N \to H^s_N  \, , \quad 
    Z = \begin{pmatrix}
        1 & 0 \\
        B & 1
    \end{pmatrix} \ , 
    \quad 
       Z^{-1} = \begin{pmatrix}
        1 & 0 \\
        -B & 1
    \end{pmatrix}  \, . 
\ee
Since the function $B$ in \eqref{defVB} is real, the map  $Z$ is \emph{symplectic}, 
and 
    \begin{align} \label{goodunknown}
\cL_{N}  := Z^{-1} \wt L_N Z    
&  =\begin{pmatrix}
    \partial_x\circ U (x)   & G(\und \eta)\\
    - a(x) & U(x) \partial_x
  \end{pmatrix} 
 +    \frac{\gamma}{2}\begin{pmatrix}
G(\und{\eta})\pa_x^{-1}  & 0 \\ \frac{\gamma}{2}\pa_x^{-1}  G(\und \eta)\pa_x^{-1}  & \pa_x^{-1}  G(\und \eta) 
\end{pmatrix}+ \gamma \bK^{(0)}\\ 
&  \text{where} \ U (x) := {\und c} - \black{V_\gamma} (x) \, , \  a (x) := 1- U  B_x (x)  \, ,
\end{align}
is Hamiltonian. 
Note also that 
$ Z : H^s_N \to H^s_N $ is bounded for any $ s \in \R $.

\begin{proposition} {\bf (Pseudo-differential normal form)} \label{prop:reduction} 
Let  $(\und \eta, \und \psi)$   be a 
$ 2 \pi $-periodic Stokes wave solution 
of \eqref{WWeq.c} traveling with speed $ \und c $ satisfying
\be\label{TaylorU}
U (x) = {\und c} -\black{ V_\gamma (x) \neq  0} \, , \quad 
 1 - U B_x (x) > 0 \, , \quad
 \forall x \in \T \, . 
\ee
Then there exists a
linear invertible map 
\begin{equation}\label{isoms}
\cU : 
H^t_N \to H_N^{t- \tfrac14} \, , 
\quad \cU^{-1} : 
H^t_N \to H_N^{t - \tfrac14} \, , \quad 
Z^{-1} W^{-1} \cU  : 
H^t_N \to H^{t-\tfrac14}(\T_N) \times H^{t+\tfrac14} (\T_N) \, , 
\   \forall t \in \R \, , 
\end{equation} 
such that the linear operator $ L_N $ 
in \eqref{defLh}
is conjugated to 
\begin{equation}\label{eq:main-reduction}
\cU^{-1} L_{N}\cU= S + K :  H_N^{t+1} \to H_N^t \, , \quad \forall t \in \R \, , 
\end{equation}
where
\begin{itemize}
\item 
$ S $ is the skew-adjoint Fourier multiplier 
\begin{equation}\label{def:S.stokes}
   S:=  
   \begin{pmatrix}
    \tm_1 \pa_x - \im \tm_\frac12 \Omega(\gamma,D) + \tm_0  \cH  & 0 \\
    0 &  \tm_1 \pa_x + \im \tm_\frac12 \bar{\Omega}(\gamma,D) + \tm_0 \cH  
    \end{pmatrix}
\end{equation}
with real constants $ \tm_1  $, $ \tm_{\frac12}$, $ \tm_0 $
and dispersion relation 
\be\label{dispcap}
\Omega(\gamma, D):=  \omega (\gamma, D) + \im \,\frac{\gamma}{2}\partial_x^{-1} G(0) \ , \quad 
\omega(\gamma,D):= \sqrt{ G(0) - \big( \tfrac{\gamma}{2}\pa_x^{-1} G(0) \big)^2 },
\ee
where $ G(0) $ is the flat 
Dirichlet-Neumann operator in 
\eqref{G(0)}. 
\item $K$ is a bounded operator in $\cL\big( H_N^{t}, H_N^{t+ \frac12 }\big)$ for every $ t  \in \R $. 
\end{itemize}
\end{proposition}

We remark that the Taylor sign conditions \eqref{TaylorU} are satisfied by any sufficiently 
small Stokes wave $ (\eta_\e, \psi_\e) $.

We also note that it is  possible to 
reduce $ L_N $ to a  
constant coefficients Hamiltonian operator (like $ S $) plus a regularizing operator of arbitrary order (not only $ 1/ 2 $ as for $ K$ in \eqref{eq:main-reduction}). This is not important for the present application, but it  would allow a quantitative estimate of the distance of 
the high frequency spectrum of $ L_N $ from
the imaginary axis.

\smallskip 

\noindent 
{\bf Proof of  Proposition \ref{prop:reduction}.} 
\\[1mm]
{\bf Step 1: symplectic rectification of the transport.}
We  rectify the  transport part  of
$ \cL_{N} $ in \eqref{goodunknown} 
via a linear transformation of the form 
\begin{equation}\label{defcE}
\cE:= \begin{pmatrix}
	(1+\beta_x(x)) \circ \cB & 0 \\ 0 & \cB
\end{pmatrix} \, , \quad 
\cE^{-1}:=\begin{pmatrix}
	\cB^{-1}\circ (1+\beta_x(x))^{-1} & 0 \\ 0 & \cB^{-1}
\end{pmatrix}
\end{equation}
where the composition operator 
\begin{equation}\label{defcB}
	(\cB u)(x) := 
	u\left(x+ \beta( x)\right) \, , 
    \quad (\cB^{-1} u)( y) := 	u(y+ \breve\beta(y)) \, , 
\end{equation}
is induced by a  diffeomorphism $y=x+\beta(x)$ 
of the torus $\T $, where   
$\beta: \T \to \R $ is a $ 2 \pi $-periodic function, with inverse $ x = y + \breve \beta (y) $. 
The map $ \cE $ is \emph{symplectic}, namely  $\cE^{-1} \cJ [\cE^{-1}]^* = \cJ $, as follows by 
$\cB^* = \cB^{-1} \circ \big(1 + \beta_x(x) \big)^{-1}$ and consequently 
$
\cE^{-1} = {\footnotesize \begin{pmatrix}
    \cB^* & 0 \\ 0 & \cB^{-1} 
\end{pmatrix}}
$. 
\begin{lemma}{\bf (Rectification of the transport)}  \label{symre}
Let 
\be\label{defb}
\beta (x) := \pa_x^{-1} \left( \frac{\tm_1}{U(x)} - 1 \right)  \, , \quad \tm_1 := 
\frac{2 \pi}{ \int_{\T} U(x)^{-1} \di x } \, , 
\ee
which is well defined
since $ U(x) \neq  0 $ by  \eqref{TaylorU}
and satisfies $ 1 + \beta_x (x) = \tm_1 / U(x) > 0 $.
Then
\be\label{straight0}
\cL_{N}^{(1)} := \cE^{-1} \circ \cL_{N} \circ \cE = \tm_1 \pa_y + 
 \begin{pmatrix}
\frac{\gamma}{2} G(0) \pa_y^{-1} & G(0)\\
-  a_1(y) + \left(\frac{\gamma}{2}\right)^2 \pa_y^{-1} G(0) \pa_y^{-1}   &  \frac{\gamma}{2} \pa_y^{-1} G(0)
  \end{pmatrix} + {\bf K}^{(1)}  
\ee
where  $ a_1 (y) $ is the real $2\pi$-periodic function
\be\label{defa1}
a_1 (y) := \cB^{-1}(a(1+\beta_x)) > 0 \, , \quad \forall y \in \T \, , 
\ee
 and  
$ {\bf K}^{(1)} $ is a real operator in  $ \Ops^{-\infty}$. 
The map $ \cE  : H^s_N \to H^s_N $ is bounded for any $ s \in \R $. 
\end{lemma}

\begin{proof}
We claim that 
\be\label{straight}
\cE^{-1} \circ  \begin{pmatrix}
    \partial_x\circ U  & 0\\
0 & U \partial_x
  \end{pmatrix}\circ \cE = \tm_1 \pa_y \, .
\ee 
Indeed, by \eqref{defb} it results 
$ U(x) (1 + \beta_x (x)) = \tm_1  $ and, by using that $\partial_x \cB(u)(x) = \big(1 + \beta_x(x) \big)\cB(\partial_y u) (x)$, we obtain 
$
\cB^{-1} \circ U \circ \pa_x  \circ \cB =\cB^{-1}(U(1+\beta_x)) \cB \circ \pa_y = \tm_1 \pa_y. 
$
Similarly  
\be\label{rettsim}
\cB^{-1} \circ \frac{1}{1+\beta_x(x)} \circ \pa_x 
 \circ U  \circ (1+\beta_x(x)) \circ 
 \cB = 
 \tm_1 \pa_y \, .
\ee
This proves \eqref{straight}. 
We now conjugate the
remaining terms of the  operator $\cL_{N} $ in \eqref{goodunknown}. 
 We have 
\begin{align}
\notag
\cE^{-1}&
\begin{pmatrix}
    \frac{\gamma}{2}G(\und{\eta})\pa_x^{-1} 
    & G(\und \eta)\\
    - a  + (\frac{\gamma}{2})^2 \pa_x^{-1}  G(\und \eta)\pa_x^{-1}  & \frac{\gamma}{2}\pa_x^{-1}  G(\und \eta)
  \end{pmatrix}\cE \\
  & = 
  \begin{pmatrix}
  \frac{\gamma}{2}  \cB^{-1} \circ \frac{1}{1+\beta_x}
  G(\und{\eta})\pa_x^{-1}  (1+ \beta_x) \cB 
  & \cB^{-1} \circ \frac{1}{1+\beta_x} \circ G(\und \eta) \circ \cB \\
    - a_1  + 
  (\frac{\gamma}{2})^2   \cB^{-1}
  \pa_x^{-1}  G(\und \eta)\pa_x^{-1}  (1+ \beta_x) \cB 
    & \frac{\gamma}{2}\cB^{-1}\pa_x^{-1}  G(\und \eta)\cB
  \end{pmatrix} 
  \label{ste2}
\end{align}
where $ a_1  (y)  $ is defined in \eqref{defa1}. We now exploit that the Dirichlet-Neumann operator splits into
\be\label{ste3}
G(\und \eta) = G(0) + R(\und\eta) \, , \quad G(0) = 
\pa_x \cH T(\tth) \, , 
\ee
where, cf.\ \cite{BBHM18,BM20}, $ R(\und\eta)  $ is in $ \Ops^{-\infty} $, 
$ \cH $ is the Hilbert transform in \eqref{Hilbert-transf}, and 
\begin{equation}
\label{Ttth}
T(\tth) := \begin{cases}
\tanh(\tth |D|) = {\rm Id} +  \Op(r_\tth)  & \text{ if } \tth < + \infty \, , 
\qquad r_{\tth} (\xi) := -\dfrac{2}{1+ e^{2 \tth |\xi| \chi(\xi)}} \in S^{- \infty} \, ,  \\
{\rm Id}  & \text{ if } \tth = \infty \, .
\end{cases}
\end{equation}
We have the conjugation formula (see  formula (7.42) in \cite{BBHM18})  
\begin{equation}\label{conG}
\cB^{-1} G(0) \cB = \left(\cB^{-1}(1+\beta_x)\right) G(0) + \cR_1 \,,
\end{equation}
where 
$ \cR_1:=
\left(\cB^{-1}(1+\beta_x) \right) \pa_y \big(
 \cH \left(\cB^{-1} \Op(r_\tth) \cB - \Op(r_\tth) \right)+
\left( \cB^{-1} \cH \cB - \cH \right) ( \cB^{-1} T(\tth) \cB) \big) $ 
 is in $ \Ops^{-\infty}  $ because both 
$  \cB^{-1} \Op(r_\tth) \cB - \Op(r_\tth) $ and $\cB^{-1}\cH \cB - \cH$ 
are in $ \Ops^{-\infty}  $.
By  \eqref{conG} we obtain
\begin{equation}\label{conDN0}
\cB^{-1} (1+\beta_x)^{-1} G(0)\cB = \left(\cB^{-1}(1+\beta_x)^{-1}\right)\cB^{-1}G(0)\cB = G(0) + 
\cR_B \,,
\end{equation}
where
$ \cR_B := \left(\cB^{-1} (1+\beta_x)^{-1}  \right) \, \cR_1 $. 

Next we transform $G(0)\pa_x^{-1} $.
By \eqref{ste3} and using the identities $ \cH \pa_x \pa_x^{-1}  = \cH $,  
$ \cH T(\tth) = \partial_y^{-1} G(0) $, and $\cH \pi_0 = 0$ on the periodic functions, 
we have that
\begin{equation}\label{G(0)pax-1_ego}
\cB^{-1}(1+\beta_x)^{-1}G(0)\pa_x^{-1}   (1+\beta_x)\cB = 
G(0)\pa_y^{-1} + \cR_A \, , \quad \cB^{-1} \pa_x^{-1}  G(0)\cB   
	= \pa_y^{-1}G(0) + \cR_D\,,
\end{equation}
where 
\begin{equation}\label{cR2}
\begin{aligned}
\cR_D & = (\cB^{-1} \cH \cB - \cH )(\cB^{-1}T(\tth)  \cB) +
\cH \big(\cB^{-1} \Op(r_\tth) \cB - \Op(r_\tth) \big)\,, \\
\cR_A & = \left( \cB^{-1}(1+\beta_x)^{-1} \right)\big[ \cH T(\tth), \left(\cB^{-1}(1+\beta_x)\right)-1 \big] + \left(\cB^{-1}(1+\beta_x)^{-1}\right)\cR_D\{\cB^{-1}(1+\beta_x)\}\,.
\end{aligned}
\end{equation}
The operator $\cR_D$ is in $ \Ops^{-\infty} $  by $\cB^{-1}\cH \cB - \cH\in  \Ops^{-\infty}  $ (cf. \cite[Lemma 2.36]{BM20}) and  \eqref{Ttth}.
Also $ \cR_A $ is in $ \Ops^{-\infty} $
using 
that, by Lemma 2.35 of \cite{BM20} and \eqref{Ttth},  $[ \cH T(\tth),  \wt a] \in \Ops^{-\infty}$ for any function $\wt a(x)$ in $ C^\infty (\T) $.

Finally we conjugate $\pa_x^{-1} G(0)\pa_x^{-1}$.
Since $\pa_x\cB = (1+\beta_x)\cB\pa_y$ and  
$\pa_y\pa_y^{-1} ={\rm Id}-\pi_0 = \pi^\bot $,
we obtain
\begin{equation}\label{pax-1_ego}
\cB^{-1}\pa_x^{-1}(1+\beta_x)\cB
=\cB^{-1}\pa_x^{-1}(1+\beta_x)
\cB(\pa_y\pa_y^{-1}+\pi_0)
=\cB^{-1}\pi_0^\bot\cB\pa_y^{-1}
+\cB^{-1}\pa_x^{-1}(1+\beta_x)\pi_0
=\pa_y^{-1}+P^{(1)} 
\end{equation}
where
 $ P^{(1)} :=  \cB^{-1} \circ \pa_x^{-1} \circ (1+\beta_x) \circ \pi_0   
 -  \cB^{-1} \pi_0 \cB \, \pa_y^{-1} $
 is a finite rank operator and $ \beta (x) $ is $ C^\infty $,  
 thus in $ \Ops^{-\infty}$.
Using \eqref{G(0)pax-1_ego} and \eqref{pax-1_ego}, we obtain
\begin{equation}\label{termine_non_bello}
	\cB^{-1}\pa_x^{-1}G(0)\pa_x^{-1}(1+\beta_x) \cB  = (\cB^{-1}\pa_x^{-1}G(0)\cB)(\cB^{-1}\pa_x^{-1}(1+\beta_x)\cB) 
    = \pa_y^{-1} G(0) \pa_y^{-1} +P^{(2)}  
\end{equation}
where 
$P^{(2)} := \pa_y^{-1} G(0)   P^{(1)}
+ \cR_D (\cB^{-1}\pa_x^{-1}(1+\beta_x)\cB)  \in \Ops^{-\infty}$. 
By \eqref{goodunknown}, \eqref{straight}, \eqref{ste2}, \eqref{ste3}, \eqref{conG}, \eqref{conDN0}, \eqref{G(0)pax-1_ego} and \eqref{termine_non_bello}
we deduce \eqref{straight0}. 
\end{proof}

\noindent 
{\bf Step 2: Symmetrization of the order $ 1 / 2 $.} 
We first conjugate the Hamiltonian operator $ \cL_{N}^{(1)} $
in \eqref{straight0}, where we relabel the space variable $y\rightsquigarrow x$, by the real symplectic transformation
\begin{equation}\label{map_test_M}
\cM:= \begin{pmatrix}
\Lambda & 0 \\ 0 & \Lambda^{-1}
\end{pmatrix}\,,\quad
\cM^{-1} := \begin{pmatrix}
\Lambda^{-1} & 0 \\ 0 & \Lambda
\end{pmatrix}\,,
\end{equation}
where $\Lambda \in \Ops^{\frac14} $ is the self-adjoint Fourier multiplier
\begin{equation}\label{Lambda}
\Lambda := \pi_0 + M(D) \,, \quad \text{with inverse} \quad \Lambda^{-1}:=  \pi_0 + M(D)^{-1} \in \Ops^{-\frac14}  \,,
\end{equation}
with  $\pi_0 $ being  the projector on the zero mode defined in \eqref{defpi0} and 
\be \label{M(D)}
M(D):= G(0)^\frac14 \big( 1 - (\tfrac{\gamma}{2})^2\pa_x^{-1}G(0)\pa_x^{-1} \big)^{-\frac14} \in \Ops^{\frac14}\,.
\ee
 The map 
$ {\mathcal M}:H_N^s \to H^{s-\tfrac14} (\mathbb T_N)\times H^{s+\tfrac14}(\mathbb T_N) $ is bounded for any $ s \in \R $. 
In view of \eqref{straight0},
\begin{equation}
\label{cL3}
\cL_{N}^{(2)} := \cM^{-1} \cL_{N}^{(1)} \cM=  
\tm_{1}\pa_x  + 
\begin{pmatrix}
\frac{\gamma}{2} G(0) \pa_x^{-1}  
&   \Lambda^{-1} G(0)\Lambda^{-1} \\ 
- \Lambda\, \big(a_1(x) - (\frac{\gamma}{2})^2\pa_x^{-1}G(0)\pa_x^{-1}\big) \,  \Lambda
&  \frac{\gamma}{2} G(0) \pa_x^{-1}   
\end{pmatrix}   
 + \cM^{-1} {\bf K}^{(1)}  \cM   \,.
\end{equation}
It is straightforward to obtain the identities $ \Lambda^{-1} G(0) \Lambda^{-1}  = \omega (\gamma, D) $ with 
$ \omega (\gamma, D)$ in \eqref{dispcap}
and 
\begin{equation}\label{LCL}
\Lambda\big( 1   -  \big(\tfrac{\gamma}{2}\big)^2 
\pa_x^{-1}G(0) \pa_x^{-1} \big) \Lambda  = \Lambda^{-1}G(0)\Lambda^{-1} + \pi_0 = \omega(\gamma, D)+\pi_0 \, .  
\end{equation}
We denote by $\omega(\gamma, \xi)$ and $\tG(\xi)$ respectively the symbols of $\omega(\gamma, D)$ in \eqref{dispcap}  and $G(0)$ in \eqref{G(0)}, i.e.
\be\label{omega(gamma,xi)}
\omega(\gamma, \xi):= \sqrt{ \Big( 1  + \frac{\gamma^2}{4}\frac{\tG(\xi)}{\xi^2}   \Big) 
	\tG(\xi) } \ , 
    \quad 
\tG(\xi) := \tG(\xi,\tth) = 
\begin{cases}
\xi \, \tanh( \tth \xi) & {\rm if } \ \tth < \infty \\
|\xi| & {\rm if } \ \tth = + \infty \, .
\end{cases} 
\ee
By \eqref{LCL},  \eqref{Lambda},  \eqref{M(D)} and the
identity
$\frac{\tG(\xi)}{\omega(\gamma,\xi)}
= \omega(\gamma, \xi)
-\frac{\gamma^2}{4}
\frac{\tG(\xi)^2}{\xi^2\omega(\gamma,\xi)}$ (which follows from $\omega^2(\gamma,\xi)
=\tG(\xi)+\frac{\gamma^2}{4}
\frac{\tG(\xi)^2}{\xi^2}$), 
using Weyl symbolic calculus (cf. Section \ref{sec:periodic_pseudo}) we get
\begin{align*}
\Lambda\Big(
    a_1-\Big(\frac{\gamma}{2}\Big)^2
    \pa_x^{-1}G(0)\pa_x^{-1}
\Big)\Lambda
& =
\Opw{
    \frac{\tG(\xi)}{\omega(\gamma, \xi)}
    \Big( a_1(x)+\frac{\gamma^2}{4}
        \frac{\tG(\xi)}{\xi^2}
    \Big)}
+\Ops^{-\frac32}
\\
&\quad=
\Opw{
    a_1(x)\omega(\gamma, \xi)
    +\frac{\gamma^2}{4}(1-a_1(x))
    \frac{\tG(\xi)^2}{\xi^2\omega(\gamma, \xi)}
}
+\Ops^{-\frac32}
\\
&\quad=
\Opw{a_1(x)\omega(\gamma, \xi)
+r_{-\frac12}(x,\xi)}\,,
\end{align*}
where
$   r_{-\frac12}(x,\xi)
    =
    \frac{\gamma^2}{4}(1-a_1(x))
    \frac{\tG(\xi)^2}{\xi^2\omega(\gamma, \xi)}
    +S^{-\frac32} $ is a symbol in $ S^{-\frac12} $.
    
Writing $\cL_{N}^{(2)}$ in Weyl quantization 
(cf. Section \ref{sec:periodic_pseudo})
we obtain the 
real Hamiltonian operator
\begin{equation}\label{L2-weyl}
    \cL_N^{(2)}
    = \cJ \Opw{A^{(2)}(x,\xi)}+\bK^{(2)}\,,
\end{equation}
where $\bK^{(2)} \in \Ops^{-\frac12}$ and 
\[
    A^{(2)}(x,\xi):=
    \begin{pmatrix}
        a_1(x)\omega(\gamma, \xi)
        &-\im\tm_1\xi + \im \frac{\gamma}{2}\frac{\tG(\xi)}{\xi}\\
        \im\tm_1\xi -  \im \frac{\gamma}{2}\frac{\tG(\xi)}{\xi}
        &\omega(\gamma, \xi)
    \end{pmatrix} \, .
\]
We now conjugate the operator  $ \cL_{N}^{(2)}  $  in \eqref{L2-weyl}  with the symplectic matrix
of multiplication  operators
\begin{equation}
\label{p}
\cQ := \begin{pmatrix}
q & 0 \\
0 & q^{-1}
\end{pmatrix} \ , \qquad
\cQ^{-1} := \begin{pmatrix}
q^{-1}  & 0 \\
0 & q
\end{pmatrix}\,,
\qquad q(x) := a_1(x)^{-\frac14}\, .
\end{equation}
By symbolic calculus 
\eqref{compo_symb}, we have the identities up to symbols in $ S^{-\infty}$
$ q\#\frac{\tG(\xi)}{\xi}\# q^{-1} $ 
$ =q^{-1}\#\frac{\tG(\xi)}{\xi}\# q $ 
$ =\frac{\tG(\xi)}{\xi} $. 
The map 
$ \cQ  : H^s_N \to H^s_N $ is bounded for any $ s \in \R $. 
We have 
\begin{align}
\label{cL4}
\cL_{N}^{(3)} := \cQ^{-1} \cL_{N}^{(2)} \cQ  
 = \cJ \Opw{A^{(3)}}+\bK^{(3)}\,
\end{align}
where $ \Opw{A^{(3)}}$ is the self-adjoint operator with matrix symbol
\be
\begin{aligned}
    &A^{(3)}(x,\xi):=
    \begin{pmatrix}
        a_2 (x)\omega(\gamma, \xi)
        &
        -\im\tm_1\xi+a_3(x) +\im \frac{\gamma}{2}\frac{\tG(\xi)}{\xi}\\
        \im\tm_1\xi+a_3(x)-\im \frac{\gamma}{2}\frac{\tG(\xi)}{\xi}
        &
       a_2 (x)\omega(\gamma, \xi)
    \end{pmatrix} \ ,  \\ \label{A3.gravity}
      &a_2 (x) :=  \sqrt{a_1(x)}, \qquad 
    a_3(x):=
    \tm_1\frac{q_x(x)}{q(x)}
    =-\frac{\tm_1}{4}
    \frac{(a_1)_x(x)}{a_1(x)} \,,
\end{aligned}
\ee
and $\bK^{(3)} $ is a real operator in $ \Ops^{-\frac12}$.

\noindent 
{\bf Step 3: Complex coordinates.} We conjugate the operator 
$ \cL_{N}^{(3)}$   via the 
transformation $ \cC  $ in 
\eqref{C_transform}
obtaining the Hamiltonian operator (in complex form) 
\begin{equation}\label{L4-complex}
    \cL_N^{(4)}
    = \cC^{-1} \cL^{(3)}_N \cC    = 
    \tm_1\pa_x +\frac{\gamma}{2}G(0)\pa_x^{-1}
    +J_c\Opw{A^{(4)}} 
    +\bK^{(4)}\,
\end{equation}
where $J_c$ is the Poisson tensor in \eqref{Jc} and 
$ A^{(4)}$ is the Hermitian matrix 
\be\label{A4f}
    A^{(4)}(x,\xi)
    =
    \begin{pmatrix}
        a_2 (x)\omega(\gamma, \xi)
        &\im a_3(x)\\
        -\im a_3(x)
        & a_2 (x)\omega(\gamma, \xi)
    \end{pmatrix} \, ,  
\ee
with $a_2$ and $a_3 $ in \eqref{A3.gravity}
and  $\bK^{(4)} $ is in $ \Ops^{-\frac12}$.

{\bf Step 4 : block symmetrization up to order $ - 1/ 2 $.}
We now  eliminate  the off-diagonal zero order terms containing   
$ a_3 (x) $  
from  the operator $\cL_{N}^{(4)} $ in \eqref{L4-complex}, \eqref{A4f}.
We  conjugate the operator $ \cL_{N}^{(4)} $ in \eqref{L4-complex}  via the  symplectic map $ e^{\bX}$, where 
$\bX$ is the	real-to-real bounded Hamiltonian operator 
	\begin{equation}\label{geno}
	\bX :=  J_c \Opw{\begin{bmatrix}
	0 & \und \chi(x,\xi) \\ {\und\chi(x,\xi)} & 0   
	\end{bmatrix}},
	\qquad
	\und \chi (x,\xi):= \big(2\,  a_2 (x) \omega (\gamma, \xi) \big)^{-1} a_3(x) \chi (\xi) 
	\in S^{-\frac12} \, ,
	\end{equation}
   and $\chi(\xi)$ is the real $C^\infty$ even cut-off function in \eqref{cutoff}.
	Note that the symbol 
	$ \und\chi(x, \xi) $  is well defined because 
	$ \omega (\gamma, \xi) $ is positive on the support of $ \chi (\xi ) $ and
	 $a_2(x) > 0 $. 	The flow $ e^{\tau \bf X } $
     belongs to 
  $   {\cal L} (H^s(\T_N)) $ for any $ s \in \R $ and $ \tau \in [-1,1] $.
By the Lie expansion 	\eqref{lie_abstract} we have 
	\begin{align} 
	\cL_{N}^{(5)}  & = 
    e^{-\bX}  \, \cL_{N}^{(4)}   \, e^{\bX}     
= \cL_{N}^{(4)}+[ \cL_{N}^{(4)},\mathbf X]
+\int_0^1(1-\tau)e^{- \tau\mathbf X}
 [[ \cL_{N}^{(4)},\mathbf X],\mathbf X]e^{\tau \mathbf X}\, \di \tau 
	\end{align}
and by symbolic calculus of Proposition \ref{prop:comp}, we obtain the Hamiltonian operator
	\begin{equation}\label{cL6M}
    \begin{aligned}
        \cL_N^{(5)}
        &:=
        e^{-\bX}\cL_N^{(4)}e^{\bX}=
        \tm_1\pa_x
        +\frac{\gamma}{2}G(0)\pa_x^{-1}+
        J_c\Opw{A^{(5)}}+\bK^{(5)}\,,
    \end{aligned}
\end{equation}
where  $ {\bf K}^{(5)}\in \cL(H^s_N,H^{s+1/2}_N)$ for any $ s \in \R $  and 
\[
    A^{(5)}(x,\xi):=
    \begin{pmatrix}
         a_2(x)\omega(\gamma,\xi) & 0\\
        0 &  a_2(x)\omega(\gamma,\xi)
    \end{pmatrix} \, . 
\]
\begin{remark}
The operator $\cL_N^{(5)}$ in \eqref{cL6M} is already in the form ``skew-adjoint plus compact''. We prefer to 
conjugate it to a skew-adjoint \emph{Fourier multiplier} plus a compact operator, which gives  finer information on the spectrum. 
\end{remark}
\noindent 
{\bf Step 5 : Reduction of order $ 1/ 2$ and $ 0 $. }
We  conjugate $\cL_{N}^{(5)} $ in \eqref{cL6M} 
through the  real-to-real symplectic operator 
$ {\bf \Phi} := \begin{pmatrix}
\Phi  & 0 \\ 0 & \bar{\Phi} 
\end{pmatrix}  $
where $\Phi :=\Phi^{\tau=1} $ is the time $ 1 $-flow of the PDE
\begin{equation}\label{phi.problem}
\partial_\tau \Phi^\tau =  \im A  \Phi^\tau \, ,  \ \ \Phi^0  = {\rm Id} \, , 
\qquad A := \Opw {b(x) |\xi|^{\frac12} + b_0 (x) \sgn  (\xi) }
\, , 
\end{equation}
and $b(x)  $, $b_0(x)$ are $2\pi$-periodic real functions to be determined. 
Since the operator $ \im  A $ is skew-adjoint, 
energy estimates 
as in \cite{BM20}, imply that  the flow satisfies 
\be\label{Phit}
\Phi^\tau \in {\cal L} (H^s(\T_N)) \, , \qquad 
\forall s \in \R \, , \ 
\tau\in[-1,1] \, , 
\ee 
thus $ {\bf \Phi} : H^s_N \to H^s_N $
is a bounded operator 
for  any $ s \in \R $, and $\tau\in[-1,1]$. 

We rewrite the operator $\cL_N^{(5)}$ in
\eqref{cL6M} as
\begin{equation}\label{P5}
    \cL_N^{(5)}
    =
    \begin{pmatrix}
        P_5 & 0\\
        0 & \bar P_5
    \end{pmatrix}
    +\bK^{(5)}\,,
    \qquad
    P_5:=
    \tm_1\pa_x+\frac{\gamma}{2}G(0)\pa_x^{-1}-\im\Opw{a_2(x)\omega(\gamma, \xi)}\,.
\end{equation}
By the Lie expansion \eqref{lie_abstract} we have
\begin{equation}\label{lin1}
\begin{aligned}
    \Phi^{-1}P_5\Phi
    &=
    P_5-\im[A,P_5]
    -\frac12[A,[A,P_5]]+T\,,
    \quad 
    T:=
    \frac{(-\im)^3}{2!}
    \int_0^1(1-\tau)^2
    \Phi^{-\tau}\ad_A^3(P_5)\Phi^\tau
    \di\tau\,.
\end{aligned}
\end{equation}
Since $A\in\Ops^{\frac12}$ and $P_5\in\Ops^1$
are scalar pseudodifferential operators,
by symbolic calculus we have that
$   \ad_A^j(P_5)\in\Ops^{1-\frac j2}$ for any $ j\geq1$. Thus, 
by \eqref{Phit}  we deduce that
    $T\in\cL(H^s(\T_N),H^{s+\frac12}(\T_N))$ for any $ s\in\R$.
    
We now compute the symbols of the commutators
in \eqref{lin1}. Denoting for brevity 
$P_5=-\im \Opw{p}$ and $A = \Opw{q}$ 
with
\be\label{pq}
    p(x,\xi):=a_2(x)\omega(\gamma, \xi)-\tm_1\xi + \frac{\gamma}{2}\frac{\tG(\xi)}{\xi}\,,
    \qquad
    q(x,\xi):=b(x)|\xi|^{\frac12}
    +b_0(x)\sgn(\xi)\,,
\ee
by the Weyl symbolic calculus Proposition \ref{prop:comp} and Proposition \ref{Action} we have
\begin{equation}\label{lin2}
    \Phi^{-1}P_5\Phi
    =
    -\im\Opw{
        p+\{p,q\}+\frac12\{\{p,q\},q\}
    }
    +R_{-\frac12}\,,
\end{equation}
where $R_{-\frac12} \in \cL(H^s(\T_N),H^{s+\frac12}(\T_N))$ for any  $s\in\R$.
Then 
\begin{equation}\label{poisson1}
\begin{aligned}
 &    \{p,q\}
    =
    -\tm_1 b_x(x)\omega(\gamma, \xi) +
    \left(
        -\tm_1(b_0)_x
        +\frac12a_2b_x
        -\frac12(a_2)_xb
    \right)\sgn(\xi) + S^{-\frac12}\,,\\
   &   \{\{p,q\},q\}  =
    -\frac{\tm_1}{2}
    \big(b_x^2-bb_{xx}\big)\sgn(\xi)
    + S^{-\frac12}\, .
\end{aligned}
\end{equation}
{\bf Choice of $ b(x) $.}
In view of 
\eqref{poisson1}, \eqref{pq}, we choose the function $b(x)$ in
\eqref{phi.problem} so that the symbol of
order $\frac12$ of $ \Phi^{-1}P_5\Phi $ 
in \eqref{lin2} has constant coefficients, namely 
$ a_2(x)-\tm_1 b_x(x)=\tm_{\frac12}$. 
We define the real $ 2 \pi $-periodic function 
\begin{equation}\label{eq:q_choice}
    b(x):=
    \frac{1}{\tm_1}
    \pa_x^{-1}\big(a_2(x)-\tm_{\frac12}\big)\,,
    \qquad
    \tm_{\frac12}:=
    \frac{1}{2\pi}\int_\T a_2(x)\di x\,.
\end{equation}
{\bf Choice of $ b_0 (x) $.}
We now choose the function $b_0(x)$ in
\eqref{phi.problem} so that the symbol of
order zero of $ \Phi^{-1}P_5\Phi $ 
in \eqref{lin2} has constant
coefficients as well, namely, 
in view of 
\eqref{poisson1},  
we have to solve the equation
\begin{equation}\label{eq:b0_choice}
    -\tm_1(b_0)_x
    +\frac12a_2b_x
    -\frac12(a_2)_xb
    -\frac{\tm_1}{4}
    \big(b_x^2-bb_{xx}\big)
    =\tm_0\,.
\end{equation}
In view of \eqref{eq:q_choice}, and recalling that
$\tm_1 b_x=a_2-\tm_{\frac12}$, $\tm_1 b_{xx}=(a_2)_x$, 
the equation \eqref{eq:b0_choice} rewrites as
\begin{equation}\label{eq:b0_choice2}
    -\tm_1(b_0)_x
    +\frac14(a_2+\tm_{\frac12})b_x
    -\frac14(a_2)_xb
    =\tm_0\,.
\end{equation}
By averaging in $x$ the equation
\eqref{eq:b0_choice2} and integrating
by parts, we put 
\begin{equation}\label{m0}
\begin{aligned}
    \tm_0
    &:=
    \frac{1}{2\pi}\int_\T
    \left(
        \frac14(a_2+\tm_{\frac12})b_x
        -\frac14(a_2)_xb
    \right)\di x
    \stackrel{\eqref{eq:q_choice}}{=}
    \frac{1}{2\tm_1}\frac{1}{2\pi}
    \int_\T
    \big(a_2(x)-\tm_{\frac12}\big)^2\di x\
\end{aligned}
\end{equation}
and then we define the real $ 2 \pi $-periodic function 
\begin{equation}\label{b0}
    b_0(x):=
    \frac{1}{\tm_1}
    \pa_x^{-1}
    \left(
        \frac14(a_2+\tm_{\frac12})b_x
        -\frac14(a_2)_xb
        -\tm_0
    \right)\,.
\end{equation}
{\bf Step 6 : conclusion} By \eqref{lin2}, \eqref{poisson1}, 
\eqref{eq:q_choice}, \eqref{eq:b0_choice2}, \eqref{b0}
we obtain 
\begin{align}\notag
 \Phi^{-1}P_5\Phi  & = 
    \tm_1\pa_x + \frac{\gamma}{2}G(0)\pa_x^{-1}
    -\im\tm_{\frac12}\omega(\gamma, D)
    + \tm_0\cH 
    +R_{-\frac12}\,  \\
    \label{P6}
    & = 
     \tm_1\pa_x 
    -\im\tm_{\frac12}\Omega(\gamma, D)
    + \big(\tm_0  + \frac{\gamma}{2}(1-\tm_{\frac12})\big)\cH 
    +R_{-\frac12}
\end{align}
using  that $G(0)\partial_x^{-1}=\cH+\Ops^{-\infty}$. 
Hence the   real-to-real
Hamiltonian operator $\cL_N^{(6)}:= \b\Phi^{-1}\cL_N^{(5)}\b\Phi$ has the form  $S+K$ claimed in \eqref{eq:main-reduction} with $S$ in \eqref{def:S.stokes} (redefining $\tm_0$)
and the  real-to-real operator
\[
    K
    :=
    \b\Phi^{-1}\bK^{(5)}\b\Phi
    +
    \begin{pmatrix}
        R_{-\frac12}&0\\
        0&\bar R_{-\frac12}
    \end{pmatrix} \in \cL\big( H_N^{s}, H_N^{s+ \frac12 }\big) \ , \ \ \forall s \in \R \ . 
\]
Setting 
$\cU := W Z \cE \cM \cQ \cC e^{\bf X} {\bf \Phi} $
we have proved  Proposition \ref{prop:reduction}.  

\medskip 

We now  verify \eqref{Hypfiner} and \eqref{weaknonresonanceC} for the operator 
$ L_{N} : H^{s+1}_N \subset H^s_N \to H^s_N $. 

\paragraph{Verification of \eqref{Hypfiner} and \eqref{weaknonresonanceC}.}
We apply Proposition \ref{magicspectrum} 
to the transformed operator $ S+ K : H_N^{s+\frac34} \to H_N^{s- \frac14}$.
The Fourier multiplier operator $S$ in \eqref{def:S.stokes} with domain $ \cD (S) := H_N^{s+\frac34}$ is closed and, having purely imaginary Fourier multipliers, is 
skew-adjoint in 
 $H_N^{s-\frac14}$. 
Since $K $ is bounded from $ H_{N}^{s-\frac14} $ to $ H_{N}^{s+\frac14} $ and the immersion  $H_N^{s+\frac14} \hookrightarrow H_N^{s-\frac14}$ is compact, 
 the operator $K : H_{N}^{s-\frac14} \to H_{N}^{s-\frac14} $ is compact.
Thus the  spectrum 
$ \sigma_{H^{s- (1/4)}} (S+K)$  
consists of isolated eigenvalues of finite algebraic multiplicity. 
By bootstrap, all eigenvectors and generalized eigenvectors are smooth, so the spectrum, as well as
the algebraic multiplicities of its eigenvalues, are independent of $s$.

Proposition \ref{magicspectrum}-($ii$) therefore  
implies that, for any $s\in\mathbb R $, 
$ S + K : H_N^{s+\frac34} \to H_N^{s-\frac14} $ 
has compact resolvent and, 
for any  $ a \in (0,1]$, there is  $ r := r(a) >0$ and a positive constant 
$C_{a} > 0  $ such that   
\be\label{smooth.est1}
\sup_{\Re z \geq a |z|  \atop |z| \geq r }\norm{(z- (S+K))^{-1}}_{\cL(
H_N^{s-\frac14},H_N^{s+\frac34})} \leq C_{a}  \, . 
\ee
We want to deduce a similar estimate for 
\be\label{coniut}
(z- L_{N})^{-1} = \cU (z- (S+K))^{-1} \cU^{-1}  \, .
\ee 
By using  only  \eqref{isoms} we conclude just  that 
$ (z- L_{N})^{-1} : H^s_N \to H^{s+\frac12}_N $.
The next ``elliptic'' regularity result proves  that the resolvent actually 
maps into $ H^{s+1}_N $.

\begin{lemma}\label{lem:res}
For any $ a \in (0,1] $
there is $r := r(a) >0$ and $ C_a > 0 $ such that 
\be\label{uppb1}
\sup_{\Re z \geq  a |z|  \atop  |z| \geq r}
\norm{(z- L_{N})^{-1}}_{\cL(H^s_N, H^{s+1}_N)} \leq C_{a} \, . 
\ee
\end{lemma}

\begin{proof}
 In view of \eqref{linearizedoperatorSW}, \eqref{goodunknown} and \eqref{eq:main-reduction} we have  
\begin{equation}\label{reso}
(z- L_{N})\vet{\hat \eta}{\hat \psi} = \vet{f_1}{f_2}
\quad 
\Leftrightarrow
\quad 
(z- \cL_N)\vet{\hat \eta}{\hat \omega} 
= Z^{-1} W^{-1}\vet{f_1}{f_2} 
\end{equation}
where $\hat \omega:= \hat \psi - B \hat \eta - \tfrac{\gamma}{2} \pa_x^{-1}  \hat \eta $ is the  linear good unknown after the Wahlén coordinates. 
Let $ f = \vet{f_1}{f_2} \in H^s_N $.  By \eqref{smooth.est1} and \eqref{isoms}, for any $z $ in the right sector $ \Re z \geq a |z|, $ $|z| \geq r $, it results 
\be\label{stimaome}
 \| \hat \eta \|_{s+\frac12} 
+ \| \hat \psi \|_{s+\frac12} \simeq_s
 \| \hat \eta \|_{s+\frac12} 
+ \| \hat \omega \|_{s+\frac12}\lesssim_s \| f \|_s \, 
\ee
using also that $W,  Z : H^t_N \to H^t_N $ are bounded for any $ t \in \R $. 
 We claim that 
 $ \hat \eta, \hat \omega \in H^{s+1}(\T_N) $ and 
\be\label{voluta}
\| \hat \eta \|_{s+1} + \| \hat \omega \|_{s+1}  \lesssim_s \| f \|_s \, ,
\ee
allowing to conclude that 
$ \Big\| \vet{\hat \eta}{\hat \psi} \Big\|_{s+1} \lesssim_s \| f \|_s  $, 
and thus \eqref{uppb1}. In view of \eqref{goodunknown}  the 
second system in \eqref{reso} is  
\begin{align}
\label{res.L2}
 &    (z - \pa_x \circ U) \hat \eta  
    =  g_1:=  f_1 + G(\und \eta) \hat \omega  + \tfrac{\gamma}{2}G(\und \eta) \pa_x^{-1}  \hat \eta  \ , \\
& (z - U\pa_x )\hat \omega = g_2:= f_2- B f_1 
- \tfrac{\gamma}{2} \pa_x^{-1}  f_1
-  a \hat \eta  
+ \tfrac{\gamma^2}{4} \pa_x^{-1}  G(\und \eta) \pa_x^{-1}  \hat \eta
+\tfrac{\gamma}{2}\pa_x^{-1}  G(\und \eta)  \hat \omega
+ 
{\tfrac{\gamma}{2} \big( \pi_0 ( V_\gamma \hat \eta ) + V_\gamma \, \pi_0 \hat \eta \big)}
\, .  \notag 
\end{align} 
The rectification of the transport in  \eqref{straight} with $\cE = \begin{pmatrix}
    \cE_1 & 0 \\
    0 & \cB 
\end{pmatrix}$ in \eqref{defcE}, and $ \cE_1 := (1+ \beta_x (x) ) \circ \cB $,  allows us to write the solution of  \eqref{res.L2} as 
\be\label{rettifi}
\hat \eta = \cE_1 (z- \tm_1\pa_x)^{-1} \cE_1^{-1} g_1 \, , \quad  
\hat \omega = \cB (z- \tm_1\pa_x)^{-1} \cB^{-1} g_2 \, .  
\ee 
This allows to conclude  that $ \hat \omega \in H^{s+1} (\T_N)$. 
Indeed, by \eqref{stimaome}, the fact that 
$ \cB, \cB^{-1} $ are isomorphisms of $ H^t (\T_N) $ for any $ t $, and the elliptic estimate 
$ |z- \im \tm_1 \xi | \geq c \langle \xi \rangle $, for any $ \xi \in \R $,  in the right sector $ \Re z \geq a |z|, $ $|z| \geq r $, we deduce  that 
$ \| \hat \omega \|_{s+1}  \lesssim_s \| f \|_s $. Then 
by the first identity in \eqref{rettifi}, 
the fact that 
$ \cE_1, \cE^{-1}_1 $ are isomorphisms of $ H^t (\T_N) $ for any $ t $,
since 
the  Dirichlet-Neumann operator has order $ 1 $, 
we deduce  $ \hat \eta    \in H^{s+1}(\T_N) $
and $ \| \hat \eta \|_{s+1}  \lesssim_s \| f \|_s $. 
\end{proof}

\noindent{\underline{Verification of \eqref{Hypfiner}:}} 
The  operator 
$ L_{N} : H^{s+1}_N \to H^{s}_N $ has not empty resolvent set, and 
compact resolvent, thus 
its spectrum consists of isolated eigenvalues with finite algebraic multiplicity and all the eigenfunctions and generalized eigenfunctions are smooth. It results that
\be\label{spugu}
\sigma_{H^{s}_N} (L_{N}) = 
\sigma_{H^{s-(1/4)}_N} (S+K) \, . 
\ee
Indeed if  $ L_{N}u = \lambda u $  
 is a non-zero  eigenfunction $ u \in H^{s+1}_N$, then 
$ w= \cU^{-1} u \in H_N^{s+(3/4)}$  is a non-zero  eigenfunction of 
$ (S+K)w=\lambda w$. This proves 
$  \sigma_{H^s_N}(L_{N} )\subseteq\sigma_{H^{s-1/4}_N}(S+K) $. The other inclusion 
follows similarly.

In view of \eqref{eq:unstable-hypothesis} there is at least one eigenvalue 
with  positive real part. Let   
$$ 
0 < \delta \leq  \Gamma_{\rm max} 
:= \max_{\lambda\in\sigma(L_N)}\Re\, \lambda \, . 
$$ 
By Proposition \ref{magicspectrum}-($i$), the eigenvalues of
$S+K $ with real part greater than or equal to $ \delta > 0 $ are finitely many   
and, by \eqref{spugu} we conclude that 
\begin{equation}\label{autovalori-int}
\sigma_{L^2(\T_N)} (L_{N}) 
\cap\{\lambda \in \C \,   :  \,  \Re\,\lambda \geq \delta \} = 
   \{\lambda_1, \ldots, \lambda_\tq \} = \lambda 
\end{equation}
is finite and consists of isolated eigenvalues of finite algebraic multiplicity.

Denote by $ E $ the finite dimensional 
generalized eigenspace  associated to $ \{\lambda_1, \ldots, \lambda_\tq \}$, so that  
$
    \sigma(L_{N}\vert_E) = \{\lambda_1, \ldots, \lambda_\tq \} $.
Since $L_{N}$ is a real-to-real operator, 
if  $\lambda$ is an eigenvalue so is  $\bar \lambda$, hence 
$E = \bar E$. Denoting $ P $ the Riesz projector \eqref{PRiesz}
associated to the eigenvalues  $ \{\lambda_1, \ldots, \lambda_\tq \} $ 
we have the direct sum decomposition \eqref{decofin}
with   $ E = \ran P $, $ E' = \{ 0 \} $, $ C = \ker P $ and 
therefore $ L_{N} $ is represented by the block matrix of operators 
\be\label{splitting}
 L_{N} = \begin{bmatrix}
        (L_{N})_E & 0  \\ 
        0 & (L_{N})_C
    \end{bmatrix}  \, , \quad 
    (L_{N})_E := (L_{N})_{|E} \, ,  \quad 
    (L_{N})_C := (L_{N})_{|C} \, ,    
\ee
as in \eqref{Sldeco}, with  $ (L_{N})^C_E = 0 $. It results 
\begin{equation}\label{LC.stokes}
    \sigma(L_{N}\vert_E) = \lambda = \{\lambda_1, \ldots, \lambda_\tq \} \, ,
\qquad 
 \sigma\big((L_N)_{|C}\big)=\sigma(L_N)\setminus\{\lambda_1,\dots,\lambda_\tq\}\subset\{\Re\lambda<\delta\}  \, . 
\end{equation}

\noindent{\underline{Verification of \eqref{weaknonresonanceC}:}} 
 For any $\alpha \in \N_0^\tq$ with $|\alpha| \geq 2$, we have, recalling \eqref{autovalori-int},   
 the lower bound
$ \Re (\alpha \cdot \lambda) \geq |\alpha| \delta \geq 2 \delta  $ and therefore, in view of \eqref{LC.stokes},  
\be\label{alpha.lambda.res.stokes}
 \alpha \cdot \lambda \notin \sigma \big(  (L_{N})_C \big) \, ,
 \quad  \forall \alpha \in \N_0^\tq \, , \ |\alpha| \geq 2 \, .  
\ee
We now verify the uniform smoothing resolvent estimate in \eqref{eq:inverseC}. 
We define the constant 
$$
a := \frac{\Gamma_{\rm min}}{|\lambda|_{\rm max}}  \in (0,1]  
$$
where   $ \Gamma_{\rm min}:=  
 \min_{j=1, \ldots, \tq} \Re\, \lambda_j 
\geq \delta > 0  $ and  
$|\lambda|_{\rm max} := \max_{j=1, \ldots, \tq} |\lambda_j| $, so that 
\be\label{conea}
\Re (\alpha \cdot \lambda)  \geq \Gamma_{\rm min} |\alpha |
\geq 
\Gamma_{\rm min} \frac{|\alpha \cdot \lambda| }{|\lambda|_{\rm max}}  = 
a  |\alpha \cdot \lambda| \, , \quad \forall \alpha \in 
\N_0^\tq \, . 
\ee
By Lemma \ref{lem:res} 
and since  
$ | \alpha\cdot \lambda |  \geq \Gamma_{\rm min} |\alpha | \geq r $  for any multi-index $ \alpha \in \N_0^\tq $ such that $ |\alpha|  \geq  
r / \Gamma_{\rm min} $ we deduce
by \eqref{uppb1} and \eqref{conea} that 
\be\label{permolti}
\sup_{|\alpha|  \geq r / \Gamma_{\rm min}  }
\norm{(\alpha\cdot \lambda - L_{N})^{-1}}_{\cL(H^s_N, H^{s+1}_N)} \leq C_{a} \, . 
\ee
Since the subspace $ C $ is $ L_{N}$ invariant, cf. 
\eqref{splitting},  we have 
$ (z - (L_{N})_C)^{-1} = (z - L_{N})^{-1}_C $
and we deduce by \eqref{permolti} 
that
\be\label{smooth.est3}
\sup_{|\alpha| \geq r/\Gamma_{\rm min} }
   \norm{(\alpha\cdot \lambda- (L_{N})_C)^{-1}}_{\cL(H^s_N, H^{s+1}_N)} \leq  C_a \,. 
\ee
We are left to control the finitely many cases  $ 2 \leq |\alpha| < r/\Gamma_{\rm min}$.
But in view of \eqref{alpha.lambda.res.stokes}, 
$ \norm{(\alpha\cdot \lambda- (L_{N})_C)^{-1}}_{\cL(H^s_N, H^{s+1}_N)} < \infty $ 
which, together with \eqref{smooth.est3}, implies 
\eqref{eq:inverseC}.

Theorem \ref{thm:main.stokes}
now follows by the abstract 
Theorems  \ref{thm:main2} and \ref{thm:equiv-regularity}.

\subsection{Nonlinear instability of  gravity-capillary  2d traveling waves}\label{sec:grav.ww}

In case $\kappa >0$,
we  apply 
Theorems  \ref{thm:main2}  
and \ref{thm:equiv-regularity} to the real-to-real equivariant water waves vector field $ \cX (u) \equiv F_{c_\epsilon,\kappa,0} (u) $ defined in \eqref{WWeq.c}, 
acting between the  
Sobolev spaces 
$$
X = \sH^{s_*-m}_N \, , 
\quad 
Y = \sH^{s_*}_N \, ,
\quad 
s_* = \tfrac{11}{2} \, , \quad m=\tfrac32 \, ,   
$$
where $ \sH^s_N $ is defined in  \eqref{stokes.space.k}. 
The Sobolev scale 
$ (\sH^s_N)_{s \in \R} $ satisfies \eqref{assG}. 
Both the Stokes waves and the Wilton ripples 
$ u_\e  \equiv 
(\eta_\e(x),\psi_\e(x)) $ 
are equilibrium solutions of $ F_{c_\e,\kappa,0} (u_\e) = 0 $. 
As in the pure gravity case the 
linearized operator $\sL \equiv L_N =  \di_u F_{c_\e,\kappa, 0} (u_\e) $ readily 
verifies  assumption \eqref{assL} and the nonlinearity  
$\sN(u) := F_{c_\e, \kappa,0 }(u+u_\e) - F_{c_\e, \kappa,0}(u_\e)-L_{N} u$ satisfies the analyticity property  \eqref{assN}.  

Assumptions \eqref{Hypfiner} and \eqref{weaknonresonanceC} 
will be verified as a consequence of Proposition \ref{prop:reduction.k} below.
The linearized operator \eqref{lin.k} 
at    $(\und \eta, \und \psi)$ 
in a reference frame 
traveling 
with the wave speed $ \und c $ is 
the real autonomous Hamiltonian operator 
\begin{align} \label{linearizedoperatorSW.k}
L_{N}   :=  \di_{u} F_{\underline{c}, \kappa,0 }(\und{\eta}, \und{\psi}) 
= \begin{pmatrix}
 -G(\und\eta)B-\partial_x\circ(V-\und c) & G(\und\eta)  \\ 
	-1 - {B V_x} -BG(\und\eta)\circ B+\kappa \partial_x \circ l \circ\partial_x & -(V-\und c)\partial_x+B G(\und\eta)
\end{pmatrix} 
\end{align}
where
$ V := V_0 $ and 
$ B := B_0  $ 
are the $  2 \pi $-periodic  functions  in \eqref{defVB} 
with $ \gamma = 0 $ and
 \be\label{def:l}
 l:= l(x):=(1+ \und \eta_x^2)^{-3/2} \, .
 \ee
\begin{proposition}{\bf (Pseudodifferential normal form)}\label{prop:reduction.k}
Let  $(\und \eta, \und \psi)$   be a 
$ 2 \pi $-periodic traveling wave solution 
of \eqref{WWeq.c}, traveling with speed $ \und c $. 
Then there exists an isomorphism
\begin{equation}\label{eq:main-reductiongc.k}
\cU : H_N^{t+\frac14} \longrightarrow \sH_N^t  \, , 
\ \  \forall t \in\R \,  \qquad 
{\rm such \  that} \qquad 
\cU^{-1} L_{N}\cU= S + K 
\end{equation}
where 
\begin{itemize}
\item $ S $ is the skew-adjoint  Fourier multiplier 
\begin{equation}\label{def:S.stokes.k}
   S:=  
   \begingroup 
\setlength\arraycolsep{-20pt}\begin{pmatrix}
  -\im\tm_{\frac32}\omega(\kappa,D)
    +\tm_1\pa_x
    -\im\tm_{\frac12}|D|^{\frac12}
    +\tm_0\cH & 0 \\
    0 &    \im \tm_\frac32 \omega(\kappa, D) + \tm_1 \pa_x + \im \tm_{\frac12} |D|^{\frac12}  +  \tm_0 \cH
    \end{pmatrix}\endgroup 
\end{equation}
with real constants $ \tm_\frac32  $, 
$ \tm_{1}, \tm_{\frac12}, \tm_0 $ and dispersion relation 
\be\label{dispcapk}
\omega(\kappa, D):= 
\begin{cases}
\sqrt{D \, \tanh( \tth D) \big( \kappa D^2 + 1 \big)}  & {\rm if} \ \tth < + \infty \\
\sqrt{|D| \, \big( \kappa D^2 + 1 \big)}  & {\rm if} \ \tth = + \infty \, ; 
\end{cases}
\ee 
\item $K$ is a bounded operator in $\cL\big( H_N^{t+\frac14}, H_N^{t+ \frac34 }\big)$ for any $ t  \in \R $.
\end{itemize}
\end{proposition}
Note that in the capillary case no assumption 
like  \eqref{TaylorU} on the traveling wave is required. Actually  the  rectifying diffeomorphism 
\eqref{betasolved.app}, which reduces the highest order term to constant coefficients, is defined for any $ \und \eta $.

Postponing the proof of this proposition, we now  verify \eqref{Hypfiner} and \eqref{weaknonresonanceC}.

\noindent{\underline{Verification of \eqref{Hypfiner}:}} 
The Fourier multiplier operator $S$ in \eqref{def:S.stokes.k} with domain $ \cD (S) := H_N^{s+\frac74}$ is closed and skew-adjoint in $ H^{s+\frac14}_N$ having  purely imaginary symbol, and 
$K$ is compact in $H_{N}^{s+\frac14}$.
Moreover
\be\label{spectrum.stokes.k} 
\sigma (L_{N}) := \sigma_{\sH_N^s} (L_{N}) = \sigma_{H_N^{s+\frac14}} (S+K)
\ee
by \eqref{eq:main-reductiongc.k}. The spectrum does not depend on $ s $ since the 
generalized eigenvectors are $ C^\infty $.
We apply 
Proposition \ref{magicspectrum} to $ S + K $ with $\cH = H_N^{s+\frac14} $
and domain $ \cD (S)$, obtaining \eqref{autovalori-int} and then, arguing as in the pure gravity case, we verify \eqref{Hypfiner}.

\noindent{\underline{Verification of \eqref{weaknonresonanceC}:}} 
One argues as in the pure gravity case, replacing 
 \eqref{permolti} by 
\be\label{permoltigc.k}
\sup_{|\alpha|  \geq r / \Gamma_{\rm min}  }
\norm{(\alpha\cdot \lambda - L_{N})^{-1}}_{\cL(\sH^s_N, \sH^{s+\frac32}_N)} \leq C_{a} \,  
\ee
which follows by  Proposition \ref{magicspectrum}-$(ii)$  evaluating at    $z = \alpha\cdot \lambda$  which belongs   to a  cone  as in  \eqref{conea}, 
and by \eqref{coniut}, since $ \cU $ in \eqref{eq:main-reductiongc.k} is an isomorphism.
\\[1mm]{
\bf Proof of  Proposition \ref{prop:reduction.k}.} 
We conjugate the linear real Hamiltonian 
operator $L_{N}$ in \eqref{linearizedoperatorSW.k} 
with the linear good unknown transformation $ Z $ in 
\eqref{goodu} obtaining the real Hamiltonian operator 
\be\label{cL1.k.app}
 \cL_{N}^{(1)} :=Z^{-1} L_{N} Z = \begin{bmatrix}
        \partial_x\circ U(x)& G(\und\eta)\\
        - a(x)+\kappa \partial_x\circ l(x)\circ \partial_x ~~& U(x)\partial_x
    \end{bmatrix}  
\ee
where 
$ U (x) := {\und c} - V (x)$ and 
$ a (x) := 1- U  B_x (x) $. 
\\[1mm]
{\bf Step 1: Symplectic diffeomorphism of the torus.} We  conjugate $\cL_{N}^{(1)} $
in \eqref{cL1.k.app} with  the symplectic change of variable
$$
(\cE u)(x) :=  \sqrt{1+\beta_x(x)} \, (\cB u)( x) \, , \qquad 
\cB \mbox{ in } \eqref{defcB} \, , 
$$
where $\beta(x)$ is the  $2\pi$-periodic function 
\begin{equation}
\label{betasolved.app}
\beta(x) := \partial_x^{-1} \Big(  \Big(\frac{\tm}{l(x)}\Big)^{1/3} - 1 \Big) \,,
\quad 
\tm:= \Big(\frac{1}{2\pi} \int_\T l(x)^{-1/3} \,\wrt x \Big)^{-3} \, . 
\end{equation}
Note that 
\begin{equation}\label{betachoi.app}
(1+ \beta_x(x))^3 l(x) = \tm \, , 
\qquad l(x) =(1+ \und \eta_x^2)^{-3/2} \, . 
\end{equation}
By direct computation we have  
\begin{align}
\cE^{-1} U \partial_x \cE & =
\big\{ \cB^{-1} \big( U ( 1+\beta_x ) \big) \big\}  \pa_y + \tfrac12
\big\{ \cB^{-1} \big( U \beta_{xx}(1+\beta_x)^{-1} \big) \big\} \, , \label{conj1.app} \\
\cE^{-1}\partial_x U \cE  & = \big\{\cB^{-1}\big( U ( 1+\beta_x ) \big)\big\} 
\pa_y + \{\cB^{-1}( U_x +\tfrac12 U \beta_{xx}(1+\beta_x)^{-1}) \} \,, \\
\cE^{-1}a\cE & = \{ \cB^{-1} a\}\, ,  \\
\cE^{-1} \partial_x \circ l(x) \circ \partial_x \cE 
& = \big\{\cB^{-1} (1+\beta_x)^\frac12\big\}\, \pa_y \,  \big\{ \cB^{-1}( l (1+\beta_x )) \big\} \,\pa_{y}\, \big\{\cB^{-1} (1+\beta_x)^\frac12 \big\} \, . 
\label{omegavf.app}
\end{align}
Decomposing $G(\und \eta)$ as in \eqref{ste3} and 
using also  \eqref{conG} we obtain
\begin{equation}\label{conDN0.app}
\cE^{-1} G(0) \cE = \{\cB^{-1} (1+\beta_x)^\frac12 \} \, G(0) \, \{\cB^{-1} (1+\beta_x)^\frac12 \} + \wt \cR_1 \,, 
\end{equation}
where $\wt \cR_1 := \{\cB^{-1} (1+\beta_x)^{-\frac12}  \} \, \cR_1 \, \{\cB^{-1} (1+\beta_x)^\frac12 \}  $ is in $ \Ops^{-\infty}$.
In conclusion, by \eqref{conj1.app}-
\eqref{conDN0.app}
we obtain 
the real Hamiltonian operator 
    \begin{equation}
\label{cL1.app}
\begin{aligned}
\cL_{N}^{(2)}  := \cE^{-1} \cL_{N}^{(1)} \cE  
= \begin{pmatrix}
 a_1\pa_y +a_4  & a_2 G(0) a_2 \\
 \kappa a_2 \pa_y a_3 \pa_y a_2  - a_5  & a_1\pa_y +a_6
\end{pmatrix}
+ \bK^{(2)} \,,
\end{aligned}
\end{equation}
with real $2\pi$-periodic functions 
\begin{align}
a_1(y) &:= \cB^{-1}\big( (1+\beta_x)U \big) \,, &
a_2(y) &:= \cB^{-1}\big(\sqrt{1+\beta_x}\big) \,, &
a_3(y) &:= \cB^{-1}\big( l(x)(1+\beta_x) \big) \,, \label{ta1.app} \\[1ex]
a_4(y) &:= \cB^{-1}\Big( \frac{U \beta_{xx}}{2(1+\beta_x)} + U_x \Big) \,, &
a_5(y) &:= \cB^{-1}a \,, &
a_6(y) &:= \cB^{-1}\Big( \frac{U \beta_{xx}}{2(1+\beta_x)} \Big) \,, \label{ta6.app}
\end{align}
and $\bK^{(2)} $ a  matrix of real operators in $\Ops^{-\infty} $.
\\[1mm]
{\bf Step 2: Reduction to constant coefficients of the capillary term.}
We  conjugate the operator  $\cL_{N}^{(2)} $  in \eqref{cL1.app}  with the 
multiplication matrix operator
\begin{equation}
\label{Q.app}
\cQ := \begin{pmatrix}
q & 0 \\
0 & q^{-1}
\end{pmatrix} \ , \qquad
\cQ^{-1} := \begin{pmatrix}
q^{-1} & 0 \\
0 & q
\end{pmatrix}\,,\qquad  
q (x) := \left(\frac{1}{a_3(x) }\right)^{1/4} 
  \, . 
\end{equation}
The maps
$ \cQ $ and $ \cQ^{-1} $ are symplectic. 
We have that 
\begin{align}
\label{L31.app}
\cL_{N}^{(3)}  := \cQ^{-1} \cL_{N}^{(2)} \cQ  = 
\begin{pmatrix}
 q^{-1} \big( a_1\pa_y +a_4 \big) q & q^{-1} a_2 G(0) a_2 q^{-1} \\
 q \big( \kappa a_2 \pa_y a_3 \pa_y a_2  - a_5 \big)q
 & q \big( a_1\pa_y +a_6 \big) q^{-1}
\end{pmatrix}
 +   \bK^{(3)}   \,  \ 
\end{align}
where  $  \bK^{(3)}:= \cQ^{-1}  \bK^{(2)} \cQ  $ is a  smoothing remainder
in $ \Ops^{-\infty} $.
By the definition of  $ q $ in \eqref{Q.app}  the coefficients 
of the highest order terms of the off-diagonal operators  satisfy 
\begin{equation}
\label{scelgo.app}
q^{-2} a_2^2 = q^2 a_2^2 a_3 
= a_2^2 \sqrt{a_3}   
\stackrel{\eqref{ta1.app},
\eqref{betachoi.app}} =  \tm_{\frac32}  \qquad
{\rm with} \qquad  
\tm_{\frac32}   := \sqrt{\tm}  
\, . 
\ee
Note that, since 
by \eqref{scelgo.app} the function $ q^{-1} a_2 $ is independent of $ x$, we have  
\begin{equation}\label{expanB.app}
 q^{-1} a_2 G(0) a_2 q^{-1} = q^{-2} a_2^2 G(0) \, .
\end{equation}
Moreover we have the expansion
\begin{equation}\label{a7.app}
q a_2 \pa_y a_3 \pa_y a_2 q  =  
q^2 a_2^2 a_3   \pa_y^2 + (q^2 a_2^2 a_3)_y \pa_y + 
q a_2(a_3 (q a_2)_y)_y	 \stackrel{\eqref{scelgo.app}} =  \tm_{\frac32} \pa_y^2 + a_7 
\end{equation}
where $ a_7  := q a_2(a_3 (q a_2)_y)_y $. 
In conclusion, the operator $\cL_N^{(3)}  $ in \eqref{L31.app} is,  
in view of  \eqref{expanB.app}
and \eqref{a7.app}, 
the real Hamiltonian operator 
\begin{equation}
\begin{aligned}
\label{cL2-final.app}
\cL_{N}^{(3)} = 
 \begin{pmatrix}
 a_1 \pa_y + a_8 & \tm_{\frac32}  G(0) \\
 -\tm_{\frac32} \left(-\kappa \pa_y^2+1\right)-a_9
 & a_1 \pa_y + a_{10}
\end{pmatrix}  
 +  \bK^{(3)}
\end{aligned}
\end{equation}
where
\begin{align}
\label{bV2.app}
& a_{8} := a_1 q^{-1} q_y   + a_4\,, \quad
a_9 :=  a_5 q^2  - \tm_{\frac32}  -  \kappa a_7 \,,\quad 
 a_{10}:=-a_1q^{-1}q_y    +a_6\,. 
\end{align} 
The operator $\cL_{N}^{(3)}$ is Hamiltonian, so by \eqref{cA}
one has the identity
$ a_8+a_{10}=(a_1)_y $
which  can be also checked directly using the definitions of the functions. 
Thus we write $\cL_{N}^{(3)}$ 
in \eqref{cL2-final.app} using the Weyl quantization as
\be\label{LN3c}
\cL_{N}^{(3)}
=\cJ \Opw{A^{(3)}}+ {\bf K}^{(3)} \ , 
\ee
where, also  relabeling the space variable $y\rightsquigarrow x$,
\[
A^{(3)}(x,\xi)=
\begin{pmatrix}
\tm_{\frac32}(\kappa\xi^2+1)+a_9(x)
&
-\im a_1(x)\xi+b(x)
\\[3pt]
\im  a_1(x)\xi+b(x)
&
\tm_{\frac32}\tG(\xi)  
\end{pmatrix} \ , 
\qquad 
b(x):=\frac12 (a_8(x)-a_{10}(x)) \, . 
\]
{\bf Step 3: Symmetrization of order $\frac32$.}
We now conjugate $\cL_{N}^{(3)} $  in \eqref{LN3c}   by the symplectic transformation 
\begin{equation}\label{map_test_M.k.app}
	\cM:= \begin{pmatrix}
	\Lambda & 0 \\ 0 & \Lambda^{-1}
	\end{pmatrix}\,,\quad
	\cM^{-1} := \begin{pmatrix}
	\Lambda^{-1} & 0 \\ 0 & \Lambda
	\end{pmatrix}\,,
\end{equation}
where $\Lambda \in \Ops^{- \frac14} $ is the Fourier multiplier
\begin{equation}\label{Lambda.app}
	\Lambda := \pi_0 + 
\left(\frac{G(0)}{1+\kappa D^2}\right)^{1/4}
\,, \quad \text{with inverse} \quad \Lambda^{-1}:=  \pi_0 + \left(\frac{G(0)}{1+\kappa D^2}\right)^{-1/4} \in \Ops^{ \frac14}  \,,
\end{equation}
and $\pi_0 $ is the  projector on the zero mode defined in \eqref{defpi0}.
We have the identity
\begin{equation}\label{LCL.app}
 \Lambda \big(-\kappa  \pa_x^2+  1   \big) \Lambda  = \Lambda^{-1}G(0) \Lambda^{-1} + \pi_0 = \omega(\kappa, D)+\pi_0 \, ,   
\end{equation}
where $\omega(\kappa, D) $ is 
the dispersion relation  in \eqref{dispcapk}, and using the symbolic calculus Proposition \ref{prop:comp} we obtain 
\be\label{L4}
\mathcal L_{N}^{(4)} :=
\cM^{-1} \cL_{N}^{(3)} \cM
=\cJ \Opw{A^{(4)}} + \bK^{(4)}
\ee
where
\[
A^{(4)}(x,\xi)=
\begin{pmatrix}
\tm_{\frac32}\omega(\kappa,\xi)
&
-\mathrm i a_1(x)\xi+b_4(x)
\\[2pt]
\mathrm i a_1(x)\xi+b_4(x)
&
\tm_{\frac32}\omega(\kappa,\xi)
\end{pmatrix} , 
\quad 
b_4:
=b+\frac14 (a_1)_x \, , 
\]
and $\bK^{(4)}$ is a real operator in $\Ops^{-\frac12}$. 
\\[1mm]
{\bf Step 4: complex coordinates.}
We now  conjugate the operator $\cL_{N}^{(4)} $  in \eqref{L4} via the transformation $\cC$  defined in \eqref{C_transform}, obtaining the Hamiltonian operator
\be
\label{cL4.app}
\begin{aligned}
\cL_{N}^{(5)} & := \cC^{-1} \cL_{N}^{(4)} \cC 
=J_{c}\Opw{A^{(5)}}
+\mathbf K^{(5)},
\end{aligned}
\ee
where $ J_c  $ is the Poisson tensor in \eqref{Jc} and 
\[  
A^{(5)}(x,\xi)=
\begin{pmatrix}
\mathtt m_{\frac32}\omega(\kappa, \xi)-a_1(x) \xi&\mathrm i b_4 (x) \\
-\mathrm i b_4 (x) &\mathtt m_{\frac32}\omega (\kappa, \xi) +a_1 (x) \xi
\end{pmatrix}
\]
and  $\bK^{(5)}$ is a real-to-real operator in $\Ops^{-\frac12}$. Note that $ \Opw{A^{(5)}} $ is  self-adjoint. 
\\[1mm]
{\bf Step 5: Block diagonalization up to $ \Ops^{-1/2}$.}
We now transform the operator $\cL_{N}^{(5)}$ in \eqref{cL4.app} into the operator $\cL_{N}^{(6)}$ in \eqref{cL6M.app} which is block diagonal up to a regularizing remainder. We  conjugate $ \cL_{N}^{(5)} $  via the  symplectic map $ e^{\bX}$, where 
$\bX$ is the	real-to-real Hamiltonian operator 
\begin{equation}\label{geno.app}
	\bX:= J_c \Opw{\begin{bmatrix}
	0 & \und \chi(x,\xi) \\ \und \chi(x,\xi) & 0   
	\end{bmatrix}},
	\qquad
	\und \chi(x,\xi):= \big(2\,  \tm_\frac32 \omega (\kappa, \xi) \big)^{-1}b_4(x) \chi (\xi)  \in S^{- \frac32} 
	\end{equation}
and  $\chi(\xi)$ is the cut-off function defined in
\eqref{cutoff}. We have
\begin{equation}\label{conM+1.app}
\cL_{N}^{(6)} := e^{-\bX}\,\cL_{N}^{(5)}\,e^{\bX}
= e^{-\bX} J_c \Opw{A^{(5)}} e^{\bX} + e^{-\bX} \bK^{(5)} e^{\bX} \, .
\end{equation}
Since the flow $ e^{\pm \tau \bX} $, $ \tau \in [0,1] $, is bounded on $ H^s_N $ for any
$ s \in \R $, the operator 
$ e^{-\bX} \bK^{(5)} e^{\bX}$ is in $ \cL(H^s_N,H^{s+\frac12}_N) $.  
By the Lie expansion \eqref{lie_abstract} with $ M = 1 $,
\begin{align}
e^{-\bX} J_c \Opw{A^{(5)}} e^{\bX}
& = J_c \Opw{A^{(5)}} + \big[ J_c \Opw{A^{(5)}}, \bX \big] \label{Lie5.app} \\
& \quad + \int_0^1 (1-\tau)\, e^{-\tau\bX}
\big[ \big[ J_c \Opw{A^{(5)}}, \bX \big], \bX \big] e^{\tau\bX}\, \di\tau \label{re1}
\end{align}
where \eqref{re1} 
belongs to $ \cL(H^s_N,H^{s+\frac32}_N) $
for any $ s \in \R $, because
$[[J_c\Opw{A^{(5)}},\mathbf X],\mathbf X] $ is in $ \Ops^{-\frac32}$.
The zero order off-diagonal terms in 
\eqref{Lie5.app} cancel. Indeed 
\begin{equation}\label{dec5.app}
J_c \Opw{A^{(5)}} = \tm_{\frac32} J_c \Opw{\omega(\kappa,\xi)}
+ \Opw{\im a_1(x)\xi}\, {\rm Id}
+ \Opw{\begin{bmatrix} 0 & b_4(x) \\ b_4(x) & 0 \end{bmatrix}}
\end{equation}
and, 
writing $ \omega := \omega(\kappa,\xi) $
and using symbolic calculus,  
\begin{align} \label{anche1}
\big[\mathtt m_{\frac32}J_c\mathrm{Op}^W(\omega),\mathbf X\big]
&=-\mathtt m_{\frac32}\,\Opw{\begin{bmatrix}0&\omega\#\underline\chi+\underline\chi\#\omega\\ \omega\#\underline\chi+\underline\chi\#\omega&0\end{bmatrix}}\\
&=-\mathtt m_{\frac32}\,\Opw{\begin{bmatrix}0&2\,\omega\,\underline\chi\\ 2\,\omega\,\underline\chi&0\end{bmatrix}} 
+ \Ops^{-2}
\stackrel{\eqref{geno.app}} =-\Opw{\begin{bmatrix}0&b_4(x)\\ b_4(x)&0\end{bmatrix}}+ \Ops^{-2}. \notag 
\end{align}
In conclusion, by \eqref{conM+1.app}-\eqref{anche1} we obtain the real-to-real Hamiltonian operator
\begin{equation}\label{cL6M.app}
\cL_{N}^{(6)} = J_{c}\Opw{A^{(6)}} + \bK^{(6)} \, , \quad
A^{(6)}(x,\xi) :=
\begin{pmatrix}
\tm_{\frac32}\omega(\kappa,\xi) - a_1(x)\xi & 0 \\
0 & \tm_{\frac32}\omega(\kappa,\xi) + a_1(x)\xi
\end{pmatrix} 
\end{equation}
where $ \bK^{(6)} $ belongs to 
$ \cL(H^s_N,H^{s+\frac12}_N) $ for any $ s \in \R $.
\\[1mm]
{\bf Step 6: reduction of the diagonal symbols.}
We now transform the operator $\cL_{N}^{(6)}$ in \eqref{cL6M.app}
into the 
operator $\cL_{N}^{(7)} $ in \eqref{cL7.app} which has constant coefficients at non-negative orders, by 
conjugating $\cL_{N}^{(6)}$ 
through the real-to-real symplectic operator 
\begin{equation}\label{Phi1.app}
\b\Phi := \begin{pmatrix}
\Phi & 0 \\ 0 & \bar{\Phi}
\end{pmatrix} 
\end{equation}
where $\Phi:=\Phi^\tau|_{\tau=1} $ is the time $ 1 $-flow of the PDE
\begin{equation}\label{phi.problem.app}
\begin{cases}
\partial_\tau \Phi^\tau =  A \Phi^\tau \, , \\
\Phi^0 = {\rm Id} 	\,  , 
\end{cases}  \quad  
A:= \im \Opw{ b_1(x) |\xi|^\frac12 + b_0(x) \sgn(\xi) + b_{-\frac12}(x) 
|\xi|^{-1/2} } 
\end{equation}
where $b_1(x),b_0(x), b_{-\frac12}(x)$ are  smooth real 
$2\pi$-periodic functions  
to be determined.
Since the operator
$A$ is skew-adjoint, by usual energy estimates, the flow $\Phi^\tau$ is  
 bounded  in $H^s(\T_N)$,
for any $s\in\R$ and $\tau\in[-1,1]$.

First we rewrite the operator $\cL_{N}^{(6)}$ in \eqref{cL6M.app} as 
\be\label{P6.app}
\cL_{N}^{(6)} = \begin{pmatrix}
	P_6 & 0 \\ 0 & \bar{P_6}
	\end{pmatrix} +  \bK^{(6)} \, , \qquad 
P_6  := - \im \Opw{ \tm_{\frac32} \omega(\kappa, \xi) - a_1(x) \xi }\,.
\end{equation} 
By the Lie expansion \eqref{lie_abstract} with $ M = 3 $ we have
\begin{equation}\label{lin1.app}
\begin{aligned}
    \Phi^{-1}P_6\Phi
    &=
    P_6-[A,P_6]
    +\frac12[A,[A,P_6]]
    -\frac{1}{3!}\ad_A^3(P_6)+T\,,
    \\
    T&:=
    \frac{1}{3!}\int_0^1(1-\tau)^3
    \Phi^{-\tau}\ad_A^4(P_6)\Phi^\tau
    \di\tau\,.
\end{aligned}
\end{equation}
Since $A\in\Ops^{\frac12}$ and $P_6\in\Ops^{\frac32}$ are scalar
pseudodifferential operators, by symbolic calculus
$\ad_A^j(P_6)\in\Ops^{\frac32-\frac j2}$ for any $ j\geq 1$, and,
since $\Phi^\tau \in \cL(H^s(\T_N))$, we deduce that
$ T $ is in $ \cL(H^s(\T_N),H^{s+\frac12}(\T_N)) $ for any $ s\in\R $.

We now compute the symbols of the commutators in \eqref{lin1.app}.
Denoting
\[
    p(x,\xi):=
    \tm_{\frac32}\omega(\kappa,\xi)-a_1(x)\xi\,,
    \qquad
    q(x,\xi):=
    b_1(x)|\xi|^{\frac12}
    +b_0(x)\sgn(\xi)
    +b_{-\frac12}(x)|\xi|^{-\frac12}\,,
\]
the expansion in \eqref{lin1.app} and Weyl symbolic calculus give
\begin{equation}\label{lin2.app}
    \Phi^{-1}P_6\Phi
    =-\im\Opw{
        p+\{p,q\}
        +\frac12\{\{p,q\},q\}
        +\frac{1}{3!}\{\{\{p,q\},q\},q\}
    }
    +R_{-\frac12} 
\end{equation}
where $ R_{-\frac12} \in\cL(H^s(\T_N),H^{s+\frac12}(\T_N)) $ for any
$ s\in\R $. Using that
$ \omega(\kappa,\xi) =\sqrt{\kappa}|\xi|^{\frac32} + S^{-\frac12}$,
we compute
\begin{equation}\label{poisson1.app}
\begin{aligned}
    \{p,q\}
    &=
    \frac32\tm_{\frac32}\sqrt{\kappa}(b_1)_x\xi +
    \Big(
        \frac32\tm_{\frac32}\sqrt{\kappa}(b_0)_x-a_1(b_1)_x
        +\frac12(a_1)_xb_1
    \Big)|\xi|^{\frac12}
    \\
    &\quad
    + \Big( \frac32\tm_{\frac32}\sqrt{\kappa}\,(b_{-\frac12})_x
    - a_1(b_0)_x \Big) \sgn(\xi) + S^{-\frac12}\,,
\end{aligned}
\end{equation}
and
\begin{equation}\label{poisson2.app}
\begin{aligned}
    & \{\{p,q\},q\}
    =
    \frac32\tm_{\frac32}\sqrt{\kappa}\Big(
        (b_1)_x^2-\frac12 b_1(b_1)_{xx}
    \Big)|\xi|^{\frac12}
    + r_2(x) \sgn(\xi) + S^{-\frac12}\,, 
    \\
    & \{\{\{p,q\},q\},q\}
    = r_3(x) \sgn(\xi) + S^{-\frac12} \, ,
\end{aligned}
\end{equation}
where $ r_2(x), r_3(x) $ are smooth real $2\pi$-periodic functions
which depend only on $ a_1, b_1, b_0 $. Indeed $b_{-\frac12}(x)$
contributes to the nonnegative orders in \eqref{lin2.app} only through
\eqref{poisson1.app}, since
$ \{\{p, b_{-\frac12}|\xi|^{-\frac12}\},q\} $ and
$ \{\{p,q\},b_{-\frac12}|\xi|^{-\frac12}\} $ are in $ S^{-\frac12} $.
\\[1mm]
{\bf Choice of $ b_1(x) $.}
In view of \eqref{lin2.app}, \eqref{poisson1.app},
we choose $b_1(x)$ so that the symbol of order $1$ has constant
coefficients, namely
\begin{equation}\label{eq:order1}
    -a_1(x)+\frac32\tm_{\frac32}\sqrt{\kappa}(b_1)_x(x)=-\tm_1\,,
\end{equation}
hence we define
\begin{equation}\label{eq:q_choice.app}
    b_1(x) :=
    \frac{2}{3\tm_{\frac32}\sqrt{\kappa}}\,
    \pa_x^{-1}\big(a_1(x)-\tm_1 \big)\, ,  \quad
    \tm_1 :=
    \frac{1}{2\pi}\int_\T a_1(x)\di x\,.
\end{equation}
{\bf Choice of $ b_0(x) $.}
By \eqref{poisson1.app} and \eqref{poisson2.app}, the symbol
of order $\frac12$ in \eqref{lin2.app} has constant coefficients if
\begin{equation}\label{eq:b0_choice.app}
    \frac32\tm_{\frac32}\sqrt{\kappa}(b_0)_x
    -a_1(b_1)_x
    +\frac12(a_1)_xb_1
    +\frac{3\tm_{\frac32}\sqrt{\kappa}}{4}\Big(
        (b_1)_x^2-\frac12b_1(b_1)_{xx}
    \Big)
    =\tm_{\frac12}\,.
\end{equation}
Using \eqref{eq:order1} and
$\frac32\tm_{\frac32}\sqrt{\kappa}(b_1)_{xx}=(a_1)_x$,
equation \eqref{eq:b0_choice.app} simplifies to
\begin{equation}\label{eq:b0_choice2.app}
    \frac32\tm_{\frac32}\sqrt{\kappa}(b_0)_x
    -\frac12(a_1+\tm_1)(b_1)_x
    +\frac14(a_1)_xb_1
    =\tm_{\frac12}\,.
\end{equation}
Taking the average in $x$ we define 
\begin{equation}\label{m12.app}
    \tm_{\frac12}
    :=
    \frac{1}{2\pi}\int_\T
    \left(
        -\frac12(a_1+\tm_1)(b_1)_x
        +\frac14(a_1)_xb_1
    \right)\di x
\stackrel{\eqref{eq:order1}}{=}
    -\frac{1}{2\tm_{\frac32}\sqrt{\kappa}}\,
    \frac{1}{2\pi}
    \int_\T\big(a_1(x)-\tm_1\big)^2\di x
\end{equation}
and
\begin{equation}\label{b0.app}
    b_0(x):=
    \frac{2}{3\tm_{\frac32}\sqrt{\kappa}}\,
    \pa_x^{-1}\left(
        \tm_{\frac12}
        +\frac12(a_1+\tm_1)(b_1)_x
        -\frac14(a_1)_xb_1
    \right)\,.
\end{equation}
{\bf Choice of $ b_{-\frac12}(x) $.}
By \eqref{poisson1.app} and \eqref{poisson2.app}, the symbol of order zero
in \eqref{lin2.app} has constant coefficients if
\begin{equation}\label{eq:order0}
    \frac32\tm_{\frac32}\sqrt{\kappa}\,(b_{-\frac12})_x + a_0(x) = \tm_0 \, ,
    \qquad
    a_0 := - a_1 (b_0)_x + \frac12 r_2 + \frac{1}{6} r_3 \, .
\end{equation}
Since the real function $ a_0(x) $ does not depend on $ b_{-\frac12} $,
we define
\begin{equation}\label{bm12.app}
    b_{-\frac12}(x) :=
    -\frac{2}{3\tm_{\frac32}\sqrt{\kappa}}\,
    \pa_x^{-1}\big(a_0(x)-\tm_0 \big) \, , \quad
    \tm_0  :=
    \frac{1}{2\pi}\int_\T a_0(x)\di x\,.
\end{equation}
{\bf Conclusion.}
By \eqref{lin2.app}, \eqref{poisson1.app}, \eqref{poisson2.app},
\eqref{eq:order1}, \eqref{eq:b0_choice.app}, \eqref{eq:order0} we obtain
\begin{equation}\label{P7.app}
    \Phi^{-1}P_6\Phi =
    -\im\Opw{
        \tm_{\frac32}\omega(\kappa,\xi)
        -\tm_1\xi
        +\tm_{\frac12}|\xi|^{\frac12}
        +\tm_0\sgn(\xi)
    }
    +R_{-\frac12}
\end{equation}
with another remainder
$ R_{-\frac12} \in \cL(H^s(\T_N),H^{s+\frac12}(\T_N)) $ for any $ s\in\R $,
and thus the real-to-real Hamiltonian operator
\begin{equation}\label{cL7.app}
    \cL_{N}^{(7)}
    :=
    \b\Phi^{-1}\cL_{N}^{(6)}\b\Phi = S+ K \,,
\end{equation}
with $S$ as in \eqref{def:S.stokes.k} and the real-to-real operator
\[
 K
    :=
    \b\Phi^{-1}\bK^{(6)}\b\Phi
    +
    \begin{pmatrix}
        R_{-\frac12} & 0\\
        0 & \bar R_{-\frac12}
    \end{pmatrix}  \in\cL\big( H^s_N, H^{s+\frac12}_N \big) \, ,
    \quad \forall s \in \R \, .
\]
Proposition \ref{prop:reduction.k} follows with 
$ \cU := Z \cE \cQ \cM \cC e^{\bX} \b\Phi $.

\subsection{Nonlinear instability of large traveling waves of Burgers-Hilbert}\label{sec:BH}

We now consider the  Burgers–Hilbert equation
\be\label{BU}
\pa_t u + \cH u + \pa_x (u^2 / 2)  =0 \, , \quad x \in \T \, , 
\ee
where $ \cH $ is the Hilbert transform. 
The PDE \eqref{BU} is Hamiltonian 
and  
invariant under space translations. 
The average 
$ \int_\T u(x) \di x  $ is a conserved quantity, and we regard \eqref{BU}
on a phase space $ H^s_0 (\T)$ of zero average  functions.
 The symplectic form is 
\be\label{simpl}
 {\cal W}(u, v) := \int_{\T} (\pa_x^{-1} u )(x) v (x) d x \, , \quad 
 \forall u, v \in L^2_0 ( \T )\, , 
\ee
where  $ \pa_x^{-1} u $ is the unique periodic primitive 
function with zero  average.

A traveling wave $ u(t,x) = v(x+ct) $ of \eqref{BU}  is a solution of 
\be\label{stazBU}
c \pa_x v  + \cH  v + v v_x = 0 \, . 
\ee
The work 
\cite{CGSC} proves the existence 
of a $ 2 \pi $-periodic, even, zero average, smooth 
solution $ \tilde v (x) \not \equiv 0  $ of \eqref{stazBU}, 
for some  $ c = \tilde c $, such that the function 
\be\label{positi}
\tilde a (x) := \tilde c + \tilde v (x)  > 0 \, , \qquad \forall x \in \T \, . 
\ee
Actually $ \tilde v(x)$ is $ 2 \pi / 3 $-periodic in $ x $.
In the reference frame moving with the wave, equation
\eqref{BU}
is 
\be\label{patF}
\pa_t v = F(v)  
\, , \quad F(v) := - \tilde c \pa_x v - \cH v - v v_x \, , 
\ee
and $ F(\tilde v) = 0 $, that is $ \tilde v $ is an equilibrium.  
We set $ X:=H^{1}_0(\T;\C) $ and 
$ Y:=H^{2}_0(\T;\C) $. Since 
$ H^s (\T;\C) $ is a Banach algebra for any $ s \geq 1 $, 
the vector field $ F : Y \to X $ is analytic. 
Linearizing \eqref{patF} at $ \tilde v (x) $ we obtain the real Hamiltonian system 
\be\label{opelin}
\pa_t h = \sL  h \qquad {\rm where} \qquad 
\sL h := \di_v F(\tilde v) h  = - \cH h - \pa_x (\tilde a (x) h )  
\ee
and $ \tilde a (x) $ is the positive $ 2 \pi $-periodic function in \eqref{positi}.

The paper \cite{CGSC} proves the existence of an eigenvalue $ \lambda_* $
of $ \sL $ with non-zero real part. 

\medskip 

{\bf Symplectic rectification. }
We now conjugate the linear operator $ \sL $ in 
\eqref{opelin} to constant coefficients up to regularizing operators. 
We argue similarly to Lemma \ref{symre}. 
We consider a diffeomorphism of $ \T $,  
$ x \mapsto  y = x + \beta (x) $ with $  1 + \beta_x(x) > 0 $ 
and the associated composition operator 
$ ({\cal B} h)(x) := h(x+ \beta(x)) $.
The map 
$$
(\cE h)(x)  := (1+\beta_x(x)) h(x+ \beta(x)) = (1+\beta_x(x)) 
({\cal B} h)(x)
$$
leaves $ L^2_0 (\T) $ invariant and 
is symplectic, i.e. preserves \eqref{simpl}. 
In the next lemma 
we exploit the key positivity property \eqref{positi}. 

\begin{lemma}{\bf (Symplectic straightening)}
Let 
$ \tm :=\Big(\frac1{2\pi}\int_\T\frac{\di x}{\tilde a(x)}\Big)^{-1}>0 $. 
The function $\psi : \R \to \R $, 
\begin{equation}\label{si}
\psi(x):= \tm \int_0^x\frac{\di y}{\tilde a(y)}=:x+\beta(x) \, , 
\end{equation}
is in $ C^\infty(\R,\R)$,   is odd, 
satisfies $
\psi' (x) =1+\beta_x (x)=\frac{\tm}{\tilde a(x)} > 0 $ for all
$ x \in \R $, 
and $\psi(x+2\pi)=\psi(x)+2\pi$;
thus $\beta (x) $ is $2\pi$-periodic, and $ \psi $ induces a 
diffeomorphism of $ \T $.  
It results  
\be\label{symstra}
\pa_x\circ {\cal B} = \cE \circ\pa_y \, , \quad 
\cE^{-1} \circ \pa_x\circ \tilde a \circ \cE = \tm \,\pa_y \, . 
\ee
\end{lemma}

As a corollary
it  turns out that 
we conjugate the whole $ \sL $ to 
a skew-adjoint operator 
up to a smoothing operator. 
 
\begin{lemma}\label{pseudo:E}
{\bf (Pseudo-differential normal form)}
The map 
$ \cE : H^s_0 ( \T ) \to H^s_0 (\T ) $ is an isomorphism for any $ s \in \R  $ and  
\be\label{strongc}
\cE^{-1} \circ \sL \circ \cE = - \tm \,\pa_y - \cH + R
\ee
where $ R  $ is  in $ \Ops^{-\infty }$. 
\end{lemma}

\begin{proof}
In \eqref{symstra} we have already straightened  the transport operator. 
We now conjugate also the Hilbert transform under $ \cE $. It results
$$
\begin{aligned}
\cE^{-1}\circ  \cH \circ \cE & = {\cal B}^{-1} \circ \frac{1}{1+\beta_x(x)}  \circ 
\cH \circ (1+\beta_x(x)) \circ {\cal B} \\
 & = {\cal B}^{-1} \circ 
\cH \circ {\cal B} +
{\cal B}^{-1} \circ \frac{1}{1+\beta_x(x)}  \circ 
[\cH,\beta_x(x)] \circ {\cal B} =  \cH  + R_1 + R_2
\end{aligned}
$$
where
$ R_1 := {\cal B}^{-1} \circ  \cH \circ {\cal B} - \cH  $ and 
$
R_2 := {\cal B}^{-1} \circ \frac{1}{1+\beta_x(x)}  \circ 
[\cH,\beta_x(x)] \circ {\cal B} $. 
Now, since $ \beta (x) $ is $ C^\infty $
by  \cite[Lemma 2.35]{BM20} the commutator $ [\cH,\beta_x(x)] $
is in $ \Ops^{-\infty}$ and by  \cite[Lemma 2.36]{BM20}
also 
$ R_1 $ is in $ \Ops^{-\infty}$ (the lemma is stated
for $ \beta $ small, but the smallness is not needed here). 
This proves \eqref{strongc} with $ R := - R_1 - R_2 $.
\end{proof}

 Lemma \ref{pseudo:E} and Proposition \ref{magicspectrum}  imply  
the uniform smoothing resolvent estimate, 
the discreteness of the spectrum and the finiteness of the unstable spectrum, and 
we verify properties (A1)–(A5) as in the 
water waves applications. 
By  \cite{CGSC} we have  
that 
\be\label{spectrum:BH}
\sigma (\sL)\cap\{\lambda:\Re\,\lambda>0\}\ne\varnothing  \, . 
\ee

\begin{theorem}{\bf (Unstable manifolds to a traveling wave of Burgers-Hilbert)} \label{thm:BH}
Let 
$ \tilde v(x)$   be  an  unstable $2\pi$-periodic traveling wave solution of \eqref{stazBU} satisfying \eqref{positi} and 
 \eqref{spectrum:BH}. Then 
\\[1mm] 
 {\sc Linear instability:}  
    $\Gamma_{\max}:=\max\{\mathrm{Re}\,\lambda:\lambda\in\sigma(\sL)\} > 0 $ is attained, where  $\sL$ is the linearized operator \eqref{opelin} at $\tilde v$. For any $\delta\in(0,\Gamma_{\max}]$, the set $\sigma(\sL)\cap\{\mathrm{Re}\,\lambda\ge\delta\}$ consists of finitely many eigenvalues $\lambda_1,\dots,\lambda_{\mathtt q}$, counted with algebraic multiplicity. The associated generalized eigenspace $E$ has dimension $\mathtt q$, satisfies $E=\overline E$, and is formed by $C^\infty$ functions.
\\[1mm] 
{\sc Nonlinear instability:}
there is a real analytic embedded submanifold $\mathcal W^u$ of $H^s_0(\T,\R)$, for any $s\ge1$, of dimension $\mathtt q$, containing $\tilde v$ and tangent at $\tilde v$ to $\tilde v+E_{\mathbb R}$, such that for any $u_0\in\mathcal W^u$ there is a 
solution $ u(t) $ of the Burgers-Hilbert equation \eqref{BU}  in the moving frame, 
defined globally backward in time,  
with $ u(0) = u_0 $ and  
$u\in C^1((-\infty,0];H^s_0)$, for any $ s \ge 1 $. For any $0<\Gamma<\min_i\mathrm{Re}\,\lambda_i$ and $s\ge1$ there is $C_{s,\Gamma}>0$ such that
$$\|u(t)-\tilde v\|_{H^s}\le C_{s,\Gamma}\,e^{\Gamma t}\,\|u_0-\tilde v\|_{H^2},\qquad\forall t\le0.$$
\end{theorem}



\subsection{Nonlinear instability  of Euler-Korteweg}\label{sec:EK}

We now consider the compressible Euler-Korteweg (EK) system 
\begin{equation}
\label{EK-complete}
\begin{cases} \partial_t \rho + {\rm div}(\rho \vec u)=0\\
\partial_t \vec u + \vec u \cdot \nabla \vec u + 
\nabla g(\rho)= \nabla \big( K(\rho)\Delta \rho+ \frac{1}{2} K'(\rho)|\nabla \rho|^2 \big)  \, , 
\end{cases} 
\end{equation}
which is a modification of the 
Euler equations for compressible fluids to include capillary  effects,
under space periodic boundary conditions $ x \in \T^d := (\R/2 \pi \Z)^d $.   
The scalar variable $ \rho (t,x)  > 0 $ is the density of the fluid and 
 $ \vec u (t,x) \in \R^d $ is the time dependent velocity field. 
The functions $ K (\rho )  $, $ g (\rho )  $ are defined 
on $ \R^+ $  and $ K (\rho )  $ is  positive.

We consider as in \cite{BMM-EK} 
 irrotational  velocity fields, a property which is preserved 
under the evolution of \eqref{EK-complete}. In this case, 
by the Galileian invariance of \eqref{EK-complete}, 
in a suitable moving 
frame we may write $ \vec u = \nabla \phi  $ for a
real periodic potential 
$ \phi : \T^d \to \R  $,  and 
\eqref{EK-complete} reduces   to the system 
\begin{equation}
\label{iniziale}
\begin{cases} \partial_t \rho + {\rm div}(\rho \nabla \phi )=0\\
\partial_t \phi +\frac{1}{2} |\nabla \phi |^2 + g(\rho)= K(\rho)\Delta \rho+ \frac{1}{2} K'(\rho)|\nabla \rho|^2  \, .  
\end{cases} 
\end{equation}
The  potential $ \phi $ is defined up to a function of time, namely 
belongs to the homogeneous space 
 $ \dot H^s(\T^d)$.  
The  average 
$ {\frac{1}{(2\pi)^d}} \int_{\T^d} \rho(x) \, \di x $ 
is a first integral of \eqref{iniziale}, 
\begin{equation}\label{media}
{\frac{1}{(2\pi)^d}} \int_{\T^d} \rho(x) \, \di x = \eq  
\, , \quad  \eq > 0 \, . 
\end{equation} 
Rewriting 
system \eqref{iniziale} in terms of $ \rho  \leadsto \eq + \rho $ 
with $ \rho \in H^s_0 (\T^d) $,
and identifying $ \phi $ with its zero average representative,
we obtain the real system 
 \begin{equation}
\label{modif0}
\begin{cases} 
\partial_t \rho  = - \eq \Delta \phi - \div (\rho \grad \phi)\\
\partial_t \phi  = \Pi_0^\bot \Big( -\frac{1}{2} | \grad \phi |^2 - g(\eq+\rho) +  K(\eq+\rho) \Delta \rho+ \frac{1}{2} K'(\eq+\rho)| \grad \rho|^2  \Big) 
\end{cases} 
\end{equation} 
where $ \Pi_0^\bot $ denotes the projector  on the non-zero Fourier modes. 
Note that $ (\rho,\phi) = (0,0) $ is an equilibrium solution in
$ H^s_0 (\T^d) \times H^s_0 (\T^d) $ of 
\eqref{modif0} for any $ \eq > 0 $.

The system \eqref{modif0} is Hamiltonian and invariant under space translations.

We fix $ s_* > 2+ (d / 2)  $, so that $ H^{s_*-2} (\T^d; \C ) $ is a Banach algebra, and we set
\be\label{EKspaces}
Y := H^{s_* }_0 (\T^d; \C^2) \, , \quad 
X := H^{s_*-2}_0 (\T^d; \C^2)  \, . 
\ee
We assume that
\be\label{EKass}
K(\rho) \, , \ g (\rho) \ \ \text{are real analytic near some } \eq > 0 \, ,
\qquad
K(\eq) > 0 \, 
\ee
so that the vector field in the right hand side of \eqref{modif0}
is analytic as a map from a neighborhood of $ 0 $ in $ Y $ into $ X $.

Linearizing \eqref{modif0} at $ (\rho, \phi) = 0 $,
we obtain the real linear system $ \pa_t h = \sL h  $
where $ \sL $ is the real 
Hamiltonian  operator 
\be\label{EKlin}
\sL =
\begin{pmatrix}
0 & - \eq \Delta \\
K(\eq)\Delta - g'(\eq) & 0
\end{pmatrix} : Y \to X \, .
\ee
The operator $ \sL $ is a real Fourier multiplier: 
on each Fourier mode $ e^{\im k \cdot x }$,
$ k \in \Z^d \setminus \{0\} $, it acts as the matrix
\be\label{EKblock}
\sL_k :=
\begin{pmatrix}
0 & \eq |k|^2 \\
- ( K(\eq)|k|^2 + g'(\eq) ) & 0
\end{pmatrix} \, . 
\ee
Since $ \eq > 0 $ and $ K(\eq) > 0 $, the  matrix $\sL_k $
possesses purely imaginary eigenvalues for any $|k| $ large enough,
and it  has eigenvalues  with non-zero real part if and only if 
$ K (\eq) |k|^2 + g'(\eq) < 0 $. 
We define the finite  
sets of ``unstable'' and ``critical'' wave vectors
\be\label{EKsets}
\begin{aligned}
\mathcal I_u := \big\{ k \in \Z^d \setminus \{0\} \, : \, K(\eq) |k|^2 + g'(\eq) < 0 \big\} \, , \quad 
\mathcal I_0 := \big\{ k \in \Z^d \setminus \{0\} \, : \, K(\eq) 
|k|^2 + g'(\eq) = 0 \big\} \, .
\end{aligned}
\ee
The set $ \mathcal I_u $ is not empty if and only if
\be\label{EKinst}
K(\eq)  + g'(\eq) < 0  \, .
\ee
The operator $ \sL $ has only finitely many opposite 
pairs of real 
eigenvalues. The operator $ \sL $ is  
elliptic of degree $ 2 $ and thus 
$ \sL : Y \to X $ is  closed.  


\noindent 
{\bf Symmetrization.}
The cleanest way to proceed is to  symmetrize 
the linear operator $ \sL $ in \eqref{EKlin}. Conjugating 
each matrix $ \sL_k  $, $ k \in \Z^d \setminus \{ 0\} $,  with 
the  matrix 
\be\label{EKM}
\mathcal M_k :=
\begin{pmatrix}
M (k) & 0 \\
0 &  M (k)^{-1}
\end{pmatrix}  \quad \text{where} \quad
 M (k) :=
\begin{cases}
\Big( \dfrac{\eq |k|^2}{ | K (\eq) |k|^2 + g'(\eq) | } \Big)^{\frac14} & \text{if } k \notin \mathcal I_0 \, , \\[3mm]
1 & \text{if } k \in \mathcal I_0 \, ,  
\end{cases}
\ee
we deduce 
$$
\begin{aligned}
& \mathcal M_k^{-1} \sL_k \mathcal M_k =
\begin{pmatrix}
0 & \Omega (k) \\
- \Omega (k) & 0
\end{pmatrix}
\ \ \text{if } k \notin \mathcal I_u \cup \mathcal I_0 \, ,  \quad \, \text{(elliptic  directions)}, \\
& \mathcal M_k^{-1} \sL_k \mathcal M_k =
\begin{pmatrix}
0 & \Omega (k) \\
\Omega (k) & 0
\end{pmatrix}
\ \ \ \text{if } k \in \mathcal I_u \, , \qquad 
\quad \ \text{(hyperbolic directions)}, 
\end{aligned}
$$
where $\Omega (k) $ is the dispersion relation 
\be\label{EKOmega}
\Omega (k) := \sqrt{ \eq |k|^2 \, \big| K (\eq) |k|^2 + g'(\eq) \big| } \, .  
\ee
If $ k $ is a degenerate mode the matrix is 
$$ 
 \mathcal M_k^{-1} \sL_k \mathcal M_k = \sL_k = 
\begin{pmatrix}
0 & \eq |k|^2  \\
0 & 0
\end{pmatrix} 
\qquad  \text{if } k \in \mathcal I_0 \quad 
\text{(degenerate directions)} \, .
$$
Since $ M(k) $ is a zero order 
real, even  
symbol,  the operator  $ \mathcal M $ in \eqref{EKM} is a real isomorphism of
$ H^\sigma_0 \times H^\sigma_0 $ for any $ \sigma \in \R $. 
The previous analysis implies 
the following lemma. 

\begin{lemma}{\bf (Skew-adjoint plus finite rank)}\label{lem:EKsym}
The operator $ \mathcal M $ in \eqref{EKM} is a real isomorphism of
$ H^\sigma_0 \times H^\sigma_0 $ for any $ \sigma \in \R $, and
\be\label{EKconj}
\mathcal M^{-1} \circ \sL \circ \mathcal M = S + R \, , \qquad
S :=
\begin{pmatrix}
0 & \Omega (D) \\
- \Omega (D) & 0
\end{pmatrix} \, ,
\ee
where
\begin{itemize}
\item[(i)] the operator $ S $, with domain $ Y $, is skew-adjoint on $ X $
(endowed with its standard inner product) and
$ \norm{U}_Y \simeq \norm{U}_X + \norm{S U}_X $;
\item[(ii)] $ R $ is the Fourier multiplier
with matrix symbol
\be\label{EKR}
R_k :=
\begin{pmatrix}
0 & 0 \\
2 \Omega (k) & 0
\end{pmatrix}
\ \ \text{if } k \in \mathcal I_u \, , \qquad
R_k :=
\begin{pmatrix}
0 & \eq |k|^2 \\
0 & 0
\end{pmatrix}
\ \ \text{if } k \in \mathcal I_0 \, , \qquad
R_k := 0 \ \ \text{otherwise} \, .
\ee
In particular $ R $ has finite rank and it is a compact operator on $ X $.
\end{itemize}
\end{lemma}

Thanks to the previous lemma, 
the verification of the nonlinear instability result follows as in the previous 
sections if we consider all the eigenvalues with positive real part.  
In particular,  the set $\sigma(\sL)\cap\{\mathrm{Re}\,\lambda >0 \}$ consists of finitely many eigenvalues $\lambda_1,\dots,\lambda_{\mathtt q}$, counted with algebraic multiplicity. The associated generalized eigenspace $E$ has dimension $\mathtt q:=\#\{k\in\mathbb Z^d\setminus\{0\}: K(\eq) |k|^2 + g'(\eq) < 0\}$, satisfies $E=\overline E$, and is formed by $C^\infty$ functions.
Then one has

\begin{theorem}[{\bf Unstable manifold to constant Euler--Korteweg state}]\label{thm:ek}
Assume \eqref{EKass} and \eqref{EKinst}. There is a real analytic embedded submanifold $\cW^u$ of $H^s_0(\T^d, \R^2)$, for any  $s > \frac{d}{2}$, of dimension $\tq$, containing the  equilibrium 
$(0,0)$ and tangent at $(0,0)$ to  $ E_\R$, such that for any  $(\rho_0, \phi_0) \in \cW^u$ 
there is a 
solution $ (\rho(t), \phi(t)) $ of the Euler-Korteweg equations \eqref{modif0}  
defined globally backward in time,  
with $ \rho(0) = \rho_0$, $ \phi(0)=\phi_0 $ and  
$(\rho, \phi)\in C^1((-\infty,0];H_0^{s+2}(\T^d, \R^2))$, for any $ s > \frac{d}{2}$ fulfilling,  for any $0<\Gamma<\min_i\mathrm{Re}\,\lambda_i$ 
$$
\|(\rho(t), \phi(t)) \|_{H^s_0}\le C_{s,\Gamma}\,e^{\Gamma t}\,\|(\rho_0, \phi_0)\|_{H^s_0},\qquad\forall t\le0,$$
for some constant $C_{s, \Gamma}>0$.
\end{theorem}

In the original variables, $ (\eq + \rho(t), \nabla \phi(t)) $ solves \eqref{EK-complete} 
and converges exponentially fast to the constant state 
$ (\eq, 0) $ as $ t \to - \infty $.

Under the non-resonance condition \eqref{weaknonresonanceC},
it is possible also to construct lower dimensional fast/slow unstable manifolds, possibly tangent to  non-spectral subspaces.

\appendix
\section{ 
Compact perturbations of skew-adjoint operators}

In certain cases it might be challenging to verify the non-resonance conditions. We state here some general assumptions 
which allow us to verify
\eqref{Hypfiner}-\eqref{weaknonresonanceC}. 
Such assumptions are typically fulfilled by $ 1 $-d  
dispersive Hamiltonian PDEs.

\begin{proposition}\label{magicspectrum} Let $\cH$ be a complex Hilbert space and
$ S : \cD (S) \subset \cH \to \cH $ be a closed, densely defined, skew-adjoint operator on $\cH$, namely $ S^* = - S $. 
Let $K :  \cH \to \cH$ be a compact operator. 
Then   $ L := S+K $ is a closed  operator 
with domain $ \cD (L) := \cD (S) $, 
the graph norm $ \|u\|_{\cH} + \| L u\|_{\cH}  $ is equivalent to 
\begin{equation}\label{graphnorm}
\| u \|_{\cD (L)} := \|u\|_{\cH} + \|Su\|_{\cH} \, , \quad \forall u 
\in \cD (L)=\cD (S) \, , 
\end{equation}
and the following holds true: 
\begin{itemize}
    \item[(i)]{\bf (Discrete spectrum in right half planes)}. For any 
    $\delta >0$, the subset of the spectrum of $ L $ 
$$
\sigma(L) \cap \{ z \in \C \  :  \ |  \Re \, z | \geq \delta  \} 
$$
is finite and consists of isolated eigenvalues of finite algebraic multiplicity.
\item[(ii)]   {\bf (Smoothing resolvent estimate in right sector)}. 
For any  $ a \in (0,1]$, there is  $ r := r(a) >0$ and a positive constant 
$C_{a} > 0  $ such that the right sector
      \be\label{sector}
\left\lbrace z \in \C : \Re z \geq a |z|  \, ,
\ |z| \geq r \right\rbrace  \subset \rho(L) 
      \ee
is contained in the resolvent set $ \rho(L)  $ of $ L $,
    and the resolvent operator satisfies  
      \be\label{smooth.est}
\sup_{\Re z \geq a |z|  \atop |z| \geq r }\norm{(z- L)^{-1}}_{\cL(\cH, \cD (L))} \leq C_{a}  \, . 
      \ee
\end{itemize} 
\end{proposition}

Clearly an analogous result also holds in a left sector. Note also that if $ a = 1 $
the sector in the left hand side of \eqref{sector} is the 
half line $ [r,+\infty) $. 

We divide the proof of Proposition \ref{magicspectrum} into several steps. 
First note that, since $ K $ is bounded, 
the operator $ L = S + K $ is closed on $ \cD(S) $ and its graph norm 
is equivalent to \eqref{graphnorm}.  
Next  we recall the analytic Fredholm theorem. We denote 
$ \cL (\cH )$ the space of linear continuous operators $ T : \cH \to  \cH $ with operator norm $ \| T \|_{\cL(\cH)} = \sup_{\| u \|_\cH \leq 1} \|Tu\|_\cH $.  

\begin{theorem} {\bf (Analytic Fredholm theorem)} \cite[Thm.~VI.14]{ReedSimon} 
\label{Fredholm}
Let $\cH $ be a complex Hilbert space and $\Omega $ a connected open subset
of $ \mathbb C$. Let
$T:\Omega\to \cL (\cH)$ be an analytic operator valued function 
such that $ T(z) $ is a compact operator  for each $ z \in \Omega $.
Then, either 
\begin{itemize}
    \item[1.] \label{item1F} 
    $\id -T(z)$ is noninvertible for every \(z\in\Omega\),

    or
    \item[2.] there is a discrete subset
$\cD\subset\Omega$ (i.e. a set which has no limit points in $\Omega$) 
such that $\id -T(z)$ is invertible for every \(z\in\Omega\setminus\cD\).
Moreover $z\mapsto (\id-T(z))^{-1}$
is meromorphic in \(\Omega\), analytic in $\Omega \setminus  \cD $, 
and the principal part of its Laurent expansion at every pole has finite-rank coefficients.
\end{itemize}
\end{theorem}

We begin the proof of Proposition \ref{magicspectrum} with the following result.
\begin{lemma}\label{lem:finite.eig}
    The spectrum of $L$ outside the imaginary axis  consists of isolated eigenvalues of finite algebraic multiplicity. In addition 
    $\sigma(L)\subset\{ z \in \C\, | \,|\Re z|\le\|K\|_{\cL(\cH)}\,\}.$
\end{lemma}

\begin{proof} 
Since $S$ is skew-adjoint, its spectrum $\sigma(S) \subset \im \R$ is purely imaginary and
\begin{equation}\label{S.res}
    \norm{(z- S)^{-1}}_{\cL(\cH)} \leq \frac{1}{| \Re z| } \ , \quad \forall z \not\in \im \R \ . 
\end{equation}
For any $z \notin \im \R$ one can write
\begin{equation}\label{z-A}
    z- L = ( \id -  T(z) ) \, (z- S)  \quad \text{where} \quad 
    T(z):= K (z- S)^{-1}  \, , 
\end{equation}
and, since $z- S $ is invertible,  
for any $z \not\in \im \R$, we have 
\begin{equation}\label{Ainv0}
    z-L \mbox{ invertible } \quad 
\Leftrightarrow 
\quad 
F(z):= \id - T(z)  \mbox{ is invertible}  \, . 
\end{equation}
Therefore the spectrum of $L$ outside the imaginary axis  coincides with the set of  
$ z $'s where $ F(z) $ is not invertible. 

We  now apply the  analytic 
 Fredholm Theorem \ref{Fredholm} 
to  the family of compact operators
$ T(z) = K (z- S)^{-1}  $, which are analytic functions of $ z $   
on the open connected domains 
$ \Omega_+ := \{z:\Re z>0\} $ and   
$ \Omega_- := \{z:\Re z<0\} $, which are subsets of 
the resolvent set of $ S $.
Alternative 1 of 
Theorem \ref{Fredholm}  cannot occur: indeed 
if  $z \in \Omega_\pm $ satisfies $ |\Re z | > \norm{K}_{\cL(\cH)} $, then 
$$
\norm{K (z- S)^{-1}}_{\cL(\cH)} \leq 
\norm{K}_{\cL(\cH)} \norm{(z- S)^{-1}}_{\cL(\cH)} \stackrel{\eqref{S.res}} \leq 
\norm{K}_{\cL(\cH)} |\Re \,z|^{-1} < 1
$$
and therefore $F(z) = \id - T(z)$ is an invertible operator by Neumann series. 
This also proves that 
$ \{ z \in \C\, | \,|\Re z| > \|K\|_{\cL(\cH)}\,\} \subset \rho (L) $, namely 
$\sigma(L)\subset\{ z \in \C\, | \,|\Re z|\le\|K\|_{\cL(\cH)}\,\}.$

Therefore alternative $2$ occurs in both $ \Omega_+ $ and $ \Omega_- $: the set 
$ \cD := \{ z \in \Omega_+ \cup \Omega_- \, : \, F(z) \mbox{ is not invertible} \} $
is discrete in $ \Omega_+ \cup \Omega_- $.
Moreover $F(z)^{-1}$ is meromorphic in $\Omega_+$ and $\Omega_-$,
with isolated poles having finite-rank principal parts.
By \eqref{z-A} and \eqref{Ainv0}, we conclude that the resolvent 
\be \label{risolLS}
(z-L)^{-1} = (z-S)^{-1} F(z)^{-1} 
\ee
is meromorphic on $ \C \setminus \im \R $, analytic in $ \C \setminus ( \im \R \cup \cD ) $,
with poles having finite-rank principal parts.

For any $z_* \in \cD\subset \Omega_+ \cup \Omega_-$, 
the operator $F(z_*) = \id-T(z_*) $ is not invertible, and by  Riesz-Schauder theory 
$ \ker(\id-T(z_*))\neq\{0\} $. 
From \eqref{z-A} and the invertibility of $z_*-S$, it follows that 
$ \textup{Ker} (z_*-L) \neq\{0\}$, i.e. any 
$ z_* \in \cD $ is an eigenvalue  of $ L $. 
Thus, the spectrum of $L$ outside the imaginary axis  consists of isolated eigenvalues. 

We finally  show that such eigenvalues have finite algebraic multiplicity.
We recall that the algebraic multiplicity of any isolated eigenvalue 
$ z_* $ is the dimension of the 
range of the Riesz spectral projection
\be\label{riesz}
P_*=
\frac1{2\pi \im}
\oint_{|z-z_*|=r}(z-L)^{-1}\,dz 
\ee
where \(r>0\) is small enough that the circle encloses no other spectral points.
Since \(F(z)^{-1}\) is meromorphic with finite-rank principal part, 
it admits  a Laurent series expansion
\begin{equation}\label{F(z).inv}
F(z)^{-1}
=
\sum_{j=-m}^{\infty}
B_j(z-z_*)^j, \qquad \dim \ran B_{-j}<\infty,
\ \forall \, j=1,\ldots,m \, .
\end{equation}
Since \((z-S)^{-1}\) is holomorphic near \(z_*\), 
we may expand 
$(z-S)^{-1}=\sum_{k\ge0}A_k(z-z_*)^k $, and 
the identity
\eqref{risolLS}
implies that the resolvent of \(L\) also has a Laurent expansion with a finite-rank principal part. Using \eqref{F(z).inv} and the residue theorem, the Riesz projector 
in \eqref{riesz} is 
$ P_* =  
\sum_{k=0}^{m-1}A_kB_{-1-k}  $ 
and, since each $ \ran A_k B_{-1-k} \subset A_k \ran B_{-1-k} $ is finite dimensional by \eqref{F(z).inv}, we conclude that  $\dim \ran P_* < \infty $. 
\end{proof}

 We now prove that eigenvalues of $L$ going to infinity must approach the imaginary axis.
\begin{lemma}\label{lem:eig.imm}
Let $\{\lambda_n\}_{n \geq 1}$ be a sequence of eigenvalues of $L$ with $|\lambda_n| \to \infty$. Then $\Re \lambda_n \to 0$.
 \end{lemma}
 \begin{proof}
Suppose that
\be\label{Aun}
Lu_n=\lambda_n u_n,
\qquad
\|u_n\|_\cH=1,
\qquad
|\lambda_n|\to \infty.
\ee
We  first show that 
\be\label{weakly}
u_n\rightharpoonup0
\quad\text{weakly in }\cH.
\ee
Indeed,  the eigenvalue equation 
\eqref{Aun} for $ L = S + K $ gives
\be\label{eig.v.u}
\lambda_n\langle u_n,v\rangle
=
\langle Su_n,v\rangle+\langle Ku_n,v\rangle \, , \quad \forall 
v\in \cD (S) = \cD (L) \, .  
\ee
Since $ S $ is skew-adjoint $ S^*=-S $ and \(\|u_n\|_\cH =1\) we deduce by 
\eqref{eig.v.u} that 
\[
|\lambda_n|\,|\langle u_n,v\rangle|
\le
\|Sv\|_\cH +\|K\|_{\cL(\cH)} \|v\|_\cH \, , 
\qquad\forall v\in \cD (S) \, , 
\]
and therefore, since  \(|\lambda_n|\to\infty\), we get that 
$ \langle u_n,v\rangle\to 0 $ for all $ v\in \cD (S) $. 
Since the domain \(\cD (S)\) is dense in \(\cH\) and the sequence 
\(\|u_n\|_\cH =1\) is bounded, 
we deduce \eqref{weakly}.

Since $K$ is a  compact operator, by \eqref{weakly} we conclude that  
\be\label{Kun}
Ku_n\to 0
\quad\text{strongly in }\cH \, .
\ee
Finally,  taking $v = u_n$ in \eqref{eig.v.u}, 
using that, by the skew-adjointness of $S$, $\Re\langle Su_n,u_n\rangle=0$, 
and since $ \| u_n \|_\cH = 1 $,  we deduce that 
$ |\Re\lambda_n|
= |\Re\langle Ku_n,u_n\rangle| \leq \|K u_n \|_\cH \stackrel{\eqref{Kun}}{\longrightarrow} 0 $. The lemma is proved. 
\end{proof}

\begin{proof}[Proof of Proposition \ref{magicspectrum}]
$(i)$ Fix \(\delta>0\).
Suppose, by contradiction, that
$\sigma(L)\cap\{|\Re z|\ge \delta\}$
contains infinitely many distinct spectral points.
By Lemma \ref{lem:finite.eig}, these are isolated eigenvalues of finite algebraic multiplicity, and they cannot accumulate in either closed half-plane \(\Re z\ge \delta\) or \(\Re z\le-\delta\) at a finite point.
Consequently, we can select a sequence
$\lambda_n\in\sigma(L)$, $|\Re\lambda_n|\ge \delta$, 
$|\lambda_n|\to\infty$.
But Lemma \ref{lem:eig.imm} implies
$\Re\lambda_n\to0$, 
contradicting \(|\Re\lambda_n|\ge \delta\).
This completes the proof of $(i)$.

$(ii)$ For any $a \in (0,1] $ let 
\be\label{distr} 
r := r(a) := \max\{1,\,2\|K\|_{\cL(\cH)}/a\} \, . 
\ee
In order to prove \eqref{smooth.est} we want to use the resolvent formula  
\eqref{risolLS}, that is  
\be\label{resogia}
(z-L)^{-1}  =(z-S)^{-1}\big(\id -K (z-S)^{-1}\big)^{-1}\, .  
\ee
{\sc Step 1. Smoothing resolvent estimate for $ (z- S)^{-1} $.} For any   $z \in \C$ 
satisfying $\Re \, z \geq a |z|$, we have 
by \eqref{S.res}, the estimate 
\be\label{z-Sb}
\|(z- S)^{-1}\|_{\cL(\cH)}\le \frac1{\operatorname{Re}z}
\le\frac1{a|z|} \, .
\ee
On the other hand, \(S(z- S)^{-1}=z(z- S)^{-1}- \id \) on $\cH $ , and, by 
\eqref{z-Sb} we deduce that 
\be\label{z-Sb+}
\|S(z- S)^{-1}\|_{\cL(\cH)} \le 1+\frac1a \, , \quad  \forall 
\Re \, z \geq a |z|  \, . 
\ee
Recalling the graph norm in 
\eqref{graphnorm}, by \eqref{z-Sb} and \eqref{z-Sb+}, we get 
\begin{equation}\label{res.S.est}
\|(z- S)^{-1}\|_{\cL(\cH,\cD(L))}\le 1 + \frac{2}{a} =: \tC_a  \, , \quad \forall 
\Re z\ge a|z| \, , \  |z| \geq 1   \, . 
\end{equation}
{\sc Step 2. Inversion of $ \id -K (z-S)^{-1}  $.} 
By choosing $r := r(a) := \max\{1,\,2\|K\|_{\cL(\cH)}/a\}$ we have 
$$
    \sup_{\substack{\operatorname{Re}z \geq a|z|\\ |z|\ge r}}
\|K (z-S)^{-1}\|_{\cL(\cH)}
\stackrel{\eqref{z-Sb}} \leq \frac{\|K \|_{\cL(\cH)}}{a r } \leq \frac12 \, , 
$$
which shows that $ \id -K (z-S)^{-1} $ is invertible by Neumann series 
and 
\be\label{sup2}
\big\| \big( \id -K (z-S)^{-1}\big)^{-1} \big\|_{\cL(\cH)} \leq 2  \, ,
\quad 
\forall \operatorname{Re}z \geq a|z| \, , \ |z|\ge r \, . 
\ee
By \eqref{resogia}, \eqref{res.S.est} and  \eqref{sup2}, 
we  deduce  the inclusion \eqref{sector} and 
\eqref{smooth.est} with 
$C_{a}:= 2\tC_a = 2 + (4 / a) $.
\end{proof}

\section{Periodic pseudodifferential calculus}\label{sec:periodic_pseudo}
We recall basic definitions and properties of periodic pseudodifferential calculus, see e.g. \cite{BM20}, for symbols which are $2\pi$-periodic (since we study the linearized operator at a $2\pi$-periodic traveling wave). We denote 
$ \N = \{ 1, 2, \ldots \} $  and $ \N_0 = \{0\} \cup \N $. For any integer $ M $ we denote $ \Z_{M} := \{ \tfrac{j}{M}: j \in \Z\} $.
\begin{definition}[{\bf $\Psi$DO}] 
A  \emph{pseudodifferential} symbol $ a (x,\xi ) $
	of order $m$ is 
	the restriction to $ \R \times \Z_{2N} $ of a function $ a (x, \xi ) $ which is $ C^\infty $-smooth on $ \R \times \R $,
	$ 2 \pi $-periodic in $ x $, and satisfies 
$$
	| \pa_x^\alpha \pa_\xi^\beta a (x,\xi ) | \leq C_{\alpha,\beta} \langle \xi \rangle^{m - \beta} \, , \quad \forall \alpha, \beta \in \N_0 \, , 
$$
where $\langle \xi \rangle := 
\max (1, |\xi|) $. 
	We denote by $ S^m $ 
	the class of  symbols  of order $ m $ and 
	$ S^{-\infty} := \cap_{m \in \R} S^m $. 
    
	To a  symbol $ a(x, \xi ) $ in $S^m$ we associate its Weyl quantization acting on a $ 2 \pi N $-periodic function 
$ u(x) = \sum\limits_{j \in \Z_N} u_j \, e^{\im j x} $, where 
$u_j:=\frac1{2\pi N}
\int_{\mathbb T_N}u(x)e^{-\mathrm ijx}\,\mathrm \di x $
as 
$$
[\Opw{a}u](x):=\sum_{k\in\Z_N}\Big(\sum_{j\in\Z_N}\widehat a\Big(k-j,\tfrac{k+j}{2}\Big)u_j\Big)e^{\im kx},
$$
where
$ \widehat a(\ell,\xi):=\frac1{2\pi N}\int_{\T_N}a(x,\xi)e^{-\im\ell x}\,\di x $, for any $ \ell\in\Z_N $.   
Since $a(x, \xi) $ is $2\pi$-periodic in $x$, $\widehat a(\ell,\xi)=0$ if $\ell\notin\Z$, while for $\ell\in\Z$ it is the $\ell$-th Fourier coefficient $\frac1{2\pi}\int_\T a(x,\xi)e^{-\im\ell x}\di x$. 

We denote by  $ \Ops^m $ 
the  set of pseudodifferential  operators of order $ m $ and
 $ \Ops^{-\infty} := \bigcap_{m \in \R} \Ops^{m} $.
For a matrix of pseudodifferential operators 
$ \bA = \begin{pmatrix}
A_1  & A_2 \\
A_3 & A_4
\end{pmatrix} $ with $ A_i \in \Ops^m $, 
$ i =1, \ldots , 4 $
we say that  $\bA \in \Ops^m$.
\end{definition}
When the symbol $ a (x) $ is independent of $ \xi $, the operator $ \Opw{a} $ is 
the multiplication operator by the function $ a(x)$, i.e.\  $ \Opw{a} : u (x) \mapsto a ( x) u(x )$. 
In such a case we also denote $ \Opw{a}  = a (x) $. If $ a(\xi) $ is independent of $ x $, the operator $ \Opw{a} $ is 
the Fourier multiplier   $  u (x) \mapsto 
\sum\limits_{j \in \Z_N} a(j) u_j \, e^{\im j x} $.

We also identify the Hilbert transform $\cH$, 
defined on $2\pi N$-periodic functions by
\begin{equation}\label{Hilbert-transf}
\cH [e^{\im \xi x}] := - \im \sgn(\xi)   
e^{\im \xi x} \ , \ \forall  \xi \in \Z_N \setminus \{0\}, \ 
\quad \cH [1]:= 0 \, , 
\end{equation}
with the Fourier multiplier $\Opw{- \im\, \sgn(\xi) \chi(\xi) }$, 
 where $ \chi (\xi) $ is a $ C^\infty $ even function with values in $[0,1]$ satisfying 
\begin{equation}\label{cutoff}
\chi (\xi) := \begin{cases}
0 & \text{ if } \ \abs\xi\leq \frac{1}{4N} \\
1 & \text{ if } \ \abs\xi \geq \frac{1}{3N} 
\end{cases}\,, \qquad \pa_\xi \chi (\xi) >0   \quad \forall\,\xi \in (\tfrac{1}{4N},\tfrac{1}{3N}) \, .
\end{equation}
Similarly we identify  the projector $\pi_0 $, defined on the $ 2 \pi N $-periodic functions  as
\begin{equation}\label{defpi0}
\pi_0 u := \frac{1}{2\pi N} \int_{\T_N} u(x)\, d x\, , 
\end{equation}
with the  Fourier multiplier $ \Opw{ 1 - \chi(\xi)}$. 
We also define 
\be\label{pax-1}
\pa_x^{-1} := \Opw{ - \im \chi (\xi) \xi^{-1} } \, , \ {\rm i.e.} \  
\ 
\pa_x^{-1} [e^{\im \xi x}] := - \im \xi^{-1}  
e^{\im \xi x} \ , \ \forall  \xi \in \Z_N \setminus \{0\}, \ 
\quad \pa_x^{-1} [1]:= 0 \, .
\ee
Throughout the paper all the symbols which are not smooth at $ \xi = 0 $ are multiplied by 
the cut-off $ \chi (\xi) $.  

Given a  pseudo-differential 
operator $ A := \Opw{a(x, \xi)}$, 
its  adjoint, resp.  transposed,  operator 
 with respect to the complex, respectively real,  inner product 
of $ L^2 (\T_N)  $, is  
\be\label{A1b}
A^*= \Opw{\bar{a(x,  \xi)}} \, ,  \quad
{\rm resp.} \quad  
A^\top = \Opw{a(x, - \xi)} \, .
\ee
Thus $ \Opw{a(x, \xi)} $ is self-adjoint if the symbol $ a(x, \xi)$ is real. We also mention that the operator $ \bar A $ defined by $ \bar A u := \overline{A \bar u} $ 
for any $ u $ is  $ \bar A = \Opw{\overline{a(x, - \xi)}} $. 

\begin{proposition}\label{prop:comp}
{\bf (Composition)}
If $\Opw{a} $, $\Opw{b}$ are pseudodifferential operators with scalar symbols $a\in S^m$, $b\in S^{m'}$,  $m,m'\in\R$,  
then the composition operator 
$ \Opw{a} \Opw{b} $  is a pseudodifferential operator  $ \Opw{a\# b} $ with  symbol $a\# b\in S^{m+m'}$, which  
admits the  asymptotic expansion: for any $M \in \N $
\begin{align}\label{compo_symb}
	(a\# b)(x,\xi) & = 
     \sum_{0 \leq k < M}  \frac{1}{2^k} \sum_{\ell+\beta=k}
\frac{(-1)^{\beta}}{\ell! \beta!} 
(\pa_\xi^\ell D_x^\beta a ) \cdot
(\pa_\xi^\beta D_x^\ell b ) 
    + r_M(a,b)(x,\xi) 
\end{align}
where  $ r_M(a,b) $ is a symbol in $ S^{m+m'-M} $;  here   $D_x := \frac{1}{\im}\pa_x$.
\end{proposition}
One has 
\be
\begin{aligned}\label{prodottoutile}
 & a\# b =ab+\frac{1}{2 \im }\{a,b\} + S^{m+m'-2}
\end{aligned}
\ee
where $ \{a,b\}  :=  \pa_{\xi}a\pa_{x}b -\pa_{x}a\pa_{\xi}b \in S^{m+m'-1} $ is the Poisson bracket. The symbol of the commutator $ [\Opw{a},\Opw{b}] 
= \Opw{a} \Opw{b} - \Opw{b} \Opw{a} $ 
is 
\be\label{commAB}
a\# b- b\# a= \tfrac{1}{\im} \{a,b\} + S^{m+m'-3} \, . 
\ee
\begin{proposition}\label{Action} {\bf (Action on Sobolev spaces)}
If $a $ is a symbol in $ S^m$,
$m\in\R$, then 
$\Opw{a} : H^s(\T_N) \to H^{s-m}(\T_N) $ is a bounded operator
for any $s\in \R $.
\end{proposition}

\noindent{\bf Lie expansion.} Let $X$ be a linear operator
with  associated  flow ${\bf \Phi}^\tau $ defined by
$$
		\pa_\tau {\bf \Phi}^\tau  = X {\bf \Phi}^\tau \, , \quad 
		{\bf \Phi}^0  = {\rm Id} \, .  
        $$
We 
denote  $ {\bf \Phi} := {\bf \Phi}^\tau_{|\tau = 1} $  the time-$1$ flow. 
Given a linear operator $A$, the conjugated operator
$   A^+:={\bf \Phi}^{-1} A {\bf \Phi} $ 
admits the Lie expansion, for any $M\in\N_0$,
\begin{equation}\label{lie_abstract}
    \begin{aligned}
        A^+ &=
        \sum_{m=0}^M \frac{(-1)^m}{m!}
        \ad_X^m(A)+R_M\,, \quad 
        R_M :=
        \frac{(-1)^{M+1}}{M!}
        \int_0^1 (1-\tau)^M
        ({\bf \Phi}^\tau)^{-1}
        \ad_X^{M+1}(A)
        {\bf \Phi}^\tau\,\di\tau\,,
    \end{aligned}
\end{equation}
where $\ad_{X}(A) := [X, A] $ 
is the commutator and  $\ad_{X}^0 A := A  $.   If $X$ is   Hamiltonian, then ${\bf \Phi}$ is  symplectic. 
If  $A$ is also  Hamiltonian, so is $A^+$. Moreover 
$\ad_X^m(A)$ is Hamiltonian for any  $m$, so is $R_M$ by difference.

\footnotesize{
\noindent{\bf \textsc{Acknowledgments}:}
 A.\ Maspero was supported by the European Union  ERC CONSOLIDATOR GRANT 2023 GUnDHam, Project Number: 101124921. 
 Views and opinions expressed are however those of the authors only and do not necessarily reflect those of the European Union or the European Research Council. Neither the European Union nor the granting authority can be held responsible for them. P.\ Ventura was supported by the Swiss State Secretariat for Education, Research and Innovation (SERI) under contract number MB22.00034 through the project TENSE.  This work has been done while M.\ Berti was visiting the Institute for Advanced
Studies in Princeton; he thanks IAS and  
Giorgio and Elena Petronio Fellowship Fund for the support. \smallskip

\noindent{\bf \textsc{AI Statement}:} 
The first germ of the present manuscript  appeared 
from several chats of the third author with 
a commercial LLM (in October 2026) which produced a 
nonlinear instability result 
for  pure gravity  water waves from the linear 
Benjamin-Feir instability  instability results \cite{BMV1,BMV3,BMV_ed}.  
The authors recognized 
that the key point of the nonlinear construction in the output file 
was a version of 
the classical parametrization method of Cabré, Fontich and de la Llave \cite{CFL03,CFL03b,CDF1} (and the Poincaré-Dulac 
normal-form procedure) and that 
the \emph{ad-hoc} conjugation of $L_N$ to a  
skew-adjoint plus compact operator, 
was  a  instance of the symplectic 
pseudo-differential 
normal form theory developed for  
KAM theory for quasi-linear PDEs.
Then the authors decided to develop a systematic 
and general theory of unstable manifolds for quasi-linear PDEs,  
thinking this is a  scientific important  contribution to provide a full and 
deep comprehension of these  different theories. 
The use of LLMs at this point was mainly for assistance and writing. 
}


\begin{thebibliography}{99}


\bibitem{Arnold}
V.~I.~Arnold. \emph{Geometrical Methods in the Theory of Ordinary Differential Equations},
2nd ed., Grundlehren 250, Springer, New York, 1988.




\bibitem{BBHM18}
P.~Baldi, M.~Berti, E.~Haus, and R.~Montalto.
\newblock \emph{Time quasi-periodic gravity water waves in finite depth},
\newblock Invent. Math. \textbf{214}, no.~2, 739--911, 2018.

	



\bibitem{BBMM}
T. Barbieri, M. Berti, A. Maspero, M. Mazzucchelli.
\newblock \emph{Bifurcation of gravity-capillary Stokes waves with constant vorticity}, 
\newblock J. Diff. Eq. 451,  2026.

\bibitem{BLZ}
P.~W.~Bates, K.~Lu, C.~Zeng.
{\it Existence and persistence of invariant manifolds
for semiflows in Banach space},
Mem. Amer. Math. Soc. {\bf 135}, no.~645, 1998.



		\bibitem{BF}
			T.  Benjamin  and J. Feir.
 		\emph{The disintegration of wave trains on deep water}. Part 1. Theory. J. Fluid Mech. 27(3): 417-430, 1967.\bibitem{B-ICM}
M. Berti. 
\emph{Long time dynamics of space periodic water waves},
Proceedings of the International Congress of Mathematicians 2026,
Vol.~5, 
SIAM, Philadelphia, 2026, pp.~213--233.



\bibitem{BCMV} 
M. Berti, L. Corsi,   A. Maspero  and P.  Ventura.
\emph{Infinitely many  isolas of 
 modulational instability of Stokes waves}. arxiv \url{https://arxiv.org/abs/2405.05854}, to appear in JEMS. 


\bibitem{BD}
M. Berti, J.-M. Delort. 
\newblock 
{\it Almost Global Solutions of Capillary-gravity Water Waves Equations on the Circle}. 
\newblock UMI Lecture Notes 2018, 
ISBN 978-3-319-99486-4.  

\bibitem{BFP}  M. Berti, R. Feola, F. Pusateri. 
{\it Birkhoff Normal Form and Long Time Existence for Periodic Gravity Water Waves}.
Comm.  Pure Applied Math., 76(7): 1416--1494, 2023.


\bibitem{BFM1} 
M. Berti, L. Franzoi,  A. Maspero.
\emph{Traveling quasi-periodic water waves with constant vorticity.}
Archive Rational Mechanics and Analysis, 240(1): 99-202, 2021.



\bibitem{BFM} 
M. Berti, L. Franzoi,  A. Maspero.
\emph{Pure gravity traveling quasi-periodic water waves with constant vorticity.}
Comm. Pure Appl. Math. 77(2), 2024.



\bibitem{BKM} M. Berti, T. Kappeler, R. Montalto. 
\emph{Large KAM tori for quasi-linear perturbations of KdV}, Archive for Rational Mechanics and Analysis, \textbf{239},  no.~3, 1395--1500, 
2021. 

\bibitem{BHM}
M.~Berti, Z.~Hassainia, and N.~Masmoudi.
\newblock \emph{Time quasi-periodic vortex patches of Euler equation in the plane},
\newblock {Invent. Math.} \textbf{233}, no.~3, 1279--1391, 2023.

\bibitem{BMM-EK}
M.~Berti, A.~Maspero, F.~Murgante.
\newblock \emph{Local well posedness of the Euler--Korteweg equations on $\mathbb T^d$},
\newblock J. Dynam. Differential Equations \textbf{33}, no.~3, 1475--1513, 2021.

\bibitem{BMM}
M.~Berti, A.~Maspero, and F.~Murgante.
\newblock \emph{Hamiltonian Birkhoff normal form for gravity-capillary water waves
with constant vorticity: almost global existence,}
\newblock Ann. PDE \textbf{10}, no.~2, Paper No.~22, 2024. 


\bibitem{BMV1}  M. Berti,  A. Maspero  and P.  Ventura.
\emph{Full description of Benjamin-Feir instability of Stokes waves in deep water}, 
{Inventiones Math.}, 230, 651--711, 2022.


\bibitem{BMV2}  M. Berti,  A. Maspero  and P.  Ventura.
\emph{On the analyticity of the Dirichlet-Neumann operator and Stokes waves}, 
Rend. Lincei Mat. Appl., 
33, 611--650, 2022.

\bibitem{BMV3}  M. Berti,  A. Maspero  and P.  Ventura.
{\it Benjamin-Feir instability of Stokes waves in finite depth}, Arch. Rational Mech. Anal.
247, 91, 2023.

\bibitem{BMV_ed} 
M. Berti,  A. Maspero  and P.  Ventura.
\emph{Stokes waves at the critical depth are modulationally unstable},  Comm. Math. Phys., 405:56,  2024.


\bibitem{BMV4} 
M. Berti,  A. Maspero  and P.  Ventura.
\emph{First isola of modulational instability of Stokes waves in deep water}, 
EMS Surv. Math. Sci. 12, 79–122, European Mathematical Society, 2025. 



\bibitem{BM20}
M. Berti, R. Montalto. 
{\it Quasi-Periodic Standing Wave Solutions of Gravity-Capillary Water Waves}.
Memoires AMS vol. 263, no.  1273, 2020.


\bibitem{BM}
T.~J.~Bridges, A.~Mielke.
\emph{A proof of the Benjamin--Feir instability},
Arch. Ration. Mech. Anal., 133, 145--198, 1995.

\bibitem{CFL03}
X. Cabr\'e, E. Fontich, R. de la Llave.
\newblock \emph{The parameterization method for invariant manifolds I:
Manifolds associated to non-resonant subspaces},
\newblock Indiana Univ. Math. J., 52, no.~2, 283--328, 2003.

\bibitem{CFL03b}
X. Cabr\'e, E. Fontich, R. de la Llave.
\emph{The parameterization method for invariant manifolds II:
Regularity with respect to parameters},
Indiana Univ. Math. J., 52, no.~2, 329--360, 2003.

\bibitem{CDF1}
X.~Cabr\'e, E.~Fontich, R.~de la Llave, \emph{The parameterization method for invariant
manifolds III: overview and applications}, J. Differential Equations 218, 444--515, 2005.


\bibitem{CGSC}
A.~Castro, J.~G\'omez-Serrano, and M.~M.~G.~Pascual-Caballo.
\newblock \emph{Linear instability of a Burgers--Hilbert traveling wave},
\newblock  arXiv:2605.03920, 2026.

\bibitem{CN1}
B. Chen, H. Nguyen.
\newblock \emph{Suppression of the Benjamin-Feir instability by constant vorticity.}
\newblock arXiv:2610.39000, 2026.

\bibitem{CN2}
B. Chen, H. Nguyen.
\newblock \emph{The Benjamin-Feir stability diagram for Stokes waves with constant vorticity in finite depth,}
\newblock 	arXiv:2611.18203, 2026. 




\bibitem{ChenSu}
G. Chen, Q. Su. 
\emph{Nonlinear modulational instabililty of the Stokes waves in 2d full water waves.}
Comm. Math. Phys, vol. 402, no. 2, pp. 1345-1452, 2023.

\bibitem{CdlL}
H. Cheng, R. de la Llave.
\emph{Stable manifolds to bounded solutions in possibly ill-posed PDEs},
J. Differential Equations, 268, 4830--4899, 2020.

        
\bibitem{CIP}
A. Constantin, R.I. Ivanov, E.M. Prodanov. 
{\it Nearly-Hamiltonian structure for water
	waves with constant vorticity}, J. Math. Fluid Mech. 10, 224-237, 2008.

        \bibitem{CV}
A. Constantin, E. Varvaruca.
\emph{Steady periodic water waves with constant vorticity: regularity and local bifurcation},
Arch. Ration. Mech. Anal. 199, no.~1, 33--67, 2011.

\bibitem{CS}
W. Craig and C. Sulem. 
\emph{Numerical simulation of gravity waves.}
J. Comput. Phys., 108(1): 73--83, 1993.


\bibitem{dlLS19}
R. de la Llave, Y. Sire. 
\textit{An a posteriori KAM theorem for whiskered tori in
Hamiltonian partial differential equations with applications
to some ill-posed equations},
Arch. Ration. Mech. Anal. 231,  no.~2, 971-1044, 2019.

\bibitem{FGLdlL} J.-L. Figueras, M. Gameiro, J.-P. Lessard and R. de la Llave.
{\it A framework for the numerical computation and a posteriori 
verification of invariant objects of evolution equations},
SIAM J. Appl. Dyn. Syst. 16, 1070--1088, 2017.

\bibitem{FdlLS09a}
E. Fontich, R. de la Llave, Y. Sire.
\textit{Construction of invariant whiskered tori by a
parameterization method. Part I: Maps and flows in finite dimensions},
J. Differential Equations, 246, no.~8, 3136--3213, 2009.

\bibitem{FdlLS09b}
E. Fontich, R. de la Llave, Y. Sire.
\textit{A method for the study of whiskered quasi-periodic
and almost-periodic solutions in finite and infinite dimensional
Hamiltonian systems},
Electron. Res. Announc. Math. Sci., 16, 9-22, 2009.

\bibitem{Grenier}
E.~Grenier.
{\it On the nonlinear instability of Euler and Prandtl equations},
Comm. Pure Appl. Math. 53, no.~9, 1067--1091, 2000.


\bibitem{HeCao}
B. He, J. Cao.
\newblock{\it Strong stable and unstable manifolds of deep-water Stokes waves.}
\newblock 	arXiv:2612.32145, 2026.

\bibitem{HCFML}
\`A.~Haro, M.~Canadell, J.-Ll.~Figueras,
A.~Luque, J.~M.~Mondelo.
{\it The Parameterization Method for Invariant Manifolds:
From Rigorous Results to Effective Computations},
Applied Mathematical Sciences, {\bf 195},
Springer, Cham, 2016.

\bibitem{HPS}
M.~W.~Hirsch, C.~C.~Pugh, M.~Shub.
{\it Invariant Manifolds},
Lecture Notes in Mathematics, 583,
Springer-Verlag, Berlin, 1977.

\bibitem{HHY1}
T.-Y. Hsiao, V. Hur, Z. Yang. 
\newblock \emph{Unstable Stokes waves in constant vorticity flows of infinite depth}.
\newblock arXiv:2611.04528, 2026.

\bibitem{HHY2}
T.-Y. Hsiao, V. Hur, Z. Yang.
\newblock \emph{Unstable Stokes waves in constant vorticity flows of finite depth}.
\newblock arXiv:2611.04509, 2026.




\bibitem{HM}
T.-Y. Hsiao, A. Maspero.
\emph{Full Benjamin-Feir instability of capillary-gravity Stokes waves in finite depth.}
\newblock Comm. Math. Phys. 408, 16, 2027. 

\bibitem{HMPS}
T.-Y. Hsiao, A. Maspero, S. Pasquali, C. Sun.
\emph{Modulational instability of Wilton ripples in deep water.}
\newblock {\tt 	arXiv:2611.41814}, 2026.


\bibitem{HW}
T.-Y. Hsiao, X. Wang.
\emph{Spectral structure of the Benjamin-Feir instability in deep-water gravity-capillary Stokes waves}.
\newblock arXiv:2604.16724, 2026.



\bibitem{HY}
V.~M.~Hur, Z.~Yang.
\emph{Unstable Stokes waves},
Arch. Ration. Mech. Anal., 247, Paper No.~62, 2023.

\bibitem{HYk}
V.~M.~Hur, Z.~Yang.
\emph{Stable and unstable capillary-gravity waves},
arXiv:2311.01368, 2023.




\bibitem{TKato}
T.~Kato.
\textit{Perturbation Theory for Linear Operators},
Classics in Mathematics,
Springer-Verlag, Berlin, 
1995.

\bibitem{LMMT}
B. Langella, A. Maspero, F. Murgante, S. Terracina.
\emph{Transfer of energy for pure-gravity water waves with constant vorticity}, 	arXiv:2604.08343, 2026.


\bibitem{LeviCivita1925}
T.~Levi-Civita.
\emph{D\'etermination rigoureuse des ondes permanentes
d'ampleur finie},
Math. Ann. \textbf{93} (1925), 264--314.



\bibitem{LinZ13}
Z. Lin, C. Zeng.
\emph{Unstable manifolds of Euler equations},
Comm. Pure Appl. Math., 66, 11, 1803--1836, 2013.



	\bibitem{MM}
A. Maspero, F. Murgante.
\emph{One dimensional energy cascades in a fractional quasilinear NLS},
Archive Rational Mechanics Analysis  250(3), 2026.


\bibitem{M}
C.I.	Martin. 
	\emph{Local bifurcation and regularity for steady periodic capillary-gravity water waves with constant vorticity},
	Nonlinear Anal.: Real World Applications, 14, 131-149, 2013.


\bibitem{Mujica1986}
J.~Mujica.
\emph{Complex Analysis in Banach Spaces:
Holomorphic Functions and Domains of Holomorphy
in Finite and Infinite Dimensions},
North-Holland Mathematics Studies, vol.~120,
North-Holland, Amsterdam, 1986.

\bibitem{Nekrasov1921}
A.~I.~Nekrasov.
\emph{On waves of permanent type},
Izv. Ivanovo-Voznesensk. Politekhn. Inst. \textbf{3}, 52--65, 1921. 

\bibitem{NS}
H.~Q.~Nguyen, W.~A.~Strauss.
\emph{Proof of modulational instability of Stokes waves
in deep water},
Comm. Pure Appl. Math., 76, 1035-1084, 2023.


\bibitem{ReedSimon}
M.~Reed and B.~Simon. 
\newblock \emph{Methods of Modern Mathematical Physics. I. Functional Analysis},
\newblock second ed., Academic Press, Inc., New York, 1980.

\bibitem{RS}
L. M. Rodrigues, C. Sun.
\newblock{\it Nonlinear instability of finite-depth Stokes waves of arbitrary amplitude},
\newblock arXiv:2612.48717, 2026.


\bibitem{RSY}
L. M.  Rodrigues, C. Sun, Z. Yang.
\newblock {\it Spectral instability of finite-depth Stokes waves of arbitrary amplitude.}
\newblock {\tt arXiv:2612.24996}, 2026.

\bibitem{RT}
F. Rousset, N. Tzvetkov.
\emph{Transverse instability of the line solitary water-waves},
Invent. Math., 184, no.~2, 257--388, 2011.

\bibitem{SZ}
J. Shatah, C. Zeng.
\newblock \emph{Invariant Manifolds for Capillary Waves and a Class of Quasilinear PDEs}.
\newblock {\tt arXiv:2602.17844}, 2026.





\bibitem{Struik1926}
D.~J.~Struik. 
\emph{D\'etermination rigoureuse des ondes irrotationelles
p\'eriodiques dans un canal \`a profondeur finie},
Math. Ann., 95, 595--634, 1926.

\bibitem{SW}
C. Sun, E. Wahlén.
\newblock \emph{On the spectral stability of periodic capillary-gravity waves},
Comm. Math. Phys., 2026.


\bibitem{Wh} E. Wahl\'en. {\it A Hamiltonian formulation of water waves with constant vorticity},
		Letters in Math. Physics, 79, 303-315, 2007.

	\bibitem{W}
	E. Wahl\'{e}n. 
	\emph{Steady Periodic Capillary‐Gravity Waves with Vorticity},
SIAM J. Math. Anal., 
	38, 921-943, 2006.



\bibitem{Zak1} 
 		V.  Zakharov.
 		{\it Stability of periodic waves of finite amplitude on the surface of a deep fluid}. Zhurnal
 		Prikladnoi Mekhaniki i Teckhnicheskoi Fiziki 9(2): 86--94, 1969.

        
\end{thebibliography}
\end{document}